\documentclass{article}

\usepackage[T1]{fontenc}
\usepackage[utf8]{inputenc}

\usepackage{amsfonts}
\usepackage{amsmath}
\usepackage{amssymb} 
\usepackage{latexsym}
\usepackage{mathtools}
\mathtoolsset{showonlyrefs} 
\mathtoolsset{showmanualtags=true}

\usepackage{xparse}

\usepackage{physics}

\usepackage{textgreek}

\usepackage[shortlabels]{enumitem}
\setlist[itemize]{noitemsep}
\setlist[enumerate]{noitemsep}

\usepackage{hyperref}
\usepackage[intlimits]{esint}

\allowdisplaybreaks
\usepackage[margin=2cm]{geometry}
\usepackage{amsthm}
\theoremstyle{definition}
\newtheorem{theorem}{Theorem}[section]
\newtheorem{definition}[theorem]{Definition}
\newtheorem{lemma}[theorem]{Lemma}

\newtheorem{corollary}[theorem]{Corollary}

\newtheorem{note}[theorem]{Note}
\newtheorem{remark}[theorem]{Remark}
\newtheorem{assumption}[theorem]{Assumption}

\DeclareMathOperator{\Div}{\mathrm{div}}

\DeclareMathOperator{\supp}{\mathrm{supp}}
\newcommand{\hence}{\Rightarrow}
\newcommand{\henceS}{\,\Rightarrow\,}
\newcommand{\henceB}{\quad\Rightarrow\quad}

\DeclareMathOperator{\Laplacian}{\Delta}

\DeclareMathOperator{\spanv}{\operatorname{span}}

\newcommand{\NnadNminusJeden}{q_2}
\newcommand{\NnadNminusDwa}{q_1}

\newcommand{\hide}[1]{}
\newcommand{\hrefemail}[1]{ \href{mailto:#1}{#1} }

\newcommand{\titleLong}[0]{Interaction between incompressible non-Newtonian fluid and particles}

\newcommand{\authorA}[0]{Roman Korsak}
\newcommand{\addressA}[0]{\textsc{Roman Korsak}\\
Faculty of Mathematics, Informatics, and Mechanics\\
University of Warsaw\\
Warsaw, Poland}
\newcommand{\emailA}[0]{\hrefemail{r.korsak2@uw.edu.pl}}

\newcommand{\authorB}[0]{Aneta Wróblewska-Kamińska}
\newcommand{\addressB}[0]{\textsc{Aneta Wróblewska-Kamińska}\\
Institute of Mathematics\\
Polish Academy of Sciences\\
Warsaw, Poland}
\newcommand{\emailB}[0]{\hrefemail{awrob@impan.pl}}

\newcommand{\keywordsA}[0]{Non-Newtonian incompressible fluid; density-dependent flow; interaction between fluid and particles; bubbling regime; Navier--Stokes--Smoluchowski equations; weak solutions}

\newcommand{\subjclassA}[0]{Primary: 76D03, 76D05, Secondary: 35Q30, 70K75}

\newcommand{\thanksA}[0]{Both authors were supported by SONATA BIS-10 grant, 2020/38/E/ST1/00469. This work during the period October--November 2026 was partially supported by the Simons Foundation grant (award no. SFI-MPS-T-Institutes-00010825) and from State Treasury funds as part of a task commissioned by the Minister of Science and Higher Education under the project “Organization of the Simons Semesters at the Banach Center - New Energies in 2026-2028” (agreement no. MNiSW/2025/DAP/491).}
\usepackage[backend=biber, style=alphabetic,
  maxcitenames=99,
  maxbibnames=99,
  isbn=false, 
  url=false, 
  doi=false
  ]{biblatex}
\title{\titleLong}
\author{\authorA, \authorB}

\begin{document}
\maketitle
\begin{abstract}
	In this paper we consider interaction between non-Newtonian incompressible fluid and particles in so-called bubbling regime. The fluids evolution is driven by Navier--Stokes equations with non-linear stress tensor $S$
	of power-law type and $\abs{S:Du}\sim \abs{Du}^p$ with $p\geq\max\pqty{\frac{3N+2}{N+2},2}$, where $N$ is the dimension of the spacial domain. The evolution of particles is driven by the Smoluchowski equation.
	We show existence of weak solutions on bounded domain and for arbitrary large time interval, under the assumption of finite initial energy. 
\end{abstract}

Keywords: \keywordsA \\ \\
2020 Mathematics Subject Classification: \subjclassA

\tableofcontents
\section{Introduction}
In this paper we would like to consider the problem of interaction between non-Newtonian, incompressible fluid and particles dispersed in the fluid. In particular our aim is to show the existence of solutions for the set of equations consisting of the continuity and momentum equations for the fluid and the Smoluchowski equation for particles:
\begin{subequations}
	\label{eq formulation of the problem - equations}
	\noeqref{eq formulation of the problem - equations - rho}
	\noeqref{eq formulation of the problem - equations - v}
	\noeqref{eq formulation of the problem - equations - eta}
	\noeqref{eq formulation of the problem - equations - incompressibility}
	\begin{align}
		\partial_t\rho+\Div(\rho v)&=0,
		\label{eq formulation of the problem - equations - rho}
		\\
		\partial_t(\rho v)+\Div(\rho v\otimes v)-\Div S(\rho,Dv)+
		\grad \pi
		&=-\qty(\eta+ \beta\rho) \grad\Phi,
		\label{eq formulation of the problem - equations - v}
		\\
		\partial_t\eta+\Div(\eta(v-\grad \Phi))-\Laplacian \eta&=0,
		\label{eq formulation of the problem - equations - eta}
		\\
		\Div v&=0.
		\label{eq formulation of the problem - equations - incompressibility}
	\end{align}
\end{subequations}
We consider this problem on the time interval $I=[0,T]$ and on the bounded spacial domain $\Omega\subset \mathbb{R}^N$ with boundary $\partial\Omega\in C^2$.
Symbols used in this system: $\rho(t,x)$ and $v(t,x)$ are respectively the density and the velocity of the main fluid, $\eta(t,x)$ is the density of particles, $S$ is the stress tensor, $\pi$ is the pressure, $\Phi(x)$ is the external potential and $\beta$ is a constant $\beta>0$, $D$ represents a symmetric gradient of a vector field: $Dv=\frac{1}{2}(\grad v+(\grad v)^T)$. 
The influence of particles on the main fluid is given by friction forces $-\eta\grad{\Phi}$ in the momentum equation whereas the main fluid carries particles with it, what is denoted by $\Div(\eta v)$ in the Smoluchowski equation.
In this set of equations if we set $\eta=0$, $\beta=1$, then we get evolution of non-Newtonian, incompressible fluids and if we additionally assume $S=\mu Du$, then we simplify the system to the classical incompressible Navier--Stokes equations. 

Non-Newtonian fluids are important generalisation as some fluids do not follow Newton's law of viscosity (linear relation between the stress tensor and $D u$).
In the case of non-Newtonian fluids the most common approach is to assume the stress tensor satisfies so called power-law, that is $S\simeq \mu(\rho)(\kappa+\abs{Du})^{p-2}Du$.
The existence of solutions for incompressible non-Newtonian fluids was investigated widely in the literature, let us only recall here seminal monograph \cite{malek.necas.rokyta.ruzicka-WeakMeasurevaluedSolutions-1996} as an example. 
The paper \cite{frehse.ruzicka-NonhomogeneousGeneralizedNewtonian-2008} covers existence of weak solutions for the case where the density is not necessary constant and the stress tensor may depend on the density. 
Another example is \cite{gwiazda.swierczewska-gwiazda-NonnewtonianFluidsProperty-2008}, where the growth and coercivity conditions  for the viscous stress tensor  are governed by general $N$-function, what allows more general than polynomial type rheology as well as spatial inhomogeneity and anisotropy w.r.t. shear stress. 
As a consequence one needs to work in the framework of anisotropic Musielak--Orlicz spaces instead of classical Lebesgue space setting which and which are not necessarily reflexive.
Later it was generalized to density dependent flows in  \cite{wroblewska-kaminska-UnsteadyFlowsNonNewtonian-2013}.
Moreover heat conducting fluids were considered in \cite{bulicek.malek.rajagopal-MathematicalAnalysisUnsteady-2009}, \cite{frehse.malek.ruzicka-LargeDataExistence-2010} for power-law case and \cite{matejczyk.wroblewska-kaminska-UnsteadyFlowsHeatconducting-2018} in Musielak-Orlicz setting.

The evolution of particles spread alongside fluid is usually modelled with the distribution function $f(t,x,\xi)$ defined on the space of time, position and velocity, and driven by the Vlasov--Fokker--Planck equation:
\begin{equation}
	\partial_t f+
	\qty(\frac{1}{\varepsilon_1}\xi \grad_x f - \frac{1}{\varepsilon_2}\grad_x{\Phi}\cdot \grad_{\xi}f)
	=
	\frac{1}{\varepsilon}
	\Div_{\xi}
	\qty((\xi-\varepsilon_1v)f+\grad_{\xi}f).
	\label{eq introduction vlasov-fokker-planck}
\end{equation}
The Smoluchowski equation corresponds to the case, where at least formally in the above equation $\varepsilon_1=\varepsilon_2=\sqrt{\varepsilon}$ and $\varepsilon\to 0$.
That corresponds to the case when density of particles is negligible in comparison to the density of the fluid, what is known as a bubbling regime.
In particular problem analogous to \eqref{eq formulation of the problem - equations}, but for Newtonian, compressible fluids was analysed in \cite{carrillo.karper.trivisa-DynamicsFluidParticle-2011}, where both existence and time asymptotics to stationary state were shown. 
Later in \cite{ballew.trivisa-WeaklyDissipativeSolutions-2013} relative entropy method was used to establish weak-strong uniqueness result.
There are also further generalisations of this model, for example in \cite{lu.pokorny-GlobalExistenceLarge-2020} there is shown the existence of weak solutions for simplified Oldroyd-B model.

In \cite{carrillo.goudon-StabilityAsymptoticAnalysis-2006} a general version of equation \eqref{eq introduction vlasov-fokker-planck} (that is with independent $\varepsilon_1$, $\varepsilon_2$, $\varepsilon$) coupled with compressible Newtonian fluid is analysed. In particular \cite[Sec. 4.2--4.3]{carrillo.goudon-StabilityAsymptoticAnalysis-2006} covers limits known as flowing regime and bubbling regime.
On the other hand in \cite{goudon.jabin.vasseur-HydrodynamicLimitVlasovNavierStokes-2004} and \cite{goudon.jabin.vasseur-HydrodynamicLimitVlasovNavierStokes-2004a} there are considered limits to the equations of type \eqref{eq introduction vlasov-fokker-planck} coupled with incompressible Newtonian fluids. The first paper is devoted to light particle regime (the momentum of particles is negligible and the flow of particles is driven by the Smoluchowski equation), whereas the second paper considers fine particle regime (particles contribute to the momentum and their flow is driven by the continuity equation).

The other way to consider interaction of two 'species' is to look on it as on two fluid system governed by the same velocity. Here we refer the reader to  \cite{novotny.pokorny-WeakSolutionsCompressible-2020} for example, where the existence of weak solutions was shown. See also \cite{maltese.michalek.mucha.novotny.pokorny.zatorska-ExistenceWeakSolutions-2016}, where authors considered the case of negligible conductivity, what reduces the evolution of the entropy to the transport of the product of the density and the entropy.

Our aim is to generalise existence theory for the problem of interaction or particles and fluid to the case of incompressible, non-Newtonian fluids, where particle motion is governed by the Smoluchowski type equation. 
The case where such interaction is described with help of the Cucker--Smale flocking model coupled with the incompressible non-Newtonian fluid was considered in  \cite{mucha.peszek.pokorny-FlockingParticlesNonNewtonian-2018}, where authors showed the existence of strong 
solutions and long time behaviour for $p\geq \frac{11}{5}$ in 3D torus with the assumption of small initial data.
In \cite{choi.jung.wroblewska-kaminska-CoupledVlasovNonNewtonian-2027} authors cover existence of solutions to the interaction between non-Newtonian fluid and particles evolving by a Vlasov equation on 3D periodic domain. They proved global in time existence for $p>\frac{8}{5}$ and large time asympthotics for $p\geq \frac{6}{5}$ for particle density uniformly bounded in time.

The problem of interaction between Newtonian, compressible fluid and particles driven by the Smoluchowski equation was considered in \cite{song.liu-ExistenceSolutionsShear-2018}, where the global existence of strong solutions in two-dimensional case was proven. It is also worth mentioning, that in the papers \cite{song.liu-ExistenceSolutionsShear-2018} and
\cite{song.chen.yan.chen-ExistenceSolutionsShear-2020} for one-dimensional spacial domain there was shown the existence of strong solutions of the Navier--Stokes--Smoluchowski system with non-Newtonian stress tensor, coupled with the equation for non-Newtonian gravity potential.

Up to our knowledge in the literature there is a lack of result which would give the analysis of the Navier--Stokes--Smoluchowski type system with incompressible, non-Newtonian fluid in more general dimension $N$.  

\subsection{Structure of the paper}
In Section \ref{sec the basis} we start with preliminaries, which we need to state our existence result formulated in Section \ref{sec formulation of the problem} as theorem \ref{thm main theorem}.

We prove the existence of solutions by Galerkin method.
In Section \ref{sec approximated solutions} we show the construction and the existence of approximated solutions. We start by defining proper family of subspaces $\qty{H_n}_{n\in \mathbb{N}}$ for approximated velocities in Section \ref{sec approximated solutions - basis} and defining approximated solutions in Section \ref{sec equations for approximated solutions}. Then in Section \ref{sec approximated solutions as fixed points} we reduce the problem of existence of approximated solutions in $H_n$ into a problem of finding a fixed point of the operator $\Lambda_n$. Every operator $\Lambda_n$ consists of three others, related respectively to the continuity, momentum and Smoluchowski equation. The existence of these operators is shown in Section \ref{sec existance of the operators}. As a first we construct the operator related to continuity equation giving us the fluid density using method of characteristics, then find out particles density by discretisation  in time of the Smoluchowski equation, and finally to find out fluid velocity  we reduce the momentum to the ODE problem, which can be solved by the Carathéodory existence theorem.
In Section \ref{sec existance of a fixed point} we use estimates analogous to the energy estimates, to get boundedness and compactness of the operators $\Lambda_n$ and we apply Schauder fixed point theorem to show existence of fixed points of operators $\Lambda_n$, what gives existence of approximated solutions as well.

In Section \ref{sec convergence of approximated solutions} we show convergence of approximated solutions to a weak solution of the problem \eqref{eq formulation of the problem - equations}. In Section \ref{sec energy estimates} we start by showing energy estimates and using them to get uniform w.r.t. $n$ boundedness of functions $\rho_n$, $v_n$ and $\eta_n$ in proper spaces. 
Then in Section \ref{sec limit continuity equation} we recall methods of Lions \cite{lions-MathematicalTopicsFluid-1996} to claim convergence in the continuity equation.
In Section \ref{sec limit smoluchowski equation} we show compactness of $\eta_n$ to pass with non-linearity in the  Smoluchowski equation. Finally in Section \ref{sec limit momentum equation} we show convergence in nonlinear terms in the  momentum equation by methods analogous to \cite{frehse.ruzicka-NonhomogeneousGeneralizedNewtonian-2008}.

\section{Main result}
\subsection{Preliminaries}
\label{sec the basis}
Before we formulate the problem we need to introduce spaces in which we are going to look for solutions. By $L^p(\Omega)$ we denote standard Lebesgue spaces on the set $\Omega$ with $p\in [1,\infty]$, by $AC$ we mean absolutely continuous functions, and by $L^p(0,T;X)$ we denote standard Bochner type space on the time interval $(0,T)$ with values in Banach space $X$. We look for incompressible solutions and incompressibility preserves boundedness of density, hence boundedness of kinetic energy is related to boundedness of $L^2$-norm of velocity. Therefore we
look for a velocity vector field $v:[0,I]\to H$, where $H$ represents divergence-free functions from $L^2(\Omega)$. Further in the paper we will find out that values of $v$ also belong to the Sobolev space $W^{1,p}(\Omega)$. 
Therefore denoting the space of smooth, compactly supported functions by $\mathcal{D}(\Omega)$, we define the following spaces:
\begin{align}
	\mathcal{V}&\coloneqq \qty{\psi\in \mathcal{D}(\Omega):\Div\psi=0},\\
	H&\coloneqq \textrm{the closure of $\mathcal{V}$ w.r.t. }\norm{\cdot}_{L^2(\Omega)},\\
	V_p&\coloneqq \textrm{the closure of $\mathcal{V}$ w.r.t. }\norm{\grad \cdot}_{L^p(\Omega)}.
\end{align}
$H$ is a Hilbert subspace of $L^2(\Omega)$. 

Further in the paper we use the notation:
\begin{equation}
	\braket{f}{g}\coloneqq \int_{\Omega}f(x)g(x)\dd{x}.
\end{equation}
In case $f,g\in L^2(\Omega)$ this notation stands for scalar product, in particular it denotes the scalar product in $H$, but we will abuse this notation in case when functions $f,g$ belong to dual spaces:
\begin{equation}
	\begin{aligned}
		\frac{1}{p}&+\frac{1}{p'}=1,
		&
		\forall_{f\in L^p(\Omega)}&\forall_{g\in L^{p'}(\Omega)}
		&
		\braket{f}{g}&\coloneqq \int_{\Omega}f(x)g(x)\dd{x}.
	\end{aligned}
\end{equation}
Furthermore if $f,g$ are vectors or tensors then we define pointwise scalar product and also abuse the above notation to write:
\begin{equation}
	\begin{aligned}
		f,g&\in \Omega \to \mathbb{R}^N
		&
		&\hence 
		&
		f(x)\cdot g(x)&=\sum_{i=1}^Nf_i(x)g_i(x),
		&
		\braket{f}{g}&\coloneqq \sum_{i=1}^N \braket{f_i}{g_i}
		=
		\int_{\Omega}f(x)\cdot g(x)\dd{x},
		\\
		f,g&:\Omega \to \mathbb{R}^{N\times N}
		&
		&\hence 
		&
		f(x): g(x)&=\smashoperator{\sum_{i,j=1}^N}f_{ij}(x)g_{ij}(x),
		&
		\braket{f}{g}&\coloneqq \smashoperator{\sum_{i,j=1}^N} \braket{f_{ij}}{g_{ij}}
		=
		\int_{\Omega}f(x):g(x)\dd{x}.
	\end{aligned}
\end{equation}
The space dual to the Sobolov space we denote as:
\begin{align}
	W^{-k,p'}(\Omega)&\coloneqq \pqty{W^{k,p}(\Omega)}^*.
\end{align}
For Banach spaces $X,Y$ by $X\hookrightarrow Y$ we mean continuous embedding of the space $X$ into $Y$ and we use $X\hookrightarrow\hookrightarrow Y$ to denote compact embedding. 
For a family of functions $\qty{f_n}\subset X$ if $\qty{f_n}$ is uniformly w.r.t. $n$ bounded in the norm $\norm{\cdot}_X$, then we write $f_n\in_b X$.

\subsection{Formulation of the problem}
\label{sec formulation of the problem}
We are looking for a triple of functions $(\rho,v,\eta)$
\begin{align}
	\rho&:\pqty{0,T}\times \Omega\to \mathbb{R},\\
	v&:\pqty{0,T}\times \Omega\to \mathbb{R}^N,\\
	\eta&:\pqty{0,T}\times \Omega\to \mathbb{R},
\end{align}
such that they are a solution for the system of equations \eqref{eq formulation of the problem - equations} on the bounded spacial domain $\Omega\subset \mathbb{R}^N$ with $C^2$-boundary and on the time interval $I=[0,T]$. 
We assume, that the velocity $v$ satisfies no-slip boundary condition, whereas for $\eta$ we assume no flow through the boundary:
\begin{align}
	\label{eq formulation of the problem - boundary conditions}
	\eval{v}_{\partial\Omega}&=0,
	&
	(\eta v-\eta \grad\Phi-\grad \eta)\cdot \nu&=0
	\quad\hence\quad
	\partial_{\nu}\eta =-\eta\grad\Phi\cdot \nu,
\end{align}
where $\nu:\partial\Omega \to \mathbb{R}^N$ is a normal vector of the boundary.
We impose the following restrictions on the initial conditions:
\begin{subequations}
	\label{asm initial conditions all}
	\noeqref{asm initial condition on rho}
	\noeqref{asm initial condition on v}
	\noeqref{asm initial condition on eta}
	\begin{align}
		\rho(0)=\rho_0&\in L^{\infty}(\Omega),\quad 
		\exists_{\rho_{min},\rho_{max}\in \mathbb{R}}
		\quad
		0<\rho_{min}\leq \rho_0\leq \rho_{max}<\infty,
		\label{asm initial condition on rho}
		\\
		v(0)=v_0&\in H,
		\label{asm initial condition on v}
		\\
		\eta(0)=\eta_0&\in L_+^{r_{}}(\Omega)
		\textrm{ for some }r>1,
		\textrm{ what gives}\quad
		\int_{\Omega}\eta_0\ln\eta_0\dd{x}<\infty.
		\label{asm initial condition on eta}
	\end{align}
\end{subequations}
When it comes to the potential $\Phi$ we assume that
\begin{gather}
	\label{asm conditions on the potential}
	\begin{aligned}
		\Phi&:\Omega\to \mathbb{R},\\
		\Phi&\in W^{1,\infty}(\Omega),\\
		\exists_{\epsilon>0}\quad 
		\grad\Phi &\in W^{1,1+\epsilon}(\Omega).
	\end{aligned}
\end{gather}
The second condition is needed to assert that $\Phi$ is Lipschitz, while the third (by \cite[Lem. 1.46]{novotny.straskraba-IntroductionMathematicalTheory-2004}) gives that $\grad\Phi$ is well defined up to a boundary in the sense of traces (the second condition gives that $\grad{\Phi}$ is bounded on the boundary as well). 

When it comes to the properties of the stress tensor $S$, we assume (similarly to \cite[Sec. 1]{frehse.ruzicka-NonhomogeneousGeneralizedNewtonian-2008}) that:
\begin{equation}
	\begin{aligned}
		S:\left[0,\infty\right)\times \mathbb{R}^{N\times N}& \to  \mathbb{R}^{N\times N},
		\\
		S(\rho,Dv)&=\mu(\rho)T(Dv),
		\\
		T(Dv)&=\phi'(\abs{Dv})\frac{Dv}{\abs{Dv}}
	\end{aligned}
	\label{asm assumption on stress tensor}
\end{equation}
where $\mu$ is a monotonic, continuous function of the density:
\begin{gather}
	\mu:[0,\infty)\to[0,\infty)
	\qquad
	\mu(0)=0,
	\qquad
	\mu((0,\infty))\subset (0,\infty),
\end{gather}
and $\phi$ satisfies the following conditions:
\begin{enumerate}
	\item $\phi\in C^1$.
	\item $\phi$ satisfies $\Delta_2$ condition, that is:
	\begin{equation}
		\exists_{c_1,c_2>0}\forall_{x\in (0,\infty)}\quad
		c_1 \phi(x)\leq \phi(2x) \leq c_2\phi(x).
	\end{equation}
	\item $\phi$ gives a Luxemburg norm equivalent to $L^p(\Omega)$.
	\item $\phi$ is uniformly convex.
	\item There exist constants ${c_{min}, c_{max}, \kappa>0}$ such that:
	\begin{align}
		c_{min}\abs{Dv}^p\leq  \phi'(\abs{Dv})\frac{Dv}{\abs{Dv}}:Dv \leq c_{max}
		(\kappa +\abs{Dv})^{p-2}\abs{Dv}^2,
		\label{eq stress tensor estimates in Lp}
		\\
		\abs{\phi'(\abs{Dv})\frac{Dv}{\abs{Dv}}:Du}
		\leq 
		c_{max}(\kappa +\abs{Dv})^{p-2}\abs{Dv}\abs{Du}.
		\label{eq stress tensor estimates on product}
	\end{align}
\end{enumerate}
\begin{definition}
	\label{def formulation of the problem}
	We say, that a triple $(\rho,v,\eta)$ is a weak solution to the set of equations \eqref{eq formulation of the problem - equations}, with initial conditions $(\rho_0,v_0,\eta_0)$ and with no flow through the boundary if all of the below integrals are well defined and $(\rho,v,\eta)$ satisfies the following conditions:
	\begin{enumerate}
		\item The continuity equation \eqref{eq formulation of the problem - equations - rho} is satisfied in weak sense:
		\begin{gather}
			\forall_{\varphi\in C_0^1({[0,T)}\times \bar{\Omega})}
			\quad
			\int_0^T\int_{\Omega}
			\rho\partial_t\varphi
			\dd{x}\dd{t}
			+
			\int_0^T\int_{\Omega}
			\rho u\cdot\grad_x\varphi
			\dd{x}\dd{t}
			=
			-\int_{\Omega}\rho(0)\varphi(0)\dd{x}.
			\label{eq weak formulation of the problem - equations - rho}
		\end{gather}
		\item The momentum equation \eqref{eq formulation of the problem - equations - v} is satisfied in weak sense:
		\begin{multline}
			\forall_{\varphi\in C_0^1({[0,T)}\times \Omega;\mathbb{R}^N)}
			\quad
			\int_0^T\int_{\Omega}
			\rho v\partial_t\varphi\dd{x}\dd{t}
			+
			\int_0^T\int_{\Omega}
			\rho v\otimes v:D{\varphi}\dd{x}\dd{t}
			-
			\int_0^T\int_{\Omega}
			S(\rho,Dv):D{\varphi}\dd{x}\dd{t}
			=\\=
			-\int_{\Omega}\rho(0)v(0)\varphi(0)\dd{x}
			+
			\int_0^T\int_{\Omega}
			(\eta+\beta\rho)\grad\Phi \cdot \varphi\dd{x}\dd{t}.
			\label{eq weak formulation of the problem - equations - v}
		\end{multline}
		\item 
		\label{def formulation of the problem - Smoluchowski}
		The Smoluchowski equation \eqref{eq formulation of the problem - equations - eta} is satisfied in weak sense:
		\begin{multline}
			\forall_{\varphi\in C_0^1({[0,T)}\times \bar{\Omega})}
			\quad
			\int_0^T\int_{\Omega}
			\eta \partial_t\varphi
			\dd{x}\dd{t}
			+
			\int_0^T\int_{\Omega}
			\eta(v-\grad\Phi)\cdot\grad \varphi\dd{x}\dd{t}
			-
			\int_0^T\int_{\Omega}
			\grad\eta\cdot\grad\varphi\dd{x}\dd{t}
			=\\=
			-\int_{\Omega}\eta(0)\varphi(0)\dd{x}.
			\label{eq weak formulation of the problem - equations - eta}
		\end{multline}
		\item The velocity vector field $v$ is divergence-free (as stated in \eqref{eq formulation of the problem - equations - incompressibility}) and $v:I\to H$.
		\item The velocity vector field $v$ and particles' density $\eta$ satisfy boundary conditions \eqref{eq formulation of the problem - boundary conditions} in the sense of traces.
	\end{enumerate}
\end{definition}
Our main existence result then is formulated as follows:
\begin{theorem}
	\label{thm main theorem}
	If initial conditions $\rho_0$, $v_0$, $\eta_0$ satisfy 
	\eqref{asm initial conditions all},
	the potential $\Phi$ satisfies \eqref{asm conditions on the potential},
	the stress tensor $S$ satisfies \eqref{asm assumption on stress tensor}, \eqref{eq stress tensor estimates in Lp}, \eqref{eq stress tensor estimates on product},
	$\Omega\subset \mathbb{R}^N$ is open, bounded domain with boundary of class $C^2$,
	with $N\leq 4$, exponent $p\geq \max\pqty{\frac{3N+2}{N+2},2}$,
	then there exists a solution $(\rho,v,\eta)$ to the problem \eqref{eq formulation of the problem - equations} with no flow through the boundary condition \eqref{eq formulation of the problem - boundary conditions} in the sense of definition \ref{def formulation of the problem} and functions $(\rho,v,\eta)$ satisfy:
	\begin{align}
		\rho&\in L^{\infty}(I;L^{\infty}(\Omega)),\quad 0<\rho_{min}\leq \rho\leq \rho_{max}<\infty,
		\label{thm rho in L{infty}(I;L{infty})}
		\\
		\forall_{r\in \left[1,\infty\right)}
		\quad
		\rho &\in C(I;L^r(\Omega)),
		\label{thm rho in C{infty}(I;L{r})}
		\\
		v&\in L^{\infty}(I;H)\cap L^p(I;V_p) \subset L^{\infty}(I;L^2(\Omega))\cap L^p(I;W^{1,p}(\Omega)),
		\label{thm v in L{infty}(I;L{2})cap L{p}(I;W{1,p})}
		\\	
		\eta&\in L^{\infty}(I;L^1(\Omega))\cap L^1(I;L^{\NnadNminusDwa}(\Omega))\cap 
		L^{2}\pqty{I;W^{1,1}(\Omega)}
		\cap
		L^{1}\pqty{I;W^{1,\NnadNminusJeden}(\Omega)},
		\label{thm eta in L^infty(I;L^1)cap...}
	\end{align}
	where $\NnadNminusDwa$, $\NnadNminusJeden$ depends on the dimension $N$:
	\begin{align}
		\begin{cases}
			\NnadNminusDwa&\in \left[1,\infty\right),
			\\
			\NnadNminusJeden&\in \left[1,\infty\right),
		\end{cases}
		\quad\textrm{for }N&=1,
		&
		\begin{cases}
			\NnadNminusDwa&\in \left[1,\infty\right),
			\\
			\NnadNminusJeden&\in \left[1,2\right),
		\end{cases}
		\quad\textrm{for }N&=2,
		&
		\begin{cases}
			\NnadNminusDwa&=\frac{N}{N-2},
			\\
			\NnadNminusJeden&=\frac{N}{N-1},
		\end{cases}
		\quad\textrm{for }N&\in\qty{3,4}.
		\label{eq values of q_1 and q_2}
	\end{align}
	If additionally $\eta_0\in L^2(\Omega)$, then solutions exists for all $N\in \mathbb{N}^+$ and:
	\begin{equation}
	    \eta\in L^{\infty}(I,L^2(\Omega))\cap L^2(I,W^{1,2}(\Omega)).
	    \label{thm eta in L^infty(I;L^2)cap...}
	\end{equation}
\end{theorem}	
In cases $N=1,2$ we wrote, that $\NnadNminusDwa$, $\NnadNminusJeden$ belong to the intervals to emphasise, that the estimates \eqref{thm eta in L^infty(I;L^1)cap...} are satisfied for all values of $\NnadNminusDwa$, $\NnadNminusJeden$ from the intervals, but without the upper bounds.
	
\section{Approximated solutions}
\label{sec approximated solutions}
In order to prove theorem~\ref{thm main theorem} we will start with construction of the approximation to our problem. 
\subsection{The basis}
\label{sec approximated solutions - basis}
We will approximate the velocity field function $v$ with functions $v_n$ in finite dimensional subspaces of $H$ denoted as $H_n$ (where $n$ is the dimension of $H_n$). By definition smooth functions are dense in $H$, so we can assume that functions from $H_n$ are of higher regularity than functions from $H$. In particular we will use basis given by the lemma:
\begin{lemma}[{\cite[Thm. 4.11]{malek.necas.rokyta.ruzicka-WeakMeasurevaluedSolutions-1996}}]
	\label{lem existance of orthonormal basis}
	If we define the space:
	\begin{equation}
		V^s\coloneqq 
		\textrm{the closure of $\mathcal{V}$ w.r.t. }\norm{\cdot}_{W^{s,2}(\Omega)}
		\textrm{ with the scalar product}
		\quad
		\braket{f }{g}_{W^{s,2}(\Omega)}
		=
		\braket{f}{g}+\sum_{k=1}^s\braket{\grad^k f}{\grad^k g},
	\end{equation}
	then there exists a family of functions $\qty{\omega_r}_{r=1}^{\infty}$ and a family of corresponding values $\qty{\lambda_r}_{r=1}^{\infty}$, such that:
	\begin{enumerate}
		\item $\omega_r\in V^s$,
		\item $\forall_{\varphi\in V^s}\quad 
		\braket{\omega_r}{\varphi}
		=
		\lambda_r\braket{\omega_r}{\varphi}_{W^{s,2}(\Omega)}$,
		\item $\forall_{r,k}\quad\braket{\omega_r}{\omega_k}=\delta_{rk}$, that is $\omega_r$ are orthonormal in $L^2(\Omega)$,
		\item $\forall_{r,k}\quad\braket{\omega_r}{\omega_k}_{W^{s,2}(\Omega)}=\lambda_r\delta_{rk}$, that is $\omega_r$ are orthogonal in $V^s(\Omega)$,
		\item the family $\qty{\omega_r}_{r=1}^{\infty}$ forms a basis of $V^s$.
	\end{enumerate}
\end{lemma} 
If we choose sufficiently large $s$, then we get from Sobolev embeddings, that:
\begin{equation}
	V^s\hookrightarrow W^{s,2}(\Omega)\hookrightarrow W^{1,\infty}(\Omega)\hookrightarrow W^{1,p}(\Omega).
\end{equation}
This way we can approximate solutions with Lipschitz functions ($W^{1,\infty}(\Omega)$ are Lipschitz and bounded up to a set of measure zero, as long as boundary $\partial\Omega$ is sufficiently smooth). 
\subsection{The equations for approximated solutions}
\label{sec equations for approximated solutions}
Functions $\qty{\omega_r}_{r=1}^{\infty}$ given by lemma \ref{lem existance of orthonormal basis} form an orthonormal basis of $H$, so we define its subspaces $H_n$ and projections $P_n$:
\begin{align}
	H_n&\coloneqq\spanv\qty{\omega_1,...,\omega_n},\\
	P_n&:H\to H_n,\\
	\forall_{u\in H}
	\quad
	P_n&(u)=\sum_{i=1}^n\braket{u}{\omega_i}\omega_i.
\end{align}
We are going to look for approximated solutions in the form:
\begin{align}
	v_n(t,\cdot)&:I\to H_n,\\
	v_n(t,x)&=\sum_{i=1}^nc_i(t)\omega_i(x),
	\quad c_i\in AC\pqty{0,T;\mathbb{R}}
	\\
	v_n&\in L^q(I;H_n)\textrm{ with $q>1$ to be specified later}.
\end{align}
In order to get equations for approximated solutions we take the continuity equation \eqref{eq formulation of the problem - equations - rho} and the Smoluchowski equation \eqref{eq formulation of the problem - equations - eta} unchanged: 
\begin{subequations}
\label{eq equations for approximated solutions}
	\noeqref{eq approximation of continuity equation for rho}
	\noeqref{eq approximation of continuity equation for eta}
	\noeqref{eq approximation of momentum equation}
	\noeqref{eq approximation of momentum equation v2}
\begin{align}
	\partial_t\rho_n+\Div(\rho_n v_n)&=0,
	\label{eq approximation of continuity equation for rho}
	\\
	\partial_t\eta_n+\Div(\eta_n(v_n-\grad \Phi))-\Laplacian \eta_n&=0
	\label{eq approximation of continuity equation for eta}
\end{align}
and we consider those equations in weak sense as in \eqref{eq weak formulation of the problem - equations - rho} and \eqref{eq weak formulation of the problem - equations - eta}.
Also assumptions on the basis $\qty{\omega_r}_{r=1}^{\infty}$ guarantee that approximations satisfy incompressibility condition \eqref{eq formulation of the problem - equations - incompressibility}. The momentum equation 
\eqref{eq weak formulation of the problem - equations - v} is to be tested with the elements of the basis $\qty{\omega_1,...,\omega_n}$ of the space $H_n$:
\begin{gather}
    \forall_{k\in \qty{1,...,n}}\quad
	\braket{\rho_n\partial_tv_n}{\omega_k}
	+
	\braket{\rho_n[\grad v_n]v_n}{\omega_k}
	+
	\braket{S(\rho_n,Dv_n)}{D\omega_k}
	=
	-\braket{\qty(\eta_n+ \beta\rho_n) \grad\Phi}{\omega_k},
	\label{eq approximation of momentum equation}
	\\
	\textrm{where}\quad\forall_{j\in\qty{1,...,N}}
	\quad
	\pqty{\bqty{\grad w}u}_{j}\coloneqq \sum_{i=1}^N\bqty{\partial_iw_j}u_i.
\end{gather}
Using \eqref{eq approximation of continuity equation for rho} one can get the form equivalent to \eqref{eq approximation of momentum equation}:
\begin{align}
	\forall_{k\in \qty{1,...,n}}&&
	\braket{\partial_t(\rho_nv_n)}{\omega_k}
	-
	\braket{\rho_nv_n\otimes v_n}{\grad\omega_k}
	+
	\braket{S(\rho_n,Dv_n)}{D\omega_k}
	&=
	-\braket{\qty(\eta_n+ \beta\rho_n) \grad\Phi}{\omega_k}.
	\label{eq approximation of momentum equation v2}
\end{align}
\end{subequations}
When it comes to the initial conditions we assume:
\begin{assumption}\,
\label{asmp initial conditions for approximated solutions}
\begin{enumerate}
	\item $v_n(0)=v_{n,0}\coloneqq P_n(v_0)$,
	\item $\rho_n(0)=\rho_{n,0}$ are smooth and 
	\begin{equation}
		\forall_{r\in [1,\infty)} \quad
		\rho_{n,0}\to \rho_0 \textrm{ in }L^{r}(\Omega).
		\label{rho0 converges strongly}
	\end{equation} 
	For example one can take $\rho_0$ convoluted with a standard smoothing kernel $\varphi_{\epsilon}\in C_0^{\infty}(\mathbb{R}^N)$ with $\epsilon=\frac{1}{n}$, $\supp \varphi_{\epsilon}\subset B(0,\epsilon)$, $\int_{\mathbb{R}^N} \varphi_\epsilon \dd{x}=1$.
	Notice that $\rho_{0}$ can be extended outside of $\Omega$ by a function bounded from below and from above by $\rho_{min}$ and $\rho_{max}$. Therefore  without loss of generality we can assume that $\rho_{n,0}$ is bounded from below and above by $\rho_{n,min}$, $\rho_{n,max}$ such that:
	\begin{equation}
		0<\rho_{min}
		\leq 
		\rho_{n,min}
		\coloneqq
		\inf_{x\in\Omega}\rho_{n,0}(x)
		\leq 
		\rho_{n,0}
		\leq
		\sup_{x\in\Omega}\rho_{n,0}(x)
		\eqqcolon
		\rho_{n,max}
		\leq 
		\rho_{max}
		<
		\infty.
		\label{rho_n0 is bounded from below and above}
	\end{equation}
	\item $\eta_n(0)=\eta_{n,0}$ are smooth, non-negative, each of them separately is bounded from below by positive constant, they converge strongly to $\eta_0$ in $L^r(\Omega)$ for certain $r>1$ and their integrals $\int \eta_{0,n}\ln\eta_{0,n}$ are uniformly bounded w.r.t. $n$.
	For example one can take functions $x\mapsto\max\qty(\frac{1}{n},\eta_0(x))$ convoluted with $\varphi_{\frac{1}{n}}$ (the smoothing kernel as above).
\end{enumerate}
\end{assumption}
We also keep boundary conditions for $\eta_n$: $\grad\eta_n\cdot \nu=-\eta_n\grad{\Phi}\cdot \nu$. No-slip boundary conditions for $v_n$ are satisfied because of properly chosen basis.

\subsection{Approximated solutions as fixed points of the operators}
\label{sec approximated solutions as fixed points}
We would like show existence of approximated equations by the fixed point argument. 
To this end let us decouple equations
\eqref{eq approximation of continuity equation for rho},
\eqref{eq approximation of continuity equation for eta}, and
\eqref{eq approximation of momentum equation} 
by changing a few instances of $v_n$ with $u_n$ as below:
\begin{subequations}
\label{eq for operator}
\noeqref{eq continuity equation for rho for operator}
\noeqref{eq continuity equation for eta for operator}
\noeqref{eq momentum equation for operator}
\begin{align}
	\partial_t\tilde{\rho}_n+\Div(\tilde{\rho}_n u_n)&=0,
	\label{eq continuity equation for rho for operator}
\\
	\partial_t\tilde{\eta}_n
	+
	\Div(\tilde{\eta}_n(u_n-\grad \Phi))
	-\Laplacian \tilde{\eta}_n&=0,
	\label{eq continuity equation for eta for operator}
\\
	\forall_{k\in \qty{1,...,{n}}}\quad
	\braket{\tilde{\rho}_n\partial_t\tilde{v}_n}{\omega_k}
	+
	\braket{\tilde{\rho}_n[\grad \tilde{v}_n]u_n}{\omega_k}
	+
	\braket{S(\tilde{\rho}_n,D\tilde{v}_n)}{D\omega_k}
	&=
	-\braket{(\tilde{\eta}_n+ \beta\tilde{\rho}_n) \grad \Phi}{\omega_k},
	\label{eq momentum equation for operator}
\end{align}
\end{subequations}
with the same boundary and initial conditions as in Section \ref{sec equations for approximated solutions}.
Let us notice that if $\tilde{v}_n=u_n$, then functions $(\tilde{\rho}_n,\tilde{v}_n,\tilde{\eta}_n)$ satisfy equations \eqref{eq approximation of continuity equation for rho}, \eqref{eq approximation of continuity equation for eta} and \eqref{eq approximation of momentum equation} and that would mean they are approximated solutions $({\rho}_n,{v}_n,{\eta}_n)=(\tilde{\rho}_n,\tilde{v}_n,\tilde{\eta}_n)$.
Keeping that in mind we can define operators, whose fixed points will give approximated solutions.
\begin{definition}
	For every $n\in \mathbb{N}$ and for given initial conditions $\rho_{n,0},v_{n,0},\eta_{n,0}$ we define operators $\Lambda_{n,\rho}$, $\Lambda_{n,\eta}$, $\Lambda_{n,v}$ and $\Lambda_n$ such that:
	\begin{enumerate}
		\item $\Lambda_{n,\rho}$ for a given $u_n$ returns a solution $\tilde{\rho}_n$ of equation \eqref{eq continuity equation for rho for operator}.
		\item $\Lambda_{n,\eta}$ for a given $u_n$ returns a solution $\tilde{\eta}_n$ of equation \eqref{eq continuity equation for eta for operator}.
		\item $\Lambda_{n,v}$ for a given $u_n$, $\tilde{\rho}_n$ and $\tilde{\eta}_n$, returns a solution $\tilde{v}_n$ of equation \eqref{eq momentum equation for operator}.
	\end{enumerate}
	That is:
	\begin{align}
		\tilde{\rho}_n&=\Lambda_{n,\rho}(u_n),	&
		\tilde{\eta}_n&=\Lambda_{n,\eta}(u_n),	&
		\tilde{v}_n&=\Lambda_{n,v}(\tilde{\rho}_n, u_n, \tilde{\eta}_n).
	\end{align}
	In particular a composition of those operators gives:
	\begin{equation}
		\Lambda_n(u_n)=\Lambda_{n,v}(\Lambda_{n,\rho}(u_n),u_n,\Lambda_{n,\eta}(u_n)).
		\label{eq definition of lambda n}
	\end{equation}
\end{definition} 
It is sufficient to consider operator $\Lambda_{n,v}$ only on triples $(\Lambda_{n,\rho}(u_n),u_n,\Lambda_{n,\eta}(u_n))$, that is this operator even might not be well defined for other triples and still it would not invalidate reasoning.
Therefore from now on we restrain ourselves to considering only operators $\Lambda_{n,\rho}$, $\Lambda_{n,\eta}$ and $\Lambda_n$.
In order to prove the existence of approximated solutions it is sufficient to prove the following two lemmas: 
\begin{lemma}
	\label{lem existance of the operators}
	Operators $\Lambda_{n,\rho}$, $\Lambda_{n,\eta}$  and $\Lambda_{n}$, which are set above, are well defined on $L^r(I;H_n)$ for $r=\max(p,2p')$.
\end{lemma}
\begin{lemma}
	\label{lem existance of a fixed point}
	Operator $\Lambda_n$ has a fixed point.
\end{lemma}
The proofs of lemma \ref{lem existance of the operators} and lemma \ref{lem existance of a fixed point}  are carried out in  Section \ref{sec existance of the operators} and Section \ref{sec existance of a fixed point} respectively.
\subsection{Existence of the operators}
\label{sec existance of the operators}
\subsubsection{Existence of \texorpdfstring{$\Lambda_{n,\rho}$}{Lambda\_\{n,rho\}}}
We are looking for the operator $\Lambda_{n,\rho}$ defined on $L^r(I;H_n)$,
yet we know, that $H_n$ consists of divergence free functions, so this is just a problem of finding a solution to the continuity equation for a given divergence-free vector field. 
For this we may recall the following result:
\begin{lemma}
	\label{lem existance of the operator for rho}
	Assume $u\in L^1\qty(I;\qty{\psi\in W_0^{1,\infty}(\Omega,\mathbb{R}^3): \Div \psi =0})$ and $\rho_0 \in C(\Omega)$ and set $y(t,x_0)$ as a solution to ODE:
	\begin{align}
		\dv{y(t,x_0)}{t}&=u(t,y(t,x_0)),\\
		y(0,x_0)&=x_0,
	\end{align}
	then the density:
	\begin{equation}
		\rho(t,y(t,x_0))=\rho(0,x_0)
	\end{equation}
	solves the continuity equation \eqref{eq continuity equation for rho for operator}.
\end{lemma}
Lemma \ref{lem existance of the operator for rho} requires a few comments:

	Existence of $y$ is a consequence of the Carathéodory theorem and to get this, it is sufficient to assume that $u\in L^1$ with respect to time. This also gives absolute continuity of $y$.
	Assumption that $u(t)\in  W_0^{1,\infty}(\Omega,\mathbb{R}^3)$ guaranties uniqueness, as in order to get uniqueness one needs Lipschitz continuity of $u$ with respect to space. As $u$ is equal to zero on the boundary, we also know that trajectories on the boundary are constant and unique: no trajectory goes through the boundary, no trajectory leaves the boundary, no trajectory starting from the interior can reach the boundary (in finite time).
	We have an embedding $L^{r}(I;H_n)\subset L^1\qty(I;\qty{\psi\in W_0^{1,\infty}(\Omega,\mathbb{R}^3): \Div \psi =0})$, hence lemma \ref{lem existance of the operator for rho} gives that the operator $\Lambda_{n,\rho}$ is well defined on $L^r(I;H_n)$ and consequently for every $u_n\in L^r(I;H_n)$ there exists $\tilde{\rho}_n=\Lambda_{n,\rho}(u_n)$, which satisfies \eqref{eq continuity equation for rho for operator}.
\begin{note}
	\label{note rho is bounded from below}
	The density $\rho_n$ at time $t$ satisfies $\rho_n(t,y(t,x_0))=\rho_n(0,x_0)$ so in particular it is bounded from below by infimum of $\rho_{n,0}(x)$ which by assumption \eqref{rho_n0 is bounded from below and above} is bounded from below by a positive constant. Similarly $\rho_n(t,y(t,x_0))$ is bounded from above by supremum of $\rho_{n,0}(x)$, which also is finite by assumption \eqref{rho_n0 is bounded from below and above}. Therefore:
	\begin{equation}
		\rho_{min}\leq \rho_{n,min} \leq \rho_n(t,x) \leq \rho_{n,max}\leq \rho_{max}.
		\label{rho_n is bounded from below and above}
	\end{equation}
\end{note}
\subsubsection{Existence of \texorpdfstring{$\Lambda_{n,\eta}$}{Lambda\_\{n,eta\}}}
\label{sec existance of lambda n eta}
We need to solve the problem:
\begin{align}
\begin{aligned}
	\partial_t\tilde{\eta}_n+\Div(\tilde{\eta}_n(u_n-\grad \Phi))
	-\Laplacian \tilde{\eta}_n&=0&&\textrm{ on }\Omega,
	\\
	\partial_{\nu}\eta_n&=-\eta_n\grad{\Phi}\cdot \nu&&\textrm{ in }\partial\Omega,
\end{aligned}
\label{eq smoluchowski for Lambda n eta}
\end{align}
for given $u_n\in L^{1+\epsilon}(I;H_n)$ and $\Phi\in W^{1,\infty}(\Omega)\cap W^{2,1+\varepsilon}(\Omega)$ with certain $\epsilon,\varepsilon>0$. 
For the analysis of the above problem with zeroth Neumann boundary condition one may see \cite[{Prop. 7.39 and Sec 7.6.3}]{novotny.straskraba-IntroductionMathematicalTheory-2004}.
In \cite{carrillo.karper.trivisa-DynamicsFluidParticle-2011}
the analogous problem for the system coupled with the classical 
Navier--Stokes equations for Newtonian fluids was considered. The authors discretised the Smoluchowski equation in time, provided energy estimates and then pass with time discretisation step to zero. 
However here we need to get solutions for the Smoluchowski equation before showing energy estimates. Therefore for the sake of completeness we will explain how to solve this problem in our case. It will require the following layers of approximations:
\begin{enumerate}
	\item Approximate $\tilde{\eta}_n=\Lambda_{\eta,n}(u_n)$ for $u_n\in L^{1+\epsilon}(I;H_n)$ with $\tilde{\eta}_{n,l}=\Lambda_{\eta,n}(u_{n,l})$ for $u_{n,l}\in C^{\infty}(I;H_n)$ and for $\Phi_l$ mollified w.r.t. $x$.
	\item Find $\tilde{\eta}_{n,l}$ using discretisation in time. That is find solutions $\tilde{\eta}_{n,l,h,k}$ (with $k\in \qty{1,...,m}$) to discretised problem with time step $h=\frac{T}{m}$. Then approximate $\tilde{\eta}_{n,l}$ with functions $\tilde{\eta}_{n,l,h}$, which are piece-wise linear on intervals $[h(k-1),hk]$.
	\item Change the problem of finding $\tilde{\eta}_{n,l,h,k}$ into a problem of finding a fixed point of a linear operator $\mathbf{T}$ (to be specified later).
\end{enumerate}
\begin{definition}[Discretised problem]
	We divide an interval $I=[0,T]$ into $m$ parts of equal lengths $h=\frac{T}{m}$. Then our discretised version of the equation takes a form:
	\begin{gather}
		\begin{aligned}
		\forall_{k\in\qty{1,...,m}}\quad
		\frac{1}{h}\qty(\tilde{\eta}_{n,l,h,k}-\tilde{\eta}_{n,l,h,k-1})+ \Div(\tilde{\eta}_{n,l,h,k}(u_{n,l}(k h)-\grad\Phi_l))&=\Laplacian \tilde{\eta}_{n,l,h,k}&&\textrm{ in }\Omega,
		\\
		\partial_{\nu}\tilde{\eta}_{n,l,h,k}&=-\tilde{\eta}_{n,l,h,k}\grad{\Phi_l}\cdot \nu&&\textrm{ on }\partial\Omega,
		\\
		\tilde{\eta}_{n,l,h,0}&=\tilde{\eta}_n(0)&&\textrm{ in } \Omega.
		\end{aligned}
		\label{eq discretised continuity equation for eta}
	\end{gather}
\end{definition}
\begin{remark}
	The point of approximating $u_n\in L^{1+\epsilon}(I;H_n)$ with $u_{n,l}\in C^{\infty}(I;H_n)$ is to make sure, that discretisation makes sense. Function $u_n$ is well defined w.r.t. time up to a set of measure 0. Functions $u_{n,l}$ are well defined everywhere and functions from $C^{\infty}(I;H_n)$ are dense in $L^{1+\epsilon}(I;H_n)$.
\end{remark}
\begin{lemma}
	If $u_{n,l}\in C^{\infty}(I;W_0^{1,\infty}(\Omega))$, $\grad \Phi_l \in W^{1,\infty}(\Omega)$, and if $\tilde{\eta}_{n,l,h,k-1}\in L^{\infty}(\Omega)$, then there exists $\tilde{\eta}_{n,l,h,k}$ such that: 
		$\tilde{\eta}_{n,l,h,k}$ satisfies \eqref{eq discretised continuity equation for eta},
		$\tilde{\eta}_{n,l,h,k}\in L^{\infty}(\Omega)$,
		$\tilde{\eta}_{n,l,h,k}\in W^{1,2}(\Omega)$,
		$\int_{\Omega}\tilde{\eta}_{n,l,h,k-1}=\int_{\Omega}\tilde{\eta}_{n,l,h,k}$.
\end{lemma}
\begin{proof}
	Similar problem, but for zeroth Neumann boundary condition was solved in \cite[Prop. 4.29]{novotny.straskraba-IntroductionMathematicalTheory-2004} using the Leray–Schauder theorem for homotopy of compact transformations	applied to the family of operators $\qty{\mathbf{T}_{\theta}}_{\theta\in [0,1]}$, which for a given $\xi$ return $\bar{\eta}_{n,l,h,k}$ which satisfies in weak sense on $\Omega$:
	\begin{align}
		-\alpha\Laplacian \bar{\eta}_{n,l,h,k}+\theta \Div(\xi u_{n,l}(kh))+\theta \frac{1}{h} \xi &=\theta \frac{1}{h} \bar{\eta}_{n,l,h,k-1},
		&
		\eval{\partial_{\nu}\bar{\eta}_{n,l,h,k}}_{\partial \Omega}&=0, 
		&
	    \alpha&>0.
	\end{align}
	In order to solve our problem one needs to repeat exactly the same reasoning with operators $\qty{\tilde{\mathbf{T}}_{\theta}}_{\theta\in [0,1]}$, which returns $\bar{\eta}_{n,l,h,k}$ satisfying in weak sense on $\Omega$:
	\begin{align}
		-\alpha\Laplacian \bar{\eta}_{n,l,h,k}+\theta \Div(\xi u_n(kh)-\xi\grad \Phi_l)+\theta \frac{1}{h} \xi &=\theta \frac{1}{h} \bar{\eta}_{n,l,h,k-1},
		&
		\eval{\partial_{\nu}\bar{\eta}_{n,l,h,k}}_{\partial \Omega} &=\eval{-\frac{1}{\alpha}\xi\grad\Phi_l\cdot \nu}_{\partial \Omega} ,
		&
		\alpha&=1.
	\end{align}
\end{proof}
Then the fixed point of $\tilde{\mathbf{T}}_1$ satisfies discretised problem \eqref{eq discretised continuity equation for eta}.
This way one can approximate $\tilde{\eta}_{n,l}$ with functions $\tilde{\eta}_{n,l,h}$, which are linear interpolations of $\tilde{\eta}_{n,l,h,k}$, that is:
\begin{align}
	\forall_{k\in\qty{0,1,...,m-1}}
	\forall_{s\in [0,1]}
	\quad
	\tilde{\eta}_{n,l,h}((k+s) h)
	&=
	(1-s)\tilde{\eta}_{n,l,h,k}+s\tilde{\eta}_{n,l,h,k+1}
	=
	\tilde{\eta}_{n,l,h,k}+s(\tilde{\eta}_{n,l,h,k+1}-\tilde{\eta}_{n,l,h,k}),
	\label{eq deinition of eta_{n,l,h}}
	\\
	\tilde{\eta}_{n,l,h,k}&=\tilde{\mathbf{T}}_1(\tilde{\eta}_{n,l,h,k}).
\end{align}
Those functions satisfy:
\begin{equation}
	\forall_{t\in ((k-1)h,kh)}
	\quad
	\pdv{}{t}\tilde{\eta}_{n,l,h}(t)=\frac{1}{h}(\tilde{\eta}_{n,m,k}-\tilde{\eta}_{n,m,k-1})
	=
	-\Div(\tilde{\eta}_{n,l,h,k}(u_n(k h)-\grad\Phi_l))
	+
	\Laplacian \tilde{\eta}_{n,l,h,k}.
\end{equation}
In order to show strong convergence $\tilde{\eta}_{n,l,h} \to \tilde{\eta}_{n,l}$ (later we will clarify in which space) we firstly need the following results on compactness: 
\begin{lemma}[Compact families of functions in $L^p({I},B)$, {\cite[Introduction]{simon-CompactSetsSpace-1986}}]
	\label{lem simon, compactness}
	Assume we have three Banach spaces $X,B,Y$, which satisfy:
	\begin{equation}
		X\hookrightarrow\hookrightarrow B\hookrightarrow Y,
	\end{equation}
	(that is $X$ is compactly embedded in $B$ and $B$ is continuously embedded in $Y$).
	Let the family $F=\qty{f_n}$ satisfy one of the following conditions:	\\
	\begin{subequations}
		for $1\leq p<\infty$:\\
		\begin{gather}
		    \left\{
			\begin{aligned}
				\exists_{q>p}
				\quad
				f_n&\in_b L^q(0,T;B),\\
				f_n&\in_b L_{loc}^1(0,T;X),\\
				\partial_tf_n&\in_b L_{loc}^1(0,T;Y),
			\end{aligned}
			\right.
			\label{eq thm simon, p<q, time derrivative in L1}
			\\
			\left\{
			\begin{aligned}
				\exists_{q>p}
				\quad
				f_n&\in_b L^q(0,T;B),\\
				f_n&\in_b L_{loc}^1(0,T;X),\\
				\sup_n\norm{\tau_hf_n-f_n}&_{L^1(t_1,t_2;Y)}\xrightarrow[h\to 0]{}0,
			\end{aligned}
			\right.
			\label{eq thm simon, p<q, time difference}
		\\
			\left\{
			\begin{aligned}
				f_n&\in_b L^p(0,T;X),\\
				\partial_tf_n&\in_b L^1(0,T;Y),
			\end{aligned}
			\right.
			\label{eq thm simon, p=q, time derrivative in L1}
			\\
			\left\{
			\begin{aligned}
				f_n&\in_b L^p(0,T;X),\\
				\sup_n\norm{\tau_hf_n-f_n}&_{L^p(0,T;Y)}\xrightarrow[h\to 0]{}0,
			\end{aligned}
			\label{eq thm simon, p=q, time difference}
			\right.
		\end{gather}
		or for $p=\infty$:
		\begin{align}
		    &\left\{
			\begin{aligned}
				f_n&\in_b L^{\infty}(0,T;X),\\
				\exists_{r>1}
				\quad
				\partial_tf_n&\in_b L^{r}(0,T;Y),\\
			\end{aligned}
			\right.
			&
			&\left\{
			\begin{aligned}
				f_n&\in_b L^{\infty}(0,T;X),\\
				\sup_n\norm{\tau_hf_n-f_n}&_{L^{\infty}(0,T;Y)}\xrightarrow[h\to 0]{}0,
			\end{aligned}
			\right.
		\end{align}
	\end{subequations}
	where $\tau_h$ denotes translation with respect to time variable $\tau_hf(x)=f(x+h)$.
	Then the family $F=\qty{f_n}$ is relatively compact in the space $L^p(I;B)$.
\end{lemma}
In our case we need conditions 
\eqref{eq thm simon, p<q, time derrivative in L1},
\eqref{eq thm simon, p<q, time difference} and \eqref{eq thm simon, p=q, time derrivative in L1},
however we present the above version for completeness.
If we test equation \eqref{eq discretised continuity equation for eta} with function $2 \tilde{\eta}_{n,l,h,k}$, sum it up over $k\in\qty{1,...,m}$, use boundary conditions \eqref{eq discretised continuity equation for eta} and $\eval{u_{n,l}}_{\partial \Omega}=0$ to integrate by parts, and use the H\"older and Young inequalities to the term $\int_{\Omega}(u_{n,l}-\grad\Phi_l)\eta_{n,l,h,k}\grad\eta_{n,l,h,k}$, then we may infer the following:
\begin{gather}
	LHS
	\coloneqq
	\norm{\tilde{\eta}_{n,l,h,m}}_{L^2(\Omega)}^2
	+
	\sum_{k=1}^m\norm{\tilde{\eta}_{n,l,h,k}-\tilde{\eta}_{n,l,h,k-1}}_{L^2(\Omega)}^2
	+
	h\sum_{k=1}^m\norm{\grad \tilde{\eta}_{n,l,h,k}}_{L^2(\Omega)}^2
	=\\=
	\int_{\Omega}\tilde{\eta}_{n,l,h,m}^2\dd{x}
	+
	\sum_{k=1}^m\int_{\Omega}\qty(\tilde{\eta}_{n,l,h,k}-\tilde{\eta}_{n,l,h,k-1})^2 \dd{x}
	+
	h\sum_{k=1}^m\int_{\Omega}\qty(\grad \tilde{\eta}_{n,l,h,k})^2\dd{x}
	\leq \\ \leq
	\int_{\Omega}\tilde{\eta}_{n,l,h,0}^2\dd{x}
	+
	h\norm{u_n-\grad\Phi_l}_{L^{\infty}(I;L^{\infty}(\Omega))}^2
	\sum_{k=1}^m\int_{\Omega}\tilde{\eta}_{n,l,h,k}^2\dd{x}
	=\\=
	\norm{\tilde{\eta}_{n,l,h,0}}_{L^2(\Omega)}^2
	+
	h\norm{u_n-\grad\Phi_l}_{L^{\infty}(I;L^{\infty}(\Omega))}^2
	\sum_{k=1}^m\norm{\tilde{\eta}_{n,l,h,k}}_{L^2(\Omega)}^2.
\end{gather}
In particular:
\begin{gather}
	\norm{\tilde{\eta}_{n,l,h,m}}_{L^2(\Omega)}^2
	\leq 
	LHS
	\leq 
	\norm{\tilde{\eta}_{n,l,h,0}}_{L^2(\Omega)}^2
	+
	h\norm{u_n-\grad\Phi_l}_{L^{\infty}(I;L^{\infty}(\Omega))}^2
	\sum_{k=1}^m\norm{\tilde{\eta}_{n,l,h,k}}_{L^2(\Omega)}^2,
	\\
	\norm{\grad\tilde{\eta}_{n,l,h}}_{L^2(I;L^2(\Omega))}
	\leq 
	c h\sum_{k=0}^m\norm{\grad \tilde{\eta}_{n,l,h,k}}_{L^2(\Omega)}^2
	\leq c \pqty{LHS + h\norm{\grad \tilde{\eta}_{n,l,h,0}}_{L^2(\Omega)}^2}.
\end{gather}
The first inequality can be used in discrete estimates analogous to the Grönwall inequality, to get:
\begin{gather}
	\sup_{k\in \qty{1,...,m}}\norm{\tilde{\eta}_{n,l,h,k}}_{L^2(\Omega)}^2
	\leq 
	C\qty(h=\frac{T}{m},\norm{u_n-\grad\Phi_l}_{L^{\infty}(I;L^{\infty}(\Omega))})
	\norm{\tilde{\eta}_{n,l,h,0}}_{L^2(\Omega)}^2,
	\\
	C\qty(h=\frac{T}{m},\norm{u_n-\grad\Phi_l}_{L^{\infty}(I;L^{\infty}(\Omega))})
	\xrightarrow{m\to \infty}
	\exp\qty(T \norm{u_n-\grad\Phi_l}_{L^{\infty}(I;L^{\infty}(\Omega))}^2),
	\\
	\norm{\grad\tilde{\eta}_{n,l,h}}_{L^2(I;L^2(\Omega))}
	\leq 
	c \norm{\tilde{\eta}_{n,l,h,0}}_{L^2(\Omega)}^2
	+
	ch\norm{\grad \tilde{\eta}_{n,l,h,0}}_{L^2(\Omega)}^2
	+
	c 
	\norm{u_n-\grad\Phi_l}_{L^{\infty}(I;L^{\infty}(\Omega))}^2 
	\qty(
	\smashoperator[r]{\sup_{k\in \qty{1,...,m}}}\norm{\tilde{\eta}_{n,l,h,k}}_{L^2(\Omega)}^2
	).
\end{gather}
By definition \eqref{eq deinition of eta_{n,l,h}} of $\tilde{\eta}_{n,l,h}$ those estimates guaranty, that:
\begin{equation}
	\tilde{\eta}_{n,l,h}\in_b L^{\infty}(I;L^2(\Omega))\cap L^{2}(I;W^{1,2}(\Omega)).
\end{equation} 
Consequently this can be used to get, that for sufficiently large $r\in \mathbb{N}$:
\begin{equation}
	\partial_t\tilde{\eta}_{n,l,h}(t)
	=
	-\Div(\tilde{\eta}_{n,l,h,k}(u_{n,l}(k h)-\grad\Phi_l))
	+
	\Laplacian \tilde{\eta}_{n,l,h,k}
	\quad \in_b \quad
	L^1(I;W^{-r,2}(\Omega)).
\end{equation}
In other words we satisfied condition 
\eqref{eq thm simon, p<q, time derrivative in L1}
with arbitrary large $q<\infty$ and with:
\begin{equation}
	X=W^{1,2}(\Omega)\hookrightarrow\hookrightarrow  B=L^2(\Omega) \hookrightarrow Y=W^{-r,2}(\Omega).
\end{equation}
Due to lemma \ref{lem simon, compactness}:
\begin{equation}
	\tilde{\eta}_{n,l,h}\to \tilde{\eta}_{n,l}\quad\textrm{ in }L^q(I;L^2(\Omega)),
\end{equation}
and this leads to the corollary:
\begin{corollary}
    Functions $\tilde{\eta}_{n,l}$ satisfy \eqref{eq smoluchowski for Lambda n eta} in the weak sense with regularised $u_{n,l}$, $\Phi_{l}$ instead of $u_n$ and $\Phi$, that is:
    \begin{align}
    \begin{aligned}
    	\partial_t\tilde{\eta}_{n,l}+\Div(\tilde{\eta}_{n,l}(u_{n,l}-\grad \Phi_l))
    	-\Laplacian \tilde{\eta}_{n,l}&=0&&\textrm{ on }\Omega,
    	\\
    	\partial_{\nu}\eta_{n,l}&=-\eta_{n,l}\grad{\Phi_l}\cdot \nu&&\textrm{ in }\partial\Omega.
    \end{aligned}
    \label{eq smoluchowski for Lambda n eta with l regularisation}
    \end{align}
\end{corollary}
\begin{lemma}
	\label{lem estimates on eta, L^2(I;W^{1,2})}
	If $\tilde{\eta}_{n,l}=\Lambda_{n,\eta}(u_{n,l})$, 
	then 
	$\tilde{\eta}_{n,l} \in L^{\infty}(I;L^2(\Omega))$, 
	$\grad\tilde{\eta}_{n,l} \in L^{2}(I;L^2(\Omega))$, 
	and as a consequence also $\tilde{\eta}_{n,l} \in L^{2}(I;W^{1,2}(\Omega))$ and:
	\begin{align}
	    \norm{\tilde{\eta}_{n,l}}_{L^{\infty}(I;L^2(\Omega))} &\leq 
		C_1\pqty{\norm{\eta_{n,0}}_{L^2(\Omega)},
		T,
		\norm{\grad{\Phi_l}}_{L^{\infty}(\Omega)}
		},
		\label{eq lem estimates on eta, L^infty(I;L^2)} 
	    \\
		\norm{\tilde{\eta}_{n,l}}_{L^2(I;W^{1,2}(\Omega))} &\leq 
		C_2\pqty{\norm{\eta_{n,0}}_{L^2(\Omega)},T,
		\norm{\grad{\Phi_l}}_{L^{\infty}(\Omega)}
		}.
		\label{eq lem estimates on eta, L^2(I;W^{1,2})} 
	\end{align}
\end{lemma}
This lemma can be proven using similar method as in \cite[Sec. 7.6.6]{novotny.straskraba-IntroductionMathematicalTheory-2004}. One needs to test the equation \eqref{eq smoluchowski for Lambda n eta with l regularisation} with $\tilde{\eta}_{n,l}$, use the fact, that $u_{n,l}$ is divergence-free and zero on the boundary, and estimate from above to get the inequality:
\begin{equation}
\dv{}{t}\norm{\tilde{\eta}_{n,l}(t)}_{L^2(\Omega)}^2
\leq 
\dv{}{t}\norm{\tilde{\eta}_{n,l}(t)}_{L^2(\Omega)}^2
+
\norm{\grad \tilde{\eta}_{n,l}(t)}_{L^2(\Omega)}^2
\leq
\norm{\tilde{\eta}_{n,l}(t)}_{L^2(\Omega)}^2
\norm{\grad{\Phi_l}}_{L^{\infty}(\Omega)}^2.
\end{equation}
Now if we integrate both sides of this inequality, then on the one hand side one can use the Gr\"onwall inequality to show that $\tilde{\eta}_{n,l}\in L^{\infty}(I;L^{2}(\Omega))$ and on the other hand one gets estimates on $\norm{\grad{\tilde{\eta}_{n,l}}}_{L^2(I;L^2(\Omega))}$.
\begin{remark}
    It is important that in lemma \ref{lem estimates on eta, L^2(I;W^{1,2})} the estimate for $\tilde{\eta}_{n,l}$ does not depend on $u_{n,l}$. This required $\Div u_{n,l}=0$ and zeroth boundary condition for $u_{n,l}$.
\end{remark}
\begin{lemma}
	\label{lem eta is non-negative}
	If $\tilde{\eta}_{n,l}=\Lambda_{n,\eta}(u_{n,l})$ and initial density $\eta_{n,0}$ is non-negative, then $\tilde{\eta}_{n,l}$ is non-negative as well.
\end{lemma}
The proof is similar to the proof of lemma \ref{lem estimates on eta, L^2(I;W^{1,2})}. The difference is that one needs to test the Smoluchowski equation with the negative part $\tilde{\eta}_{n,l}^- = -\min(0,\tilde{\eta}_{n,l})$. This way one gets:
\begin{equation}
	\norm{\tilde{\eta}_{n,l}^-(t)}_{L^2(\Omega)}^2
	\leq 
	\norm{\tilde{\eta}_{n,l}^-(t)(0)}_{L^2(\Omega)}^2
	\exp\pqty{\int_0^t\norm{\grad\Phi_l}_{L^{\infty}(\Omega)}^2}
	=0\cdot \exp\pqty{\int_0^t\norm{\grad\Phi_l}_{L^{\infty}(\Omega)}^2}
	=
	0.
\end{equation}
Therefore the negative part of $\tilde{\eta}_{n,l}$ is almost everywhere 0 and hence $\tilde{\eta}_{n,l}$ is almost everywhere non-negative.
\begin{lemma}
	Take any function $u_n\in L^{1+\epsilon}(I;H_n)$ and a series
	$\qty{u_{n,l}}_{l\in \mathbb{N}}\subset C^{\infty}(I;H_n)$ which converges strongly in $L^{1+\epsilon}(I;W^{1,\infty}(\Omega))$ to $u_n$.
	Let us take $\Phi\in W^{1,\infty}(\Omega)$ and take $\Phi_l=\Phi*\varphi_{\frac{1}{l}}$.
	If $\tilde{\eta}_{n,l}=\Lambda_{n,\eta}(u_{n,l})$ with $\Phi_l$ instead of $\Phi$ as a potential,
	then the series $\tilde{\eta}_{n,l}$ converges strongly in $L^{q}(I;L^2(\Omega))$  (at least on a subsequence) for $q\in[1,\infty)$ to $\tilde{\eta}_{n}=\Lambda_{n,\eta}(u_n)$.
\end{lemma}
\begin{proof}
	Function $\Phi$ belongs to $W^{1,\infty}(\Omega)$, so functions $\grad \Phi_l=\grad (\Phi*\varphi_{\frac{1}{l}})$ are uniformly bounded in $L^{\infty}(\Omega)$ and by properties of mollifiers they converge strongly to $\grad{\Phi}$ in $L^r(\Omega)$ for $r\in[1,\infty)$ as $l\to \infty$.
	Also for all $l\in \mathbb{N}$ functions $\grad{\Phi}_l$ belong to $W^{1,\infty}(\Omega)$, but they are not uniformly bounded in that space.
	This way by lemma \ref{lem estimates on eta, L^2(I;W^{1,2})} we get, that $\eta_{n,l}$ are uniformly bounded in $L^{\infty}(I;L^{2}(\Omega))\cap L^2(I;W^{1,2}(\Omega))$. Also, by definition, functions $u_{n,l}$ converge strongly in $L^{1+\epsilon}(I;W^{1,\infty}(\Omega))$. Consequently:
	\begin{equation}
		\partial_t\tilde{\eta}_{n,l}
		=
		-
		\Div\qty(
		\tilde{\eta}_{n,l}(u_{n,l}-\grad\Phi_l)
		)
		+
		\Laplacian\tilde{\eta}_{n,l}
		\in_b L^1(I;W^{-r,2}(\Omega))
	\end{equation}
	for sufficiently large $r$.
	By lemma \ref{lem simon, compactness} in version \eqref{eq thm simon, p<q, time derrivative in L1} we know that $\tilde{\eta}_{n,l}$ has a subsequence, which converges to $\tilde{\eta}_n$ strongly in $L^q(I;L^2(\Omega))$ for arbitrary large $q<\infty$.
    \end{proof}
    \begin{corollary}
        The limit $\tilde{\eta}_{n}$ of $\tilde{\eta}_{n,l}$ (strong limit in $L^q(I;L^2(\Omega))$, $1\leq q< \infty$ and weak limit in $L^2(I;W^{1,2}(\Omega))$) satisfies equation \eqref{eq continuity equation for eta for operator} in a weak sense (namely, as in definition
	    \ref{def formulation of the problem}.\ref{def formulation of the problem - Smoluchowski}).
    \end{corollary}
    \begin{proof}
	If we take sufficiently large $q$, then $\frac{1}{q}+\frac{1}{1+\epsilon}=1$ and we get that $\tilde{\eta}_{n,l}u_{n,l}$ converges strongly in $L^1(I;L^2(\Omega))$:
	\begin{gather}
		\begin{aligned}
			\tilde{\eta}_{n,l}&\xrightarrow{L^q(I;L^2(\Omega))}\tilde{\eta}_{n}, \\
			u_{n,l}&\xrightarrow{L^{1+\epsilon}(I;W^{1,\infty})}u_n
		\end{aligned}
		\quad\hence\quad
		\tilde{\eta}_{n,l}u_{n,l}\xrightarrow{L^1(I;L^2(\Omega))}\tilde{\eta}_nu_n.
	\end{gather}
	Similarly $\grad \Phi_l$ converges strongly to $\grad \Phi$ in $L^{\infty}(I;L^r(\Omega))$ for arbitrary large $r$ so we get for arbitrary small $\epsilon$
	\begin{equation}
		\tilde{\eta}_{n,l}\grad\Phi_l\xrightarrow{L^1(I;L^{2-\epsilon}(\Omega))}\tilde{\eta}_n\grad\Phi.
	\end{equation} 
	Also uniform w.r.t. $l$ boundedness $\tilde{\eta}_{n,l}\in L^2(I;W^{1,2}(\Omega))$ gives, that up to a subsequence: 
	\begin{equation}
	    \grad \tilde{\eta}_{n,l}\xrightharpoonup{L^2(I;L^2(\Omega))}\grad \tilde{\eta}_n.
	\end{equation}
	This gives us we can pass to the limit in \eqref{eq smoluchowski for Lambda n eta with l regularisation} with $l \to \infty$ to obtain, that the limit $\tilde{\eta}_n$ of $\tilde{\eta}_{n,l}$ satisfies equation \eqref{eq continuity equation for eta for operator} in a weak sense.
    \end{proof}
\begin{remark}
	\label{rem estimates on eta, L^infty(I;L^2) cap L^2(I;W^1,2)}
	The lemmas \ref{lem estimates on eta, L^2(I;W^{1,2})} and \ref{lem eta is non-negative} remain valid for $\tilde{\eta}_n$ and $u_n$. This can be shown by the same calculations.
\end{remark}
\begin{lemma}
	\label{lem conservation of mass for eta}
	If $\tilde{\eta}_{n}=\Lambda_{n,\eta}(u_n)$, then for a.e. $t\in I$:
	\begin{equation}
		\norm{\tilde{\eta}_n(t)}_{L^1(\Omega)}
		=
		\int_{\Omega}\tilde{\eta}_n(t)\dd{x}
		=
		\int_{\Omega}\eta_{n,0}\dd{x}
		=
		\norm{\tilde{\eta}_n(0)}_{L^1(\Omega)}.
	\end{equation}
	In particular:
	\begin{equation}
		\norm{\tilde{\eta}_n}_{L^{\infty}(I;L^1(\Omega))}=\norm{\tilde{\eta}_n(0)}_{L^1(\Omega)}.
	\end{equation}
\end{lemma}
\begin{proof}
	One needs to test equation \eqref{eq continuity equation for eta for operator} with function $1_{[0,t]}(\tau)$. We considered testing the equations with $\varphi\in C_0^1({[0,T)}\times \bar{\Omega})$, but one can approximate $1_{[0,t]}$ with functions from $C_0^1([0,T))$. This way one gets:
	\begin{gather}
		\int_{\Omega}\tilde{\eta}_n(t)\dd{x}-\int_{\Omega}\eta_{n,0}\dd{x}
		=
		\int_0^t\int_{\Omega}\partial_{\tau}\tilde{\eta}_n(\tau)\dd{x}\dd{\tau}
		=
		-
		\int_0^t\int_{\Omega}\Div\qty[\tilde{\eta}_n(\tau)(u-\grad\Phi)-\grad \tilde{\eta}_n(\tau)]\dd{x}\dd{\tau}
		=\\=
		-
		\int_0^t\int_{\partial\Omega}\qty(\tilde{\eta}_n(\tau)(u-\grad\Phi)-\grad \tilde{\eta}_n(\tau))\cdot\nu\dd{S(x)}\dd{\tau}
		=-\int_0^t0\dd{\tau}=0.
	\end{gather}
	Non-negativity of $\tilde{\eta}_n$ gives the equality of the integral and the norm.
\end{proof}
\subsubsection{Existence of \texorpdfstring{$\Lambda_{n}$}{Lambda\_n}}
\label{sec existance of Lambda-n}
In this section we show, that for a given $u_n\in L^{r}(I;H_n)$, $r=\max(p,q)$, $q=2p'$ there exists $\tilde{v}_n$ which satisfies \eqref{eq momentum equation for operator}, that is:
\begin{align}
	\forall_{k\in \qty{1,...,{n}}}\quad
	\braket{\tilde{\rho}_n\partial_t\tilde{v}_n}{\omega_k}
	+
	\braket{\tilde{\rho}_n[\grad \tilde{v}_n]u_n}{\omega_k}
	+
	\braket{S(\tilde{\rho}_n,D\tilde{v}_n)}{D\omega_k}
	&=
	-\braket{(\tilde{\eta}_n+ \beta\tilde{\rho}_n) \grad \Phi}{\omega_k}.
\end{align}
This problem can be rewritten into ODE system. In particular we can represent functions  $u_n$ and $\tilde{v}_n$ in the basis of $H_n$ as:
\begin{align}
	u_n&=\sum_{j=1}^nd_{n,j}(t)\omega_j(x),
	&
	\tilde{v}_n&=\sum_{j=1}^nc_{n,j}(t)\omega_j(x).
\end{align}
and in this way we can reformulate the system of equations \eqref{eq momentum equation for operator} into an ODE:
\begin{gather}
\begin{gathered}
	\sum_{i=1}^n
	\dv{}{t}c_{n,i}(t)
	\int_{\Omega}\tilde{\rho}_n(t)\omega_i\cdot\omega_k\dd{x}
	=\\=
	-
	\smashoperator{\sum_{i,j=1}^n}
	c_{n,i}(t)d_{n,j}(t)
	\int_{\Omega}
	\tilde{\rho}_n(t)
	\omega_k\cdot ([\grad \omega_i]\omega_j)
	\dd{x}
	-
	\int_{\Omega}
	S\qty(\tilde{\rho}_n(t),D\sum_{i=1}^nc_{n,i}(t)\omega_i)
	:
	D \omega_k
	\dd{x}
	+\\-
	\int_{\Omega}(\tilde{\eta}_n(t)+ \beta\tilde{\rho}_n(t)) (\grad \Phi)\cdot\omega_k \dd{x}.
\end{gathered}
	\label{eq momentum equation as ODE}
\end{gather}
This can be rewritten in the matrix form by setting matrices $A$, $B$ and vectors $C$, $E$ as follows:
\begin{align}
	A_{ik}(t)&=\int_{\Omega}\tilde{\rho}_n(t)\omega_i\omega_k\dd{x}=\braket{\omega_i}{\omega_k}_{L^2(\Omega,\dd{\tilde{\rho}_n(t)})},
&
	C_{k}(t,c_n)&=\int_{\Omega}S\qty(\tilde{\rho}_n(t),D\sum_{i=1}^nc_{n,i}(t)\omega_i) : D \omega_k\dd{x},
\\
	B_{ik}(t)&=\sum_{j=1}^n d_{n,j}(t) \int_{\Omega} \tilde{\rho}(t) \omega_k[\grad \omega_i]\omega_j\dd{x},
&
	E_{k}(t)&=\int_{\Omega}(\tilde{\eta}_n(t)+ \beta\tilde{\rho}_n(t)) \grad\Phi\cdot\omega_k\dd{x}.
\end{align}
\begin{gather}
	A(t)\dv{}{t}c_n(t)=-B(t)c_{n}(t)-C(t,c_n(t))-E(t).
	\label{eq momentum equation for operator in matrix ODE}
\end{gather}
Let us notice, that the matrix $A(t)$ is invertible by a property from linear algebra. Its components are scalar products with respect to $\braket{\cdot}{\cdot}_{L^2(\Omega,\dd{\tilde{\rho}_n(t)})}$ so for a vector $\alpha=\qty[\alpha_1,...,\alpha_n]^T$ we have:
\begin{gather}
	\alpha^TA(t)\alpha=\int_{\Omega}\qty(\sum_{i=1}^n\alpha_i\omega_i)^2\rho_n(t,x)\dd{x}
	\geq
	[\inf_{x\in \Omega}\rho_n(t,x)] \int_{\Omega}\qty(\sum_{i=1}^n\alpha_i\omega_i)^2\dd{x}
	=
	\rho_{n,min}\braket{\sum_{i=1}^n\alpha_i\omega_i}
	=\\=
	\rho_{n,min}\sum_{i=1}^n\alpha_i^2\braket{\omega_i}
	=
	\rho_{n,min}\abs{\alpha}^2
	\geq
	\rho_{min}\abs{\alpha}^2.
\end{gather}
That means $A(t)$ is coercive and in particular is invertible and its inverse is uniformly (with respect to time) bounded (in the sense of eigenvalues) from above by $\frac{1}{\rho_{n,min}}\leq\frac{1}{\rho_{min}}<\infty$.
This together with integrability of $B$, $C$, $E$ with respect to time (integrability of $C$ is asserted by $u\in L^r(I;H_n)\subset L^p(I;H_n)$, because $r\geq p$) by the Carathéodory existence theorem gives the existence of absolutely continuous solutions $c_{n,i}(t)$ to \eqref{eq momentum equation as ODE} and consequently gives the existence of $\tilde{v}_n=\Lambda_n(u_n)$.

\subsection{Existence of the fixed point of the operator \texorpdfstring{$\Lambda_n$}{Lambda\_n}}
\label{sec existance of a fixed point}
\subsubsection{Properties of \texorpdfstring{$H_n$}{H\_n}}
Let us recall that $H_n$ is finite dimensional and its basis consists of $W^{1,\infty}(\Omega)$ functions, hence all the norms $L^q
\pqty{\Omega}$ and $W^{1,q}\pqty{\Omega}$ for $q\in [1,\infty]$ are equivalent and in particular:
\begin{lemma}
	\label{lem estimates on norms W^{1,infty}}
	For every $r\geq 1$ and every $n\in \mathbb{N}$
	there exist constants $C_1(r,\Omega)$, $C_2(r,\Omega)$, $C_3(\Omega,n)$ such that for every $w\in H^n$
	\begin{equation}
		\norm{w}_{L^r(\Omega)}
		\leq 
		C_1(r,\Omega)\norm{w}_{L^{\infty}(\Omega)}
		\leq 
		C_1(r,\Omega)C_2(r,\Omega)\norm{w}_{W^{1,\infty}(\Omega)}
		\leq 
		C_1(r,\Omega)C_2(r,\Omega)C_3(\Omega,n)\norm{w}_{L^2(\Omega)}.
	\end{equation}
\end{lemma}
Our space $H_n$ is finite dimensional, so any bounded, closed subset of $H_n$ is also a compact set. In particular $H_n$ is its own compact subspace in all norms $L^q(\Omega)$ and $W^{1,q}(\Omega)$.
\begin{note}
	\label{lem estimates on norms L^q(I;W^{1,infty})}
	The consequence of lemma \ref{lem estimates on norms W^{1,infty}} is the fact, that for every $q\in [1,\infty]$ and every $w\in H_n$ the following estimates hold:
	\begin{gather}
	\begin{gathered}
		\norm{w}_{L^q(I;L^r(\Omega))}
		\leq 
		C_1(r,\Omega)\norm{w}_{L^q(I;L^{\infty}(\Omega))}
		\leq 
		C_1(r,\Omega)C_2(r,\Omega)\norm{w}_{L^q(I;W^{1,\infty}(\Omega))}
		\leq \\ \leq 
		C_1(r,\Omega)C_2(r,\Omega)C_3(\Omega,n)\norm{w}_{L^q(I;L^2(\Omega))}.
	\end{gathered}
	\end{gather}
\end{note}
\subsubsection{The Schauder fixed point theorem}
In order to show the existence of a fixed point we are going to use the Schauder fixed point theorem:
\begin{theorem}[{The Schauder fixed point theorem, \cite[Sec. 1.4.11.5]{novotny.straskraba-IntroductionMathematicalTheory-2004}}]
	\label{thm shauder fixed point}
	Let $X$ be a Banach space, $M\subset X$  be a non-empty, bounded, closed, convex set and let $F:M\to M$ be a compact mapping. Then there exists at least one fixed point $u\in M$ of the mapping $F$.
\end{theorem}
We would like to apply theorem \ref{thm shauder fixed point} to the space $X=L^r(I;H_n)$ with $r=\max(p,q)$, $q=2p'$. 
The set $M$ is going to be a ball in $L^r(I;H_n)$ with $L^r(I;L^q(\Omega))$-norm, its radius will be estimated in Section \ref{sec existance of a fixed point - boundedness}.
Our aim is to show the following lemma.
\begin{lemma}
	\label{lem estimates for existance of a fixed point}
	Let $\Lambda_n$ be defined by \eqref{eq definition of lambda n}, let $q=2p'$, $r=\max\pqty{p,q}$. Then for every $n$ there exists a constant 
	$c_1$,
	such that:
	\begin{gather}
		\Lambda_n(L^r(I;H_n))
		\subset
		M_n
		\coloneqq
		\qty{
			v\in L^r(I;H_n):
			\norm{v}_{L^r(I;L^q(\Omega))}
			\leq 
			c_1
		}
	\end{gather}
	and for every $n$ there exists a constant, 
	$c_2$
	such that for every $u_n\in M_n$ the function $\tilde{v}_n=\Lambda_n(u_n)$ satisfies:
	\begin{equation}
		\norm{\tau_h\tilde{v}_n-\tilde{v}_n}_{L^1(0,T-h;L^2(\Omega))}
		\leq 
		c_2 h^{\frac{1}{2p'}} \xrightarrow{h\to 0}0.
		\label{eq time difference estimated in L^2}
	\end{equation}
\end{lemma}
\begin{remark}
	\label{rem estimates for existance of a fixed point}
	Notice that for $v:I\to H_n$ by equivalence of norms we have the series of inequalities:
	\begin{equation}
		\norm{v}_{L^r(I;L^q(\Omega))}
		\leq 
		C_1	\norm{v}_{L^r(I;L^{\infty}(\Omega))}
		\leq
		C_{n,2}
		\norm{v}_{L^r(I;L^{2}(\Omega))}
		\leq 
		C_{n,3}
		\norm{v}_{L^{\infty}(I;L^{2}(\Omega))}
	\end{equation}
	so it is sufficient to show boundedness in $L^{\infty}(I;L^{2}(\Omega))$,
	that is:
	\begin{align}
		\Lambda_n(L^r(I;H_n))\subset \qty{
			v\in L^{\infty}(I;H_n):
			\norm{v}_{L^{\infty}(I;L^{2}(\Omega))}
			\leq 
			\frac{c_1}{C_{n,3}}
		}
		\subset
		\qty{
			v\in L^r(I;H_n):
			\norm{v}_{L^r(I;L^q(\Omega))}
			\leq 
			c_1
		}
		=M_n.
	\end{align}
	Furthermore we have estimates:
	\begin{equation}
		\norm{\tau_h\tilde{v}_n-\tilde{v}_n}_{L^1(0,T-h;L^2(\Omega))}
		\leq 
		C_4
		\norm{\tau_h\tilde{v}_n-\tilde{v}_n}_{L^2(0,T-h;L^2(\Omega))},
	\end{equation}
	so it is sufficient to show:
	\begin{equation}
		C_4
		\norm{\tau_h\tilde{v}_n-\tilde{v}_n}_{L^2(0,T-h;L^2(\Omega))} 
		\leq 
		c_2
		h^{\frac{1}{2p'}} \xrightarrow{h\to 0}0.
	\end{equation} 
\end{remark}
The first part of lemma \ref{lem estimates for existance of a fixed point} (boundedness of the image) will be proven in Section \ref{sec existance of a fixed point - boundedness} and the second part (boundedness of derivatives) will be proven in Section \ref{sec existance of a fixed point - compactness}. 
Those properties by lemma \ref{lem simon, compactness}, with condition \eqref{eq thm simon, p<q, time derrivative in L1} gives, that the image $\Lambda_n(M_n)$ is compact and by theorem \ref{thm shauder fixed point} the operator $\Lambda_n$ has a fixed point.
\subsubsection{Boundedness of the operator \texorpdfstring{$\Lambda_n$}{Lambda\_n}}
\label{sec existance of a fixed point - boundedness}
From Section \ref{sec existance of the operators} we know that $\Lambda_n$ is well defined in the sense that for any $u_n\in L^r(I;H_n)$ there exists $\tilde{v}_n=\Lambda_n(u_n)$. Now we need to show boundedness of the image $\Lambda_n(L^r(I;H_n)) \subset M_n$.
To this end, one can test equation \eqref{eq momentum equation for operator} with $\tilde{v}_n$ instead of $\omega_k$. In this way we get:
\begin{equation}
	\underbrace{
	\braket{\tilde{\rho}_n\partial_t\tilde{v}_n}{\tilde{v}_n}
	+
	\braket{\tilde{\rho}_n[\grad \tilde{v}_n]u_n}{\tilde{v}_n}
	}_{\frac{1}{2}\partial_t\braket{\tilde{\rho}_n\tilde{v}_n}{\tilde{v}_n}}
	+
	\braket{S(\tilde{\rho}_n,D\tilde{v}_n)}{D\tilde{v}_n}
	=
	-
	\braket{(\tilde{\eta}_n+ \beta\tilde{\rho}_n) \grad\Phi}{\tilde{v}_n}.
\end{equation}
If we integrate this equation w.r.t. time from $0$ to $T$ 
and use the assumption \eqref{eq stress tensor estimates in Lp} (to bound stress tensor from below), equation \eqref{rho_n is bounded from below and above} (to estimate $\rho_n$ from below and above), monotonicity of $\mu$, and the Korn inequality (to estimate $\norm{\grad \tilde{v}_n}\leq C_{korn}\norm{D \tilde{v}_n}$), then we get:
\begin{gather}
	\rho_{n,min}
	\underbrace{\braket{\tilde{v}_n(t)}{\tilde{v}_n(t)}}_{ \norm{\tilde{v}_n(t)}_{L^2(\Omega)}^2}
	+
	\mu(\rho_{n,min}) \frac{c_{min}}{C_{korn}^p} 
	\int_0^T\norm{\grad \tilde{v}_n}_{L^p(\Omega)}^{p}\dd{\tau}
	\leq 
	\rho_{n,max}
	\underbrace{\braket{\tilde{v}_n(0)}{\tilde{v}_n(0)}}_{ \norm{\tilde{v}_n(0)}_{L^2(\Omega)}^2}
	-
	\int_0^T
	\braket{(\tilde{\eta}_n+ \beta\tilde{\rho}_n) \grad\Phi}{\tilde{v}_n}\dd{\tau}.
\end{gather}
To estimate component related to $\tilde{\rho}_n$ on the right hand side of the above let us use \eqref{rho_n is bounded from below and above}, the H\"older inequality and then the Young inequality:
\begin{gather}
	\int_0^T
	\braket{\tilde{\rho}_n \grad\Phi}{\tilde{v}_n}\dd{\tau}
	\leq
	\rho_{n,max} 
	\norm{\grad{\Phi}}_{L^1(I;L^2(\Omega))}
	\norm{\tilde{v}_n}_{L^{\infty}(I;L^2(\Omega))}
	\leq \\ \leq
	\frac{1}{2\epsilon}
	\rho_{n,max}^2 
	\norm{\grad{\Phi}}_{L^1(I;L^2(\Omega))}^2
	+
	\frac{\epsilon}{2}
	\norm{\tilde{v}_n}_{L^{\infty}(I;L^2(\Omega))}^2
	.
\end{gather}
When it comes to analogous term with $\tilde{\eta}_n$, we do not have $L^{\infty}(I;L^{\infty}(\Omega))$ estimates for $\tilde{\eta}_n$.
Instead we can use remark \ref{rem estimates on eta, L^infty(I;L^2) cap L^2(I;W^1,2)}, the H\"older inequality, and the Young inequality:
\begin{gather}
    \int_0^T
	\braket{\tilde{\eta}_n \grad\Phi}{\tilde{v}_n}\dd{\tau}
	\leq 
	C
	\norm{\tilde{\eta}_n}_{L^{\infty}(I;L^2(\Omega))}
	\norm{\grad\Phi}_{L^{1}(I;L^{\infty}(\Omega))}
	\norm{\tilde{v}_n}_{L^{\infty}(I;L^{2}(\Omega))}
	\leq \\ \leq
	\frac{C^2}{2\varepsilon}
	\norm{\tilde{\eta}_n}_{L^{\infty}(I;L^2(\Omega))}^2
	\norm{\grad\Phi}_{L^{1}(I;L^{\infty}(\Omega))}^2
	+
	\frac{\varepsilon}{2}
	\norm{\tilde{v}_n}_{L^{\infty}(I;L^{2}(\Omega))}^2 .
\end{gather}
Taking $\epsilon$ sufficiently small we can get estimates:
\begin{gather}
	\norm{\tilde{v}_n}_{L^{\infty}(I;L^2(\Omega))}^2
	+
	\norm{\grad\tilde{v}_n}_{L^p(I;L^p(\Omega))}^p
	\leq
	C\qty(
	\Omega, \norm{\grad{\Phi}}_{L^1(I;L^{\infty})},
	\rho_{n,min},
	\rho_{n,max},
	\norm{\tilde{\eta}_n}_{L^{\infty}(I;L^2(\Omega))}
	).
	\label{eq estimates of norm L^2 and W^{1,p} for v}
\end{gather}
This means, that for each fixed $n$ the image of the operator $\Lambda_n$ is bounded in $L^{\infty}(I;L^2(\Omega))\cap L^p(I;W^{1,p}(\Omega))$.
By properties of the basis this also gives that the image of $\Lambda_n$ is bounded in $L^{\infty}(I;W^{1,\infty}(\Omega))$ (for every $n$ separately).
\subsubsection{Compactness of the operator \texorpdfstring{$\Lambda_n$}{Lambda\_n}}
\label{sec existance of a fixed point - compactness}
We would like to show that:
\begin{gather}
	\int_{0}^{T-\delta}\int_{\Omega}\abs{\tilde{v}_n(s+\delta)-\tilde{v}_n(s)}^2\dd{x}\dd{s}\leq c \delta^{\frac{1}{2p'}}.
\end{gather}
Since the LHS of the above can be rewritten with the help of the scalar product,
the idea is to replace one of the components (namely
$\tilde{v}_n(s+\delta)-\tilde{v}_n(s)$)
by using the fundamental theorem of calculus.
In this way we replace it with integral of derivatives over interval $[s,s+\delta]$ of length $\delta$.
Next we replace derivatives with help of the equations \eqref{eq continuity equation for eta for operator} and \eqref{eq momentum equation for operator}, and then use the H\"older inequality. Similar estimates can be found in \cite[Prop. 1]{frehse.ruzicka-NonhomogeneousGeneralizedNewtonian-2008}, so we will limit ourselves to explaining how the assumption $u_n\in L^{r}(I;H_n)\subset L^q(I;L^q(\Omega))$ with $q=2p'$ is used and how to treat the component related to $\tilde{\eta}_n$.
Notice that:
\begin{gather}
	\rho_{n,min}
	\int_{0}^{T-\delta}
	\int_{\Omega}
	\abs{\tilde{v}_n(s+\delta)-\tilde{v}_n(s)}^2\dd{x}\dd{s}
	\leq
	\int_{0}^{T-\delta}
	\int_{\Omega}
	\tilde{\rho}_n(s+\delta)
	\abs{\tilde{v}_n(s+\delta)-\tilde{v}_n(s)}^2\dd{x}\dd{s}
	=\\=
	\int_{0}^{T-\delta}
	\braket{\tilde{\rho}_n(s+\delta)(\tilde{v}_n(s+\delta)-\tilde{v}_n(s))}{\tilde{v}_n(s+\delta)-\tilde{v}_n(s)}\dd{s}
	=\\=
	\int_{0}^{T-\delta}
	\int_{s}^{s+\delta}
	\braket{
		\partial_t\qty(\tilde{\rho}_n(t)\tilde{v}_n(t))
	}{
		\tilde{v}_n(s+\delta)-\tilde{v}_n(s)
	}\dd{t}\dd{s}
	-
	\int_{0}^{T-\delta}
	\int_{s}^{s+\delta}
	\braket{
		\partial_t\tilde{\rho}_n(t)\tilde{v}_n(s)
	}{
		\tilde{v}_n(s+\delta)-\tilde{v}_n(s)
	}\dd{t}\dd{s}
	=\ldots\,.
\end{gather}
Now using 
\eqref{eq continuity equation for rho for operator}
and 
\eqref{eq momentum equation for operator} to get rid of time derivatives we obtain ten terms: 
\noeqref{eq terms to estimate to get compactness 1 2}
\noeqref{eq terms to estimate to get compactness 3 4}
\noeqref{eq terms to estimate to get compactness 5 6}
\noeqref{eq terms to estimate to get compactness 7 8}
\noeqref{eq terms to estimate to get compactness 9 10}
\begin{align}
	\ldots=
	\int_0^{T-\delta}
	\int_{s}^{s+\delta}
	\braket{\qty(\tilde{\eta}_n(t)+\beta\tilde{\rho}_n(t))(-\grad \Phi)}{\tilde{v}_n(s+\delta)}
	\dd{t}\dd{s}
	&
	-
	\int_0^{T-\delta}
	\int_{s}^{s+\delta}
	\braket{\qty(\tilde{\eta}_n(t)+\beta\tilde{\rho}_n(t))(-\grad \Phi)}{\tilde{v}_n(s)}
	\dd{t}\dd{s}
	\label{eq terms to estimate to get compactness 1 2}
+\\-
	\int_0^{T-\delta}
	\int_{s}^{s+\delta}
	\braket{S(\tilde{\rho}_n(t),D\tilde{v}_n(t))}{\grad \tilde{v}_n(s+\delta)}
	\dd{t}\dd{s}
	&
	+
	\int_0^{T-\delta}
	\int_{s}^{s+\delta}
	\braket{S(\tilde{\rho}_n(t),D\tilde{v}_n(t))}{\grad \tilde{v}_n(s)}
	\dd{t}\dd{s}
	\label{eq terms to estimate to get compactness 3 4}
+\\+
	\int_0^{T-\delta}
	\int_{s}^{s+\delta}
	\braket{\tilde{\rho}_n(t)u_n(t)\otimes \tilde{v}_n(t)}{\grad \tilde{v}_n(s+\delta)}
	\dd{t}\dd{s}
	&-
	\int_0^{T-\delta}
	\int_{s}^{s+\delta}
	\braket{\tilde{\rho}_n(t)u_n(t)\otimes \tilde{v}_n(t)}{\grad \tilde{v}_n(s)}
	\dd{t}\dd{s}
	\label{eq terms to estimate to get compactness 5 6}
+\\-
	\int_0^{T-\delta}
	\int_{s}^{s+\delta}
	\braket{\tilde{\rho}_n(t)u_n(t)\otimes \tilde{v}_n(s)}{\grad \tilde{v}_n(s+\delta)}
	\dd{t}\dd{s}
	&+
	\int_0^{T-\delta}
	\int_{s}^{s+\delta}
	\braket{\tilde{\rho}_n(t)u_n(t)\otimes \tilde{v}_n(s)}{\grad \tilde{v}_n(s)}
	\dd{t}\dd{s}
	\label{eq terms to estimate to get compactness 7 8}
+\\-
	\int_0^{T-\delta}
	\int_{s}^{s+\delta}
	\braket{\tilde{\rho}_n(t)[\grad \tilde{v}_n(s)]u_n(t)}{\tilde{v}_n(s+\delta)}
	\dd{t}\dd{s}
	&+
	\int_0^{T-\delta}
	\int_{s}^{s+\delta}
	\braket{\tilde{\rho}_n(t)[\grad \tilde{v}_n(s)]u_n(t)}{\tilde{v}_n(s)}
	\dd{t}\dd{s}.
	\label{eq terms to estimate to get compactness 9 10}
\end{align}
One can estimates absolute values of the above components in a similar way. First of all one needs to use the H\"older inequalities on $\Omega$, then for some components one needs to notice equivalence of regions:
\begin{equation}
	\qty{(t,s):s\in [0,T-\delta]\land t\in [s,s+\delta]}
	=
	\qty{(t,s):t\in [0,T]\land s\in [\max(0,t-\delta),\min(T-\delta,t)]}
\end{equation}
to use the Fubini theorem to change integration order. One of the integrals will be carried over a region of length $\delta$, what will give proper estimate.
We show those estimates for representative term (for the H\"older inequality we set $q=2p'$ s.t. $\frac{1}{q}+\frac{1}{q}+\frac{1}{p}=1$ and we set $J_t\coloneqq[\max(0,t-\delta),\min(T-\delta,t)]$):
\begin{gather}
	\abs{
		\int_0^{T-\delta}
		\int_{s}^{s+\delta}
		\braket{\tilde{\rho}_n(t)[\grad \tilde{v}_n(s)]u_n(t)}{\tilde{v}_n(s+\delta)}
		\dd{t}\dd{s}
	}
\leq 
	\int_0^{T-\delta}
	\int_{s}^{s+\delta}
	\int_{\Omega}
	\abs{\tilde{\rho}_n(t)}
	\abs{\grad \tilde{v}_n(s)}
	\abs{u_n(t)}
	\abs{\tilde{v}_n(s+\delta)}
	\dd{x}\dd{t}\dd{s}
\leq \\ \leq
	\rho_{n,max}
	\int_0^{T-\delta}
	\int_{s}^{s+\delta}
	\norm{\grad \tilde{v}_n(s)}_{p}
	\norm{u_n(t)}_{q}
	\norm{\tilde{v}_n(s+\delta)}_{q}
	\dd{t}\dd{s}
=\\=
	\rho_{n,max}
	\int_0^{T}
	\qty(
	\norm{u_n(t)}_{q}
	\smashoperator[lr]{\int_{\max(0,t-\delta)}^{\min(T-\delta,t)}}
	\norm{\grad \tilde{v}_n(s)}_{p}
	\norm{\tilde{v}_n(s+\delta)}_{q}
	\dd{s})\dd{t}
\leq \\ \leq
	\rho_{n,max}
	\int_0^{T}
		\norm{u_n(t)}_{q}
		\norm{\grad \tilde{v}_n}_{L^p(J_t,L^p(\Omega))}
		\norm{\tau_{\delta}\tilde{v}_n}_{L^q(J_{t},L^q(\Omega))}
		\norm{1}_{L^q(J_t)}
	\dd{t}
\leq \\ \leq
	\rho_{n,max}
	\int_0^{T}
		\norm{u_n(t)}_{q}
		\norm{\grad \tilde{v}_n}_{L^p(I;L^p(\Omega))}
		\norm{\tilde{v}_n}_{L^q(I;L^q(\Omega))}
		\delta^{\frac{1}{q}}
	\dd{t}
\leq \\ \leq
	\rho_{n,max}
	\norm{u_n}_{L^q(I;L^q(\Omega))}
	\norm{1}_{L^{q'}(I)}
	\norm{\grad \tilde{v}_n}_{L^p(I;L^p(\Omega))}
	\norm{\tilde{v}_n}_{L^q(I;L^q(\Omega))}
	\delta^{\frac{1}{q}}
\leq \\ \leq
	\rho_{max}
	\norm{u_n}_{L^q(I;L^q(\Omega))}
	\norm{1}_{L^{q'}(I)}
	\norm{\grad \tilde{v}_n}_{L^p(I;L^p(\Omega))}
	\norm{\tilde{v}_n}_{L^q(I;L^q(\Omega))}
	\delta^{\frac{1}{q}}.
\end{gather}
In the above calculations it is important to notice, that we take $u_n\in L^r(I;H_n)\subset L^q(I;H_n)\subset L^q(I;L^q(\Omega))$ and also that the image $\Lambda_n(L^r(I;H_n))$ is bounded in $L^r(I;H_n)\subset L^q(I;L^q(\Omega))$, so we can restrict estimates to $u_n$ from the image $\Lambda_n(L^q(I;H_n))$. We know from \eqref{eq estimates of norm L^2 and W^{1,p} for v}, that $\norm{\grad \tilde{v}_n}_{L^p(I;L^p(\Omega))}$ is also bounded by a constant. Therefore the above term is of order $\order{\delta^{\frac{1}{q}}}$.
\begin{note}
	In order to get the above estimates one needs to ensure, that $\tilde{v}_n\in L^q(I;L^q(\Omega))$ for $q=2p'=\frac{2p}{p-1}$. This can be shown by interpolation of conditions $\tilde{v}_n\in_b L^{\infty}(I;L^2(\Omega))\cap L^p(I;W^{1,p}(\Omega))$. We consider two cases for general spacial dimension $N$, $\Omega\subset \mathbb{R}^N$:
	\begin{enumerate}
		\item If $p\leq N$, then $p$ must also satisfy $p\geq \frac{3N+2}{N+2}$ (this can be asserted for dimension $N\geq 2$, because $\frac{3N+2}{N+2}=2+\frac{N-2}{N+2}\leq N$, while for $N=1$ we get $N<\frac{3N+2}{N+2}\leq p\not\leq N$).
		\item If $p>N$, then $p$ must also satisfy $p\geq  2$.
	\end{enumerate}
	This all gives $p\geq \max\qty(2, \frac{3N+2}{N+2})$. 
\end{note}

The terms related to $\tilde{\eta}_n$ (namely \eqref{eq terms to estimate to get compactness 1 2}) can be treated in a similar way with minor difference.
One can use estimates on  $\norm{\tilde{\eta}_n}_{L^{\infty}(I;L^2(\Omega))}$ given by remark \ref{rem estimates on eta, L^infty(I;L^2) cap L^2(I;W^1,2)}:
\begin{gather}
	\int_0^{T-\delta}
	\int_{s}^{s+\delta}
	\braket{\tilde{\eta}_n(t)(-\grad \Phi)}{\tilde{v}_n(s+\delta)}
	\dd{t}\dd{s}
\leq \\ \leq
	\int_0^{T-\delta}
	\int_{s}^{s+\delta}
	\norm{\tilde{\eta}_n(t)}_{L^2(\Omega)}
	\norm{\grad \Phi}_{L^{\infty}(\Omega)}
	\norm{\tilde{v}_n(s+\delta)}_{L^{2}(\Omega)}
	\dd{t}\dd{s}
\leq \\ \leq
	\norm{\tilde{\eta}_n}_{L^{\infty}(I;L^2(\Omega))}
	\norm{\grad \Phi}_{L^{\infty}(\Omega)}
	\norm{\tilde{v}_n}_{L^{\infty}(I;L^2(\Omega))}
	\int_0^{T-\delta}
	\int_{s}^{s+\delta}
    1\dd{s}\dd{t}
\leq \\ \leq
	\norm{\tilde{\eta}_n}_{L^{\infty}(I;L^2(\Omega))}
	\norm{\grad \Phi}_{L^{\infty}(\Omega)}
	\norm{\tilde{v}_n}_{L^{\infty}(I;L^2(\Omega))}
	T\cdot \delta .
\end{gather}
By repeating those arguments for other terms from 
\eqref{eq terms to estimate to get compactness 1 2}--\eqref{eq terms to estimate to get compactness 9 10}
one gets the inequality in \eqref{eq time difference estimated in L^2}, the convergence with $h\to 0$ is straightforward. This finishes the proof of lemma \ref{lem estimates for existance of a fixed point}. 
\\Lemma \ref{lem estimates for existance of a fixed point} is sufficient to conclude that for each fixed $n$ there exists a fixed point of the operator $\Lambda_n$ and therefore there exist triples $(\rho_n,v_n,\eta_n)$ which are solutions to approximated system.

\section{Convergence of approximated solutions}
\label{sec convergence of approximated solutions}
In Section \ref{sec approximated solutions} we showed that for every $n\in \mathbb{N}$ there exist approximated solutions $(\rho_n,v_n,\eta_n)$ satisfying \eqref{eq equations for approximated solutions}.
In this section our aim is to investigate the weak sequential stability and to show that approximate solutions found above (up to subsequence) converge to a weak solution of the problem \eqref{eq formulation of the problem - equations}.
\subsection{Energy estimates}
\label{sec energy estimates}
The first step is to show uniform with respect to $n$ boundedness of approximated solutions in order to get proper convergences.
\begin{lemma}
	\label{lem uniform estimates on rho_n v_n eta_n}
	Assume that $(\rho_n,v_n,\eta_n)$ satisfy \eqref{eq equations for approximated solutions} with initial conditions as in the assumption \ref{asmp initial conditions for approximated solutions}, then:
	\begin{align}
		\rho_{min}&\leq \rho_n\leq \rho_{max},
		\textrm{ with }\rho_{min},\rho_{max}\textrm{ as in }\eqref{asm initial condition on rho},
		\label{eq lem rho is bounded in L^{infty}}
	\\
		\eta_n&\in_b 
			L^{\infty}(I;L^1(\Omega))\cap L^1(I;L^{\NnadNminusDwa}(\Omega))
			\cap 
			L^{2}\pqty{I;W^{1,1}(\Omega)}\cap L^{1}\pqty{I;W^{1,\NnadNminusJeden}(\Omega)},
		\label{eq lem eta_n is bounded in four spaces}
	\\
		\sqrt{\eta_n}&\in_b L^{\infty}(I;L^2(\Omega))\cap L^{2}(I;W^{1,2}(\Omega)),
	\\
		v_n&\in_b L^{\infty}(I;L^2(\Omega)),
		\label{eq lem v_n in_b L^{infty}(I;L^2(Omega))}
	\\
		\forall_{r\in \qty[1,\frac{p(N+2)}{N}]}\quad v_n&\in_b L^r(I;L^r(\Omega)),
		\label{eq lem v_n in_b L^r(I;L^r(Omega))}
	\\
		\grad v_n&\in_b L^p(I;L^p(\Omega)),
		\label{eq lem v_n in_b L^{p}(I;W^{1,p}(Omega))}
	\end{align}
	where $\NnadNminusDwa$, $\NnadNminusJeden$ are any numbers satisfying:
	\begin{align}
		\begin{cases}
			\NnadNminusDwa&\in \left[1,\infty\right),
			\\
			\NnadNminusJeden&\in \left[1,\infty\right),
		\end{cases}
		\quad\textrm{for }N&=1,
		&
		\begin{cases}
			\NnadNminusDwa&\in \left[1,\infty\right),
			\\
			\NnadNminusJeden&\in \left[1,2\right),
		\end{cases}
		\quad\textrm{for }N&=2,
		&
		\begin{cases}
			\NnadNminusDwa&=\frac{N}{N-2},
			\\
			\NnadNminusJeden&=\frac{N}{N-1},
		\end{cases}
		\quad\textrm{for }&
		\left\{
		\begin{aligned}
		    N&\geq 3, \\
		    N&\in \mathbb{N}.
		\end{aligned}
		\right.
		\label{eq values of q_1 and q_2 for any N}
	\end{align}
	If additionally $\eta_0\in L^2(\Omega)$ and $\eta_{0,n}\to \eta_0$ strongly in $L^2(\Omega)$, then:
	\begin{equation}
	    \eta_{n}\in_b L^{\infty}(I;L^2(\Omega))\cap L^2(I;W^{1,2}(\Omega)).
	    \label{eq lem eta_n is bounded in L^infty(I;L^2) cap L^2(I;W^1,2)}
	\end{equation}
\end{lemma}
We start with a special case, when $\eta_{0}\in L^2(\Omega)$. Uniform boundedness of $\eta_n$ in $L^{\infty}(I;L^2(\Omega))\cap L^2(I;W^{1,2}(\Omega))$ is a consequence of lemma \ref{lem estimates on eta, L^2(I;W^{1,2})}. Notice, that estimates \eqref{eq lem estimates on eta, L^infty(I;L^2)} and \eqref{eq lem estimates on eta, L^2(I;W^{1,2})} requires boundedness of $\norm{\eta_{0,n}}_{L^2(\Omega)}$ and in particular boundednes of $\norm{\eta_{0}}_{L^2(\Omega)}$.
Other estimates can be asserted, by assuming $\eta_0\in L^r(\Omega)$ for certain $r>1$.
Bounds \eqref{eq lem rho is bounded in L^{infty}} are given by \eqref{rho_n is bounded from below and above}.
Uniform boundedness of $\eta_n$ in $L^{\infty}(I;L^1(\Omega))$ is given by conservation of mass, which is given by boundary conditions, so to get this, it is sufficient to assume that $\eta_{n,0}$ converges strongly to $\eta_0$ in $L^1(\Omega)$. 
Uniform boundedness of $\eta_n$ in $L^{\infty}(I;L^1(\Omega))$ is equivalent to uniform boundedness of $\sqrt{\eta_n}$ in $L^{\infty}(I;L^2(\Omega))$.
In other words:
\begin{align}
	&\textrm{conservation of mass}
	&
	&\hence
	&
	&\left\{
	\begin{aligned}
		\eta_n&\in_b L^{\infty}(I;L^1(\Omega)),\\
		\sqrt{\eta_n}&\in_b L^{\infty}(I;L^2(\Omega)).
	\end{aligned}
	\right.
	\label{eta in L{infty}(I;L{1}(Omega))}
\end{align}
In order to prove other boundedness stated in lemma \ref{lem uniform estimates on rho_n v_n eta_n} we need to use energy estimates. 
Therefore we are going to consider the following quantity:
\begin{equation}
	E(t)
	=
	\frac{1}{2}
	\braket{\rho_nv_n}{v_n}
	+
	\beta\int_{\Omega}\rho_n\Phi\dd{x}
	+
	\int_{\Omega}\eta_n\Phi\dd{x}
	+
	\int_{\Omega}\eta_n\log\eta_n\dd{x}.
\end{equation}
This energy consists respectively of kinetic energy, potential energy (part with $\Phi$) and energy related to the pressure given by $\eta_n$. 
The heuristic approach would be to calculate time derivative of $E(t)$ and replace $\partial_t\rho_n$, $\partial_t\eta_n$, $\braket{\rho_n\partial_tv_n}{v_n}$, and $\braket{\partial_t(\rho_nv_n)}{v_n}$ using \eqref{eq equations for approximated solutions}.
This way one would get:
\begin{gather}
	\partial_tE(t)
	=
	-
	\braket{S(\rho_n,Dv_n)}{Dv_n}
	-
	\int_{\Omega}
	\abs{\sqrt{\eta_n}\grad{\Phi}+2\grad{\sqrt{\eta_n}}}^2\dd{x}.
	\label{eq time derivative of energy}
\end{gather}
Analogous estimates in case of linear stress tensor were made in \cite{carrillo.karper.trivisa-DynamicsFluidParticle-2011}. In particular the way on how to treat terms related to $\grad\Phi$ was shown in the proof of \cite[Lem. 3.4]{carrillo.karper.trivisa-DynamicsFluidParticle-2011}.
In order to justify this heuristic one would need to test the equation 
\eqref{eq approximation of continuity equation for rho}
with $\frac{1}{2}\abs{v_n}^2+\beta\Phi$, the equations 
\eqref{eq approximation of momentum equation} and
\eqref{eq approximation of momentum equation v2} with $v_n$ instead of $\omega_k$ and equation \eqref{eq approximation of continuity equation for eta} with $\log\eta_n+1+\Phi$.
Testing the continuity equation and the momentum equation is straightforward, as $v_n$ and $\Phi$ are sufficiently regular. Similarly testing the Smoluchowski equation with $\Phi$ is justified because of regularity of $\Phi$. The problem is to justify testing the Smoluchowski equation with $1+\log\eta_n$.

The heuristic approach suggests the equality:
\begin{gather}
	\partial_t\int_{\Omega}\eta_n\log\eta_n\dd{x}
	=
	\int_{\Omega}\partial_t\eta_n\pqty{1+\log\eta_n}\dd{x}
	=\\=
	-\int_{\Omega} \pqty{1+\log\eta_n}\Div\pqty{\eta(v_n-\grad\Phi)-\grad\eta_n}\dd{x}
	=
	\int_{\Omega}(v_n-\grad{\Phi})\grad\eta_n-\abs{4\grad \sqrt{\eta_n}}^2\dd{x}.
\end{gather}
However $\log\eta_n$ might not be an admissible test function, because $\eta_n$ might take values close to 0, hence $\grad \log{\eta_n}=\frac{\grad\eta_n}{\eta_n}$ might not be properly integrable.
Instead we will show the equality between the first and the last term in the integral form:
\begin{equation}
	\int_{\Omega}\eta_n(\tau)\log\eta_n(\tau)\dd{x}
	-
	\int_{\Omega}\eta_n(0)\log\eta_n(0)\dd{x}
	=
	\int_{0}^{\tau}\int_{\Omega}
	\pqty{
	(v_n-\grad{\Phi})\grad\eta_n
	-
	\abs{4\grad\sqrt{\eta_n}}^2
	}\dd{x}\dd{t}.
\end{equation}
First of all let us fix $n$ and introduce approximating particle density separated from zero:
\begin{equation}
	\forall_{a\in \mathbb{R}^+}\forall_{(t,x)\in I\times\Omega}
	\quad
	\eta_{n,a}\coloneqq \max(a,\eta_n).
\end{equation}
We use it to consider the equality:
\begin{equation}
	\int_{0}^{\tau}\int_{\Omega}\partial_t\pqty{\eta_n\log\eta_{n,a}}\dd{x}\dd{t}
	=
	\int_{0}^{\tau}\int_{\Omega}
	\pqty{
	\partial_t\eta_n\log\eta_{n,a} + \frac{\eta_n}{\eta_{n,a}}\partial_t\eta_{n,a}
	}\dd{x}\dd{t}.
	\label{eq partial_t(eta_n log eta_{n a})}
\end{equation}
Notice, that $\eta_{n,a}$ is bounded from below by $a$, so $\log\eta_{n,a}$ is bounded from below by $\log a$ and also $\log z$ grows slower than $z$ as $z\to \infty$.
Therefore regularity of $\eta_n$ (from the remark \ref{rem estimates on eta, L^infty(I;L^2) cap L^2(I;W^1,2)} as $n$ is fixed) asserts, that $\log\eta_{n,a}$ is a proper test function for $\partial_{t}\eta_n$. When it comes to the term $\frac{\eta_n}{\eta_{n,a}}\partial_t\eta_{n,a}$, notice, that $\eta_n\in L^{\infty}(I;L^2(\Omega)) \cap L^2(I;W^{1,2}(\Omega))$ so in particular $\eta_n$ is measurable, so the sets:
\begin{align}
	Q_a&=\qty{(t,x)\in [0,\tau]\times \Omega:\eta_n >a},
	\\
	Q_a'&=\qty{(t,x)\in [0,\tau]\times \Omega:\eta_n \leq a}
\end{align}
are measurable.
In particular on the set $Q_a$ we have:
\begin{equation}
	\frac{\eta_n}{\eta_{n,a}}\partial_t\eta_{n,a} =1\cdot \partial_t\eta_{n,a}.
\end{equation}
On the other hand on the set $Q_a'$ we have:
\begin{equation}
	\frac{\eta_n}{\eta_{n,a}}\leq 1.
\end{equation}
Also $\eta_{n,a}$ restricted to $Q_a'$ is equal to $a$.
Therefore $\eta_{n,a}$ is equal to constant $a$ on a measurable set $Q_a'$, so its time derivative $\partial_t\eta_{n,a}$ is equal to 0 almost everywhere on the set $Q_a'$ and:
\begin{equation}
	\frac{\eta_n}{\eta_{n,a}}\partial_t\eta_{n,a} =0= \partial_t\eta_{n,a}\quad \textrm{a.e. in }Q_a'.
\end{equation}
In particular we get:
\begin{equation}
	\int_{0}^{\tau}\int_{\Omega}
	\frac{\eta_n}{\eta_{n,a}}\partial_t\eta_{n,a}
	\dd{x}\dd{t}
	=
	\int_{0}^{\tau}\int_{\Omega}\partial_t\eta_{n,a}
	\dd{x}\dd{t}.
	\label{eq partial_t eta_{n a}}
\end{equation}
Therefore from \eqref{eq partial_t(eta_n log eta_{n a})} and \eqref{eq partial_t eta_{n a}} we obtain:
\begin{gather}
	\int_{0}^{\tau}\int_{\Omega}\partial_t\pqty{\eta_n\log\eta_{n,a}}
	\dd{x}\dd{t}
	-
	\int_{0}^{\tau}\int_{\Omega}\partial_t\pqty{\eta_{n,a}}
	\dd{x}\dd{t}
	=
	\int_{0}^{\tau}\int_{\Omega}\partial_t\eta_n\log\eta_{n,a}
	\dd{x}\dd{t}
	=...
\end{gather}
substituting $\partial_t\eta_n$ with \eqref{eq approximation of continuity equation for eta} we get:
\begin{gather}	
	...=
	-\int_{0}^{\tau}\int_{\Omega}
	\Div\pqty{\eta_n(v_n-\grad{\Phi})-\grad\eta_n}\log\eta_{n,a}
	\dd{x}\dd{t}
	=... ,
\end{gather}
and using boundary conditions for $\eta_n$ we can integrate by parts:
\begin{gather}	
	...=
	\int_{0}^{\tau}\int_{\Omega}
	\pqty{\eta_n(v_n-\grad{\Phi})-\grad\eta_n}\frac{\grad\eta_{n,a}}{\eta_{n,a}}
	\dd{x}\dd{t}.
\end{gather}
Consequently:
\begin{gather}
	\int_{\Omega}\eta_n({\tau})\log\eta_{n,a}({\tau})
	\dd{x}
	-
	\int_{\Omega}\eta_n(0)\log\eta_{n,a}(0)\dd{x}
	-
	\int_{\Omega}\eta_{n,a}({\tau})\dd{x}
	+
	\int_{\Omega}\eta_{n,a}(0)\dd{x}
	=\\=
	\int_{0}^t\int_{\Omega}
	\frac{\eta_n}{\eta_{n,a}}(v_n-\grad{\Phi})\grad\eta_{n,a}
	\dd{x}\dd{t}
	-
	\int_{0}^t\int_{\Omega}
	\grad\eta_n\frac{\grad\eta_{n,a}}{\eta_{n}}
	\dd{x}\dd{t}.
\end{gather}
Next we again use the fact, that (for fixed $n$) $\eta_n\in L^{\infty}(I;L^2(\Omega)) \cap L^2(I;W^{1,2}(\Omega))$ to claim, that:
\begin{equation}
	\grad \eta_{n,a}=
	\left\{
	\begin{aligned}
		&\grad \eta_n&\mbox{ if }\eta_n>a,\\
		&0&\mbox{ if }\eta_n\leq a,
	\end{aligned}
	\right.
	\quad
	\textrm{a.e. in }I\times \Omega.
\end{equation}
Therefore:
\begin{gather}
	\int_{\Omega}\eta_n({\tau})\log\eta_{n,a}({\tau})\dd{x}
	-
	\int_{\Omega}\eta_n(0)\log\eta_{n,a}(0)\dd{x}
	-
	\int_{\Omega}\eta_{n,a}({\tau})\dd{x}
	+
	\int_{\Omega}\eta_{n,a}(0)\dd{x}
	+
	\int_{Q_a}
	\frac{(\grad\eta_{n})^2}{\eta_{n}}\dd{x}\dd{t}
	=\\=
	\int_{Q_a}
	(v_n-\grad{\Phi})2\sqrt{\eta_n}\grad\sqrt{\eta_{n}}\dd{x}\dd{t}
\end{gather}
and consequently
\begin{gather}
	\int_{\Omega}\eta_n({\tau})\log\eta_{n,a}({\tau})\dd{x}
	-
	\int_{\Omega}\eta_n(0)\log\eta_{n,a}(0)\dd{x}
	-
	\int_{\Omega}\eta_{n,a}({\tau})\dd{x}
	+
	\int_{\Omega}\eta_{n,a}(0)\dd{x}
	+
	4\norm{\grad{\sqrt{\eta_n}}}_{L^2(Q_a)}^2
	= \\ =
	\int_{Q_a}
	(v_n-\grad{\Phi})2\sqrt{\eta_n}\grad\sqrt{\eta_{n}}\dd{x}\dd{t}
	\leq
	2\norm{v_n-\grad{\Phi}}_{L^{\infty}(Q_a)}
	\norm{\sqrt{\eta_n}}_{L^2(Q_a)}
	\norm{\grad\sqrt{\eta_n}}_{L^2(Q_a)}
	\leq \\ \leq
	2\norm{v_n-\grad{\Phi}}_{L^{\infty}(I\times\Omega)}
	\norm{\eta_n}_{L^1(I\times \Omega)}
	\norm{\grad\sqrt{\eta_n}}_{L^2(Q_a)}
	\leq 
	2T\norm{v_n-\grad{\Phi}}_{L^{\infty}(I\times\Omega)}
	\norm{\eta_n}_{L^{\infty}(I;L^1(\Omega))}
	\norm{\grad\sqrt{\eta_n}}_{L^2(Q_a)},
\end{gather}
that is:
\begin{gather}
    \begin{gathered}
        \int_{\Omega}\eta_n({\tau})\log\eta_{n,a}({\tau})\dd{x}
    	-
    	\int_{\Omega}\eta_n(0)\log\eta_{n,a}(0)\dd{x}
    	-
    	\int_{\Omega}\eta_{n,a}({\tau})\dd{x}
    	+
    	\int_{\Omega}\eta_{n,a}(0)\dd{x}
    	+
    	4\norm{\grad{\sqrt{\eta_n}}}_{L^2(Q_a)}^2
        \leq \\ \leq 
    	2T\norm{v_n-\grad{\Phi}}_{L^{\infty}(I\times\Omega)}
    	\norm{\eta_n}_{L^{\infty}(I;L^1(\Omega))}
    	\norm{\grad\sqrt{\eta_n}}_{L^2(Q_a)}.
    \end{gathered}
    \label{eq inequality crucial for estimates for eta}
\end{gather}
We perform those calculations at the level of $n$-approximation, so $v_n \in L^{\infty}(I\times \Omega)$.
This, together with conservation of mass of $\eta_n$, gives us, that in the inequality \eqref{eq inequality crucial for estimates for eta} all the terms, except for the norm $\norm{\grad\sqrt{\eta_n}}_{L^2(Q_a)}$, are bounded uniformly with $a$. 
Let us notice that in the inequality \eqref{eq inequality crucial for estimates for eta} on the right hand side there is a term $\norm{\grad\sqrt{\eta_n}}_{L^2(Q_a)}$ whereas on the left hand side there is $\norm{\grad\sqrt{\eta_n}}_{L^2(Q_a)}^2$ (the same term in the second power).
If the term $\norm{\grad\sqrt{\eta_n}}_{L^2(Q_a)}$ were not bounded uniformly with respect to $a$, then for sufficiently small $a$ we would get, that in the inequality \eqref{eq inequality crucial for estimates for eta} the left hand side would be bigger than the right hand side. This contradicts the inequality \eqref{eq inequality crucial for estimates for eta}.
Hence, the term $\norm{\grad\sqrt{\eta_n}}_{L^2(Q_a)}$ has to be bounded uniformly with respect to $a$.
Therefore in the equation:
\begin{gather}
	\int_{\Omega}\eta_n({\tau})\log\eta_{n,a}({\tau})\dd{x}
	-
	\int_{\Omega}\eta_n(0)\log\eta_{n,a}(0)\dd{x}
	-
	\int_{\Omega}\eta_{n,a}({\tau})\dd{x}
	+
	\int_{\Omega}\eta_{n,a}(0)\dd{x}
	+
	\int_{Q_a}
	4\abs{\grad\sqrt{\eta_n}}^2\dd{x}\dd{t}
	=\\=
	\int_{Q_a}
	(v_n-\grad{\Phi})2\sqrt{\eta_n}\grad\sqrt{\eta_{n}}\dd{x}\dd{t}
\end{gather}
we can use the dominated convergence theorem to converge with $a\to 0$ to get:
\begin{gather}
	\int_{\Omega}\eta_n({\tau})\log\eta_{n}({\tau})\dd{x}
	-
	\int_{\Omega}\eta_n(0)\log\eta_{n}(0)\dd{x}
	-
	\int_{\Omega}\eta_{n}({\tau})\dd{x}
	+
	\int_{\Omega}\eta_{n}(0)\dd{x}
	+
	\int_{Q_0}
	4\abs{\grad\sqrt{\eta_n}}^2\dd{x}\dd{t}
	=\\=
	\int_{Q_0}
	(v_n-\grad{\Phi})2\sqrt{\eta_n}\grad\sqrt{\eta_{n}}\dd{x}\dd{t}.
\end{gather}
Here we need to recall, that $f(z)=z\log z$ can be extended continuously to $z=0$ by taking $f(0)\coloneqq 0$. From conservation of mass we get:
\begin{equation}
	\int_{\Omega}\eta_n({\tau})\log\eta_{n}({\tau})\dd{x}
	-
	\int_{\Omega}\eta_n(0)\log\eta_{n}(0)\dd{x}
	+
	\int_{Q_0}
	4\abs{\grad\sqrt{\eta_n}}^2\dd{x}\dd{t}
	=
	\int_{Q_0}
	(v_n-\grad{\Phi})2\sqrt{\eta_n}\grad\sqrt{\eta_{n}}\dd{x}\dd{t}.
\end{equation}
Finally we need to recall that $\eta_n\geq 0$, so $\eta_n$ restricted to $Q_0'$ is equal to 0 a.e., therefore $\sqrt{\eta_n}$ is equal to 0 a.e. on $Q_0'$ and hence $\grad\sqrt{\eta_n}$ is equal to 0 a.e. on that set. Therefore integrals over $Q_0$ can be replaced with integrals over $[0,\tau]\times \Omega$:
\begin{equation}
	\int_{\Omega}\eta_n({\tau})\log\eta_{n}({\tau})\dd{x}
	-
	\int_{\Omega}\eta_n(0)\log\eta_{n}(0)\dd{x}
	+
	\int_{0}^{\tau}\int_{\Omega}
	4\abs{\grad\sqrt{\eta_n}}^2\dd{x}\dd{t}.
	=
	\int_{0}^{\tau}\int_{\Omega}
	(v_n-\grad{\Phi})2\sqrt{\eta_n}\grad\sqrt{\eta_{n}}\dd{x}\dd{t}.
\end{equation}
This way we rigorously showed the equality \eqref{eq time derivative of energy} in the integral form:
\begin{gather}
	E(\tau)
	=
	E(0)
	-\int_0^\tau\braket{S(\rho_n,Dv_n)}{Dv_n}\dd{t}
	-\int_0^\tau
	\int_{\Omega}
	\abs{\sqrt{\eta_n}\grad{\Phi}+2\grad{\sqrt{\eta_n}}}^2\dd{x}\dd{t}.
\end{gather}
If we use estimates from \eqref{eq stress tensor estimates in Lp} then we get:
\begin{gather}
	E(\tau)
	\leq
	E(0)
	-
	c_{min}\cdot C_{Korn}^p
	\norm{\grad v_n}_{L^p(0,\tau;L^p(\Omega))}^p
	-
	\norm{\sqrt{\eta_n}\grad{\Phi}+2\grad{\sqrt{\eta_n}}}_{L^2(0,\tau;L^2(\Omega))}^2.
	\label{eq energy inequality in integral form}
\end{gather}
In particular function $z\mapsto z\log z$ is bounded from below, so as external potential $\Phi$ is bounded from below, then values of $E(\cdot)$ are bounded from below as well. As $E(\tau)$ is decreasing then we know that $E(\tau)$ and all its components are bounded from above by a constant dependent on $E(0)$. This also means that components on the RHS of \eqref{eq energy inequality in integral form} cannot become too negative, so summarising the above:
\begin{align}
	\rho_{min}\norm{v_n(t)}_2^2
	\leq 
	\rho_{n,min}\braket{v_n}
	\leq 
	\braket{\rho_nv_n}{v_n}
	&\leq C(E(0))
	&
	&\hence
	&
	v_{n}&\in_b L^{\infty}(I;L^2(\Omega)),
	\label{v_n in_b L^{infty}(I;L^2(Omega))}
\\
	\norm{\grad v_n}_{L^p(I;L^p(\Omega))}^p&\leq C(E(0))
	&
	&\hence
	&
	v_{n}&\in_b L^{p}(I;W^{1,p}(\Omega)),
	\label{v_n in_b L^{p}(I;W^{1,p}(Omega))}
\\
	\norm{\sqrt{\eta_n}\grad{\Phi}+2\grad{\sqrt{\eta_n}}}_{L^2(I;L^2(\Omega))}^2
	&\leq C(E(0)).
	\label{eq norm(sqrt(eta_n)grad Phi+2grad(sqrt(eta_n))) leq const}
\end{align}
We can interpolate estimates \eqref{v_n in_b L^{infty}(I;L^2(Omega))} and \eqref{v_n in_b L^{p}(I;W^{1,p}(Omega))} to get:
\begin{equation}
	\forall_{r\in \qty[1,\frac{p(N+2)}{N}]}\quad v_n\in_b L^r(I;L^r(\Omega)).
	\label{v_n in_b L^r(I;L^r(Omega))}
\end{equation}
From \eqref{eta in L{infty}(I;L{1}(Omega))} we know that $\sqrt{\eta_n}\in_b L^{\infty}(I;L^2(\Omega))$, 
we assume that $\grad{\Phi}\in L^{\infty}(\Omega)$, so $\sqrt{\eta_n}\grad{\Phi}\in_b L^{\infty}(I;L^2(\Omega))$, 
and from \eqref{eq norm(sqrt(eta_n)grad Phi+2grad(sqrt(eta_n))) leq const} we get:
\begin{align}
	\norm{\grad{\sqrt{\eta_n}}}_{L^2(I;L^2(\Omega))}^2
	&\leq
	C(E(0),\norm{\eta_{n,0}}_{L^1(\Omega)},\norm{\grad\Phi}_{L^{\infty}(\Omega)})
	&
	&\hence
	&
	\sqrt{\eta_{n}}&\in_b L^{2}(I;W^{1,2}(\Omega)).
	\label{grad sqrt eta in L{2}(I;L{2}(Omega))}
\end{align}
This way we get:
\begin{equation}
	\sqrt{\eta_n}\in_b L^{2}(I;W^{1,2}(\Omega))
	\henceB 
	\sqrt{\eta_n}\in_b L^{2}(I;L^{2\NnadNminusDwa}(\Omega))
	\henceB 
	\eta_n\in_b L^{1}(I;L^{\NnadNminusDwa}(\Omega)),
	\quad \NnadNminusDwa\textrm{ as in }\eqref{eq values of q_1 and q_2 for any N}.
	\label{eta in L{1}(I;L{N/(N-2)}(Omega))}
\end{equation}
We can also get different estimate with higher integrability w.r.t. time at the cost of lower integrability w.r.t. space, using Sobolev embeddings and H\"older inequalities ($\NnadNminusDwa$, $\NnadNminusJeden$ are as in \eqref{eq values of q_1 and q_2 for any N}):
\begin{align}
		&
		\left.
		\begin{aligned}
			&\eqref{eta in L{infty}(I;L{1}(Omega))}&&\hence &
			\sqrt{\eta_n}&\in_b L^{\infty}(I;L^2(\Omega))\\
			&\eqref{grad sqrt eta in L{2}(I;L{2}(Omega))}&&\hence &
			\grad\sqrt{\eta_n}&\in_b L^2(I;L^2(\Omega))
		\end{aligned}
		\right\}
	&
		&\hence 
	&
		\grad\eta_n=2\sqrt{\eta_n}\grad\sqrt{\eta_{n}}
		&\in_b L^{2}(I;L^1(\Omega)),
		\label{grad eta in L{2}(I;L{1}(Omega))}
	\\
		&
		\left.
		\begin{aligned}
			&\eqref{eta in L{infty}(I;L{1}(Omega))}&&\hence &
			\eta_n&\in_b L^{\infty}(I;L^1(\Omega))\\
			&\eqref{grad eta in L{2}(I;L{1}(Omega))}&&\hence &
			\grad\eta_n&\in_b L^{2}(I;L^1(\Omega))
		\end{aligned}
		\right\}
	&
		&\hence 
	&
		\eta_n&\in_b L^2(I;W^{1,1}(\Omega)),
		\label{eta in L{2}(I;W{1,1}(Omega))}
	\\
		&
		\left.
		\begin{aligned}
			&\eqref{eta in L{2}(I;W{1,1}(Omega))}&&\hence &
			\eta_n\in_b L^2(I;W^{1,1}(\Omega))
		\end{aligned}
		\right.
	&
		&\hence 
	&
		\eta_n&\in_b  L^2(I;L^{\NnadNminusJeden}(\Omega)),
		\label{eta in L{2}(I;L{N/(N-1)}(Omega))}
	\\
		&
		\left.
		\begin{aligned}
			&\eqref{eta in L{1}(I;L{N/(N-2)}(Omega))}&&\hence &
			\sqrt{\eta_n}&\in_b  L^2(I;L^{2\NnadNminusDwa}(\Omega)) \\
			&\eqref{grad sqrt eta in L{2}(I;L{2}(Omega))}&&\hence &
			\grad\sqrt{\eta_n}&\in_b L^2(I;L^2(\Omega))
		\end{aligned}
		\right\}
	&
		&\hence 
	&
		\grad\eta_n=2\sqrt{\eta_n}\grad\sqrt{\eta_{n}}
		&\in_b L^{1}(I;L^{\NnadNminusJeden}(\Omega)),
		\label{grad eta in L{1}(I;L{N/(N-1)}(Omega))}
	\\
		&
		\left.
		\begin{aligned}
			&\eqref{grad eta in L{1}(I;L{N/(N-1)}(Omega))}&&\hence &
			\grad\eta_n&\in_b L^{1}(I;L^{\NnadNminusJeden}(\Omega))\\
			&\eqref{eta in L{2}(I;L{N/(N-1)}(Omega))}&&\hence &
			\eta_n&\in_b L^{2}(I;L^{\NnadNminusJeden}(\Omega))
		\end{aligned}
		\right\}
	&
		&\hence 
	&
		\eta_n&\in_b L^{1}(I;W^{1,\NnadNminusJeden}(\Omega)).
		\label{eta in L{1}(I;W{1,N/(N-1)}(Omega))}
\end{align}
This finishes the proof of lemma \ref{lem uniform estimates on rho_n v_n eta_n}.
Notice that for $\NnadNminusDwa$ there exists $\NnadNminusJeden$ such that $L^{1}(I;W^{1,\NnadNminusDwa}(\Omega))\subset L^1(I;L^{\NnadNminusJeden}(\Omega))$ so the estimate \eqref{eta in L{1}(I;W{1,N/(N-1)}(Omega))} does not improve integrability of $\eta_n$ (comparing to \eqref{eta in L{1}(I;L{N/(N-2)}(Omega))}). 
Further we will need integrability in $(p'+\varepsilon)$-Bochner space ($\varepsilon\geq 0$), given by the interpolation:
\begin{align}
	&
	\left.
	\begin{aligned}
		&\eqref{eta in L{infty}(I;L{1}(Omega))}&&\hence &
		\eta_n&\in_b L^{\infty}(I;L^{1}(\Omega))\\
		&\eqref{eta in L{1}(I;L{N/(N-2)}(Omega))}&&\hence &
		\eta_n&\in_b L^{1}(I;L^{\NnadNminusDwa}(\Omega))
	\end{aligned}
	\right\}
	&
	&\hence 
	&&
	\left\{
	\begin{aligned}
		N&\leq 2 & &\hence &  
		&\forall_{r\in [1,\frac{p+\varepsilon(p-1)}{1+\varepsilon(p-1)})} \quad\eta_n\in_b L^{p'+\varepsilon}(I;L^{r}(\Omega)),\\
		N&> 2 & &\hence & 
		&\eta_n\in_b L^{p'+\varepsilon}\pqty{I;L^{\frac{Np+N(p-1)\varepsilon}{Np-2p+2+N(p-1)\varepsilon}}(\Omega)}.
	\end{aligned}
	\right.
	\label{eta in L{p'}(I;L{Np/{Np-2p+2}}(Omega))}
\end{align}
\begin{corollary}
	Uniform with respect to $n$ estimates from lemma \ref{lem uniform estimates on rho_n v_n eta_n}  by the Banach--Alaoglu theorem give the following convergences (for subsequences if necessary):
	\begin{align}
		\forall_{q\in [1,\infty)}
		\quad
		\rho_{n}&\rightharpoonup \rho 
		&
		\textrm{in }&L^q(I;L^q(\Omega)),
		\label{rho converges wealy in L{r}(I;L{r})}
	\\
		\rho_n&\xrightharpoonup{*}\rho 
		&
		\textrm{in }&L^{\infty}(I;L^{\infty}(\Omega)),
		\label{rho converges weakly* in L{infty}(I;L{infty})}
	\\
		\eta_n &\rightharpoonup \eta 
		&
		\textrm{in }& L^2(I;L^{\NnadNminusJeden}(\Omega)),
		\label{eta converges weakly in L{2}(I;L{N/(N-1)})}
	\\
		v_n&\xrightharpoonup{*} v
		&
		\textrm{in }& L^{\infty}(I;L^2(\Omega)),
		\label{v converges weakly* in L{2}(I;L{infty})}
	\\
		v_n&\rightharpoonup v
		&
		\textrm{in }& L^p(I;V_p(\Omega))\textrm{ and also in }L^p(I;W^{1,p}(\Omega)),
		\label{v converges weakly in L{p}(I;W{1,p})}
	\\
		\forall_{r\in \qty[1,\frac{p(N+2)}{N}]}\quad
		v_n&\rightharpoonup v
		&
		\textrm{in }& L^{r}(I;L^{r}(\Omega)).
		\label{v converges weakly in L{r}(I;L{r})}
	\end{align}
\end{corollary}
Also notice, that as functions $(\rho_n,v_n,\eta_n)$ are approximated solutions, so they also are fixed points of operators $\Lambda_n$, so one can repeat for them estimates from Section \ref{sec existance of a fixed point - compactness} with minor difference: now we can use uniform w.r.t. $n$ estimates on $\eta_n$, that is \eqref{eq lem eta_n is bounded in four spaces}.
Notice that if 
\begin{equation}
	L^{\NnadNminusDwa}(\Omega)\subset L^2(\Omega) \textrm{, that is for }\NnadNminusDwa\geq 2\henceS N\leq 4,
	\label{eq N leq 4}
\end{equation}
then we can estimate:
\begin{gather}
	\int_0^{T-\delta}
	\int_{s}^{s+\delta}
	\braket{\tilde{\eta}_n(t)(-\grad \Phi)}{\tilde{v}_n(s+\delta)}
	\dd{t}\dd{s}
\leq \\ \leq
	C(\Omega)
	\int_0^{T-\delta}
	\int_{s}^{s+\delta}
	\norm{\tilde{\eta}_n(t)}_{L^{\NnadNminusDwa}(\Omega)}
	\norm{\grad \Phi}_{L^{\infty}(\Omega)}
	\norm{\tilde{v}_n(s+\delta)}_{L^{2}(\Omega)}
	\dd{t}\dd{s}
\leq \\ \leq
	C(\Omega)
	\int_0^T
	\norm{\tilde{\eta}_n(t)}_{L^{\NnadNminusDwa}(\Omega)}
	\norm{\grad \Phi}_{L^{\infty}(\Omega)}
	\norm{\tilde{v}_n}_{L^{\infty}(I;L^{2}(\Omega))}
	\norm{1}_{L^1(J_t)}
	\dd{t}
\leq \\ \leq
	C(\Omega)
	\norm{\tilde{\eta}_n(t)}_{L^1\qty(I;L^{\NnadNminusDwa}(\Omega))}
	\norm{\grad \Phi}_{L^{\infty}(\Omega)}
	\norm{\tilde{v}_n}_{L^{\infty}(I;L^{2}(\Omega))}
	\delta.
\end{gather}
If $\eta_0\in L^2(\Omega)$ then instead of \eqref{eq lem eta_n is bounded in four spaces} we can use \eqref{eq lem eta_n is bounded in L^infty(I;L^2) cap L^2(I;W^1,2)} and repeat the reasoning from \ref{sec existance of a fixed point - compactness} to get estimates independent of $N$:
\begin{gather}
	\int_0^{T-\delta}
	\int_{s}^{s+\delta}
	\braket{\tilde{\eta}_n(t)(-\grad \Phi)}{\tilde{v}_n(s+\delta)}
	\dd{t}\dd{s}
\leq \\ \leq
	\norm{\tilde{\eta}_n}_{L^{\infty}(I;L^2(\Omega))}
	\norm{\grad \Phi}_{L^{\infty}(\Omega)}
	\norm{\tilde{v}_n}_{L^{\infty}(I;L^2(\Omega))}
	T\cdot \delta.
\end{gather}
Those estimates together with the reasoning from Section \ref{sec existance of a fixed point - compactness} give that:
\begin{gather}
	\sup_n\norm{\tau_h v_n-v_n}_{L^2(0,T-h;L^2(\Omega))}\xrightarrow{h\to 0}0.
	\label{sup{tau_h v_n - v_n}_{L^2(0,T-h;L^2(Omega))}}
\end{gather}
By \eqref{v_n in_b L^{infty}(I;L^2(Omega))}, \eqref{v_n in_b L^{p}(I;W^{1,p}(Omega))}, \eqref{v_n in_b L^r(I;L^r(Omega))},
compact embedding $W^{1,p}(\Omega)\cap L^2(\Omega) \hookrightarrow\hookrightarrow L^{r}(\Omega)$ for $r< \frac{p(N+2)}{N}$, and \eqref{sup{tau_h v_n - v_n}_{L^2(0,T-h;L^2(Omega))}}, using lemma \ref{lem simon, compactness}, \eqref{eq thm simon, p<q, time difference} we get:
\begin{equation}
	\begin{aligned}
	    \textrm{for $N\leq 4$ or $\eta_0\in L^2(\Omega)$ we have: }
		\forall_{r\in \left[1,\frac{p(N+2)}{N}\right)}\quad
		v_n&\to v
		&
		\textrm{in }& L^{r}(I;L^{r}(\Omega)).
		\label{v converges strongly in L{r}(I;L{r})}
	\end{aligned}
\end{equation}
\subsection{Limit for continuity equation}
\label{sec limit continuity equation}
Due to estimates on $\qty{v_n}_{n\in\mathbb{N}}$ one can improve convergence of $\qty{\rho_n}_{n\in\mathbb{N}}$, that is:
\begin{lemma}
	\label{lem rho converges strongly in C(I;L{r})}
	If triples $(\rho_n,v_n,\eta_n)$ are solutions to the equations \eqref{eq approximation of continuity equation for rho},
	\eqref{eq approximation of continuity equation for eta},
	\eqref{eq approximation of momentum equation} and if $\qty{\rho_{0,n}}$ converges strongly in $L^r(\Omega)$ for $r\in [1,\infty)$ to $\rho_0$, 
	then:
	\begin{gather}
		\forall_{r\in [1,\infty)}
		\quad
		\rho_n
		\to
		\rho
		\quad
		\textrm{in }C(I;L^r(\Omega))
		\label{rho converges strongly in C(I;L{r})}
	\end{gather}
	and $\rho$ together with the limit $v_n\rightharpoonup v$ in $L^p(I;W^{1,p}(\Omega))$ satisfies the continuity equation \eqref{eq formulation of the problem - equations - rho} in distributional sense.
\end{lemma}
\begin{proof}
	This result is analogous to \cite[Prop. 2]{frehse.ruzicka-NonhomogeneousGeneralizedNewtonian-2008} and can be proven in exactly the same way, by the methods from \cite[Thm. 2.4]{lions-MathematicalTopicsFluid-1996} (for the case $p=2$) and \cite{retelsdorf-ExistenzFurInhomogene-2002} (for the $L^p$ structure).
\end{proof}
\subsection{Limit for the Smoluchowski equation}
\label{sec limit smoluchowski equation}
\begin{lemma}
	\label{lem eta converges strongly}
	Let us assume
	$\qty{\eta_{n,0}}_{n\in\mathbb{N}}$ converges strongly to $\eta_0$ in $L^r(\Omega)$ for certain $r> 1$, triples $(\rho_n,v_n,\eta_n)$ are solutions to the equations \eqref{eq approximation of continuity equation for rho},
	\eqref{eq approximation of continuity equation for eta},
	\eqref{eq approximation of momentum equation}
	and  $\qty{\int_{\Omega} \eta_{n,0}\ln \eta_{n,0}\dd{x}}_{n\in\mathbb{N}}$ is uniformly bounded. Then
	\begin{align}
	\begin{aligned}
		\textrm{ for }N\in \qty{1,2}, \quad
		&\forall_{r\in [1,p)}
		&
		\eta_n&\to \eta\quad\textrm{ in }L^{p'}(I;L^{r}(\Omega)),\\
		\textrm{ for }N\in \qty{3,4}, \quad
		&\forall_{r\in [1,\frac{Np}{Np-2p+2})}
		&
		\eta_n&\to \eta\quad\textrm{ in }L^{p'}(I;L^{r}(\Omega)),\\
		&&\eta_n&\to \eta\quad\textrm{ in }L^{p'}(I;W^{-1,p'}(\Omega)).
	\end{aligned}
	\label{eta converges strongly}
	\end{align}
	If additionally $\qty{\eta_{n,0}}_{n\in\mathbb{N}}$ converges strongly to $\eta_0$ in $L^2(\Omega)$, then:
	\begin{gather}
	\begin{aligned}
	    \textrm{for }N&\leq 2
	    &
	    &\forall_{r\in [1,\infty)}
	    &
	    \eta_{n}&\to \eta \quad \textrm{ in }L^{2}(I;L^{r}(\Omega)) ,
	    \\
	    \textrm{for }N&> 2
	    &
	    &\forall_{r\in \left[1,\frac{2n}{n-2}\right) }
	    &
	    \eta_{n}&\to \eta \quad \textrm{ in }L^{2}(I;L^{r}(\Omega)),
    \end{aligned}
	\label{eta converges strongly when eta_0 in L^2}
    \\
	\begin{aligned}
	    &&&&L^{2}(I;L^{r}(\Omega))&\hookrightarrow L^{p'}(I;L^{r}(\Omega)),
	    \\
	    &&&&L^{2}(I;L^{r}(\Omega))&\hookrightarrow L^{p'}(I;W^{-1,p'}(\Omega)).
	\end{aligned}
	\end{gather}
	Additionally in all of the above cases
	functions $(v,\eta)$ satisfy the continuity equation with dissipation \eqref{eq formulation of the problem - equations - eta} in weak sense \eqref{eq weak formulation of the problem - equations - eta}.
\end{lemma}
\begin{proof}
	Convergences from \eqref{eta converges strongly} and \eqref{eta converges strongly when eta_0 in L^2} can be proven analogously, so we will cover them simultaneously.
	We want to use lemma \ref{lem simon, compactness}.
	For the case \eqref{eta converges strongly} we will use \eqref{eq thm simon, p<q, time derrivative in L1} and for the case
	\eqref{eta converges strongly when eta_0 in L^2}
	we will use \eqref{eq thm simon, p=q, time derrivative in L1}.
	
	In the case \eqref{eta converges strongly when eta_0 in L^2} proving boundedness of $\eta_n$ is straightforward, as:
	\begin{equation}
	    \begin{aligned}
    	    \textrm{for }N&\leq 2
    	    &
    	    &\forall_{r\in [1,\infty)}
    	    &
    	    W^{1,2}(\Omega)&\hookrightarrow\hookrightarrow L^r(\Omega),
    	    \\
    	    \textrm{for }N&> 2
    	    &
    	    &\forall_{r\in [1,\frac{2N}{N-2})}
    	    &
    	    W^{1,2}(\Omega)&\hookrightarrow\hookrightarrow L^r(\Omega),
    	\end{aligned}
	\end{equation}
	so we can take $X=W^{1,2}(\Omega)$, $B=L^r(\Omega)$.
	
	In the case \eqref{eta converges strongly} we need boundedness of $\eta_n$ in certain $L^q(I;B)$, where $q>p'$ and either $B=L^r(\Omega)$ or $B=W^{-1,p'}(\Omega)$.
	This is granted by \eqref{eta in L{p'}(I;L{Np/{Np-2p+2}}(Omega))}.
	Let us notice that for $\varepsilon>0$, $p>1$, $N=1,2$:
	\begin{align}
		\frac{p+\varepsilon(p-1)}{1+\varepsilon(p-1)}
		&<p,
		&
		&\textrm{and}
		&
		\frac{p+\varepsilon(p-1)}{1+\varepsilon(p-1)}&\xrightarrow{\varepsilon\to 0} p,
	\end{align} 
	and for $\varepsilon>0$, $p>1$, $N= 3,4$:
	\begin{align}
		\frac{Np+N(p-1)\varepsilon}{Np-2p+2+N(p-1)\varepsilon}
		&
		<\frac{Np}{Np-2p+2},
		&
		&\textrm{and}
		&
		\frac{Np+N(p-1)\varepsilon}{Np-2p+2+N(p-1)\varepsilon}
		&\xrightarrow{\varepsilon\to 0} \frac{Np}{Np-2p+2},
	\end{align}
	that is fractions $\frac{p+\varepsilon(p-1)}{1+\varepsilon(p-1)}$ covers values smaller, yet close to $p$ and analogously fractions $\frac{Np+N(p-1)\varepsilon}{Np-2p+2+N(p-1)\varepsilon}$ covers values close to  $\frac{Np}{Np-2p+2}$.
	This gives that:
	\begin{align}
	\begin{aligned}
		\textrm{ for }N\in \qty{1,2}, \quad
		&\forall_{r\in [1,p)}\exists_{q>p'}
		&
		\eta_n&\in_b L^{q}(I;L^{r}(\Omega)),\\
		\textrm{ for }N\in \qty{3,4}, \quad
		&\forall_{r\in [1,\frac{Np}{Np-2p+2})}\exists_{q>p'}
		&
		\eta_n&\in_b L^{q}(I;L^{r}(\Omega)).
	\end{aligned}
	\end{align}
	In order to get boundedness of $\eta_n$ in $L^{p'}(I;W^{-1,p'}(\Omega))$ we need to assert $L^r(\Omega)\hookrightarrow W^{-1,p'}(\Omega)$, that is $r$ must satisfy one of equivalent conditions:
	\begin{equation}
	\begin{aligned}
		p&>\frac{Nr}{Nr+r-N}
		&
		&\iff
		&
		r&>\frac{Np}{Np+p-N}.
	\end{aligned}
	\end{equation}
	One can prove by simple calculations that for both cases $(N\leq 2, r<p)$ and $(N>2,r<\frac{Np}{Np-2p+2})$ there exists $r$ such that those estimates are satisfied. In the second case calculations would lead to the condition $3p>N+2$, which is satisfied as earlier (in \eqref{eq N leq 4}) we assumed $N\leq 4$ and we consider $p\geq \frac{3N+2}{N+2}$.
	This way we know that:
	\begin{equation}
		\exists_{q>p'}
		\quad
		\eta_n\in_b L^{q}(I;W^{-1,p'}(\Omega)).
	\end{equation}
	Now in order to use lemma \ref{lem simon, compactness} we need to find $X$ such that we have compact embeddings $X\hookrightarrow\hookrightarrow L^r(\Omega)$, $X\hookrightarrow\hookrightarrow W^{-1,p'}(\Omega)$.
	Upper bounds on $r$, respectively $p$ and $\frac{Np}{Np-2p+2}$, were given by interpolation of spaces $L^{\infty}(I;L^1(\Omega))$ and $L^1(I;L^{\NnadNminusDwa})$, whereas $W^{1,\NnadNminusJeden}\hookrightarrow\hookrightarrow L^{\NnadNminusDwa-\epsilon}(\Omega)$ for arbitrary small $\epsilon>0$. In particular:
	\begin{align}
		W^{1,\NnadNminusJeden} \hookrightarrow\hookrightarrow L^r(\Omega)\hookrightarrow W^{-1,p'}(\Omega)
	\end{align}
	and we have $\eta_n\in_b L^{1}(I;W^{1,\NnadNminusJeden}(\Omega))$ from \eqref{eta in L{1}(I;W{1,N/(N-1)}(Omega))}. 
	In order to get compactness in both cases \eqref{eta converges strongly} and \eqref{eta converges strongly when eta_0 in L^2} all that is left is to get estimates on time derivative, keep in mind that in weak sense we have:
	\begin{equation}
		\partial_t\eta_n=-\Div(\eta_n(v_n-\grad{\Phi})-\grad{\eta_n}).
		\label{eq partial_t eta_n}
	\end{equation} 
	For sufficiently large $k$ we can assert $L^r(\Omega)\hookrightarrow W^{-1,p'}(\Omega)\hookrightarrow W^{-k,p'}(\Omega)$ so it is sufficient to show 
	$\partial_t\eta_n\in_b L^1(I;W^{-k,p'}(\Omega))$.
	Denoting $\psi=\eta_n(v_n-\grad{\Phi})-\grad{\eta_n}$ by \eqref{eq partial_t eta_n} we may proceed as follows (keeping in mind boundary conditions \eqref{eq formulation of the problem - boundary conditions}):
	\begin{gather}
		\norm{\partial_t\eta_n}_{L^1(I;W^{-k,p'}(\Omega))}
		=
		\norm{\Div \psi}_{L^1(I;W^{-k,p'}(\Omega))}
		=
		\int_0^T\norm{\Div \psi }_{W^{-k,p'}(\Omega)}\dd{t}
		=\\=
		\int_0^T
		\sup_{\norm{\varphi}_{W^{k,p}(\Omega)}\leq 1}
		\abs{\int_{\Omega}\Div \psi \varphi\dd{x}}\dd{t}
		=
		\int_0^T
		\sup_{\norm{\varphi}_{W^{k,p}(\Omega)}\leq 1}
		\abs{\int_{\Omega}\psi \cdot\grad\varphi\dd{x}}\dd{t}
		\leq ...
	\end{gather}
	If $k$ is sufficiently large, then $\norm{\grad{\varphi}}_{L^{\infty}(\Omega)}\leq C(\Omega,k,p)\norm{\varphi}_{W^{k,p}(\Omega)}$ and consequently:
	\begin{gather}
		...\leq 
		\int_0^T
		\sup_{\norm{\varphi}_{W^{k,p}(\Omega)}\leq 1}
		\norm{\psi}_{L^1(\Omega)}\norm{\grad\varphi}_{L^{\infty}(\Omega)}\dd{t}
		\leq
		\int_0^T
		\sup_{\norm{\varphi}_{W^{k,p}(\Omega)}\leq 1}
		\norm{\psi}_{L^1(\Omega)}C\norm{\varphi}_{W^{k,p}(\Omega)}\dd{t}
		=\\=
		C\int_0^T\norm{\psi}_{L^1(\Omega)}
		=
		C\norm{\psi}_{L^1(I;L^1(\Omega))}.
	\end{gather}
	Therefore all we need to do is to show:
	\begin{equation}
		\eta_nv_n-\eta_n\grad{\Phi}-\grad{\eta_n} \in_b L^1(I;L^1(\Omega))
	\end{equation}
	and this is satisfied as ($\NnadNminusDwa$ as in \eqref{eq values of q_1 and q_2 for any N}):
	\begin{align}
		&
		\left.
		\begin{aligned}
			&\eqref{eta in L{1}(I;L{N/(N-2)}(Omega))}&& \hence&
			\eta_n&\in_b L^1(I;L^{\NnadNminusDwa}(\Omega))
			\\
			&\eqref{v_n in_b L^{infty}(I;L^2(Omega))}&& \hence&
			v_n&\in_b L^{\infty}(I;L^2(\Omega))
			\\
			&\eqref{eq N leq 4}&& \hence&
			N&\leq 4
		\end{aligned}
		\right\}
		&&\Rightarrow &
		\eta_nv_n &\in_b L^1(I;L^1(\Omega)),
		\\
		&
		\left.
		\begin{aligned}
			&\eqref{eta in L{1}(I;L{N/(N-2)}(Omega))}&& \hence&
			\eta_n&\in_b L^1(I;L^{\NnadNminusDwa}(\Omega))
			\\
			&\eqref{asm conditions on the potential}&& \hence&
			\grad\Phi&\in_b L^{\infty}(I;L^{\infty}(\Omega))
		\end{aligned}
		\right\}
		&&\Rightarrow &
		\eta_n\grad\Phi &\in_b L^1(I;L^1(\Omega)),
		\\
		&\left.
		\begin{aligned}
			&\eqref{eta in L{2}(I;W{1,1}(Omega))}&& \hence&
			\eta_n&\in_b L^2(I;W^{1,1}(\Omega))
		\end{aligned}
		\right.
		&&\Rightarrow&\grad\eta_n&\in_b L^1(I;L^{1}(\Omega)),
	\end{align}
	and in the case \eqref{eta converges strongly when eta_0 in L^2}:
	\begin{align}
		&
		\left.
		\begin{aligned}
			&\eqref{eq lem eta_n is bounded in L^infty(I;L^2) cap L^2(I;W^1,2)}&& \hence&
			\eta_n&\in_b L^{\infty}(I;L^{2}(\Omega))
			\\
			&\eqref{v_n in_b L^{infty}(I;L^2(Omega))}&& \hence&
			v_n&\in_b L^{\infty}(I;L^2(\Omega))
		\end{aligned}
		\right\}
		&&\Rightarrow &
		\eta_nv_n &\in_b L^1(I;L^1(\Omega)),
		\\
		&
		\left.
		\begin{aligned}
			&\eqref{eq lem eta_n is bounded in L^infty(I;L^2) cap L^2(I;W^1,2)}&& \hence&
			\eta_n&\in_b L^{\infty}(I;L^{2}(\Omega))
			\\
			&\eqref{asm conditions on the potential}&& \hence&
			\grad\Phi&\in_b L^{\infty}(I;L^{\infty}(\Omega))
		\end{aligned}
		\right\}
		&&\Rightarrow &
		\eta_n\grad\Phi &\in_b L^1(I;L^1(\Omega)),
		\\
		&\left.
		\begin{aligned}
			&\eqref{eq lem eta_n is bounded in L^infty(I;L^2) cap L^2(I;W^1,2)}&& \hence&
			\eta_n&\in_b L^2(I;W^{1,2}(\Omega))
		\end{aligned}
		\right.
		&&\Rightarrow&\grad\eta_n&\in_b L^1(I;L^{1}(\Omega)),
	\end{align}
	This finishes the prove of compactness.
	The fact that $\eta_n$ converges strongly in $L^{p'}(I;W^{-1,p'}(\Omega))$ and $v_n$ converges weakly in $L^p(I;W^{1,p}(\Omega))$ gives that $\eta_nv_n$ converges weakly in $L^1(I;L^1(\Omega))$ to $\eta v$ and $\Div(\eta_n v_n)$ converges in distributional sense to $\Div(\eta v)$. When it comes to other components in the Smoluchowski equation it is sufficient to use weak convergence of $\eta_n$ to get, that $\eta$ and $v$ satisfy the Smoluchowski equation 
	\eqref{eq formulation of the problem - equations - eta}
	in distributional sense.
\end{proof}
\begin{corollary}
	\label{cor eta in L{infty}(I;L{1})cap...}
	The limit $\eta$ of the sequence $\qty{\eta_n}$, in the sense of \eqref{eta converges strongly} or \eqref{eta converges strongly when eta_0 in L^2}, 
	satisfies 
	\eqref{thm eta in L^infty(I;L^1)cap...} 
	or 
	\eqref{thm eta in L^infty(I;L^2)cap...}
	respectively.
\end{corollary}
\begin{proof}
	From \eqref{eq lem eta_n is bounded in four spaces} we have uniform boundedness of $\eta_n$.
	In particular from uniqueness of limits this gives us, that up to a subsequence $\eta_n$ converges weakly in $L^1(I;L^{\NnadNminusDwa}(\Omega))$, $L^{2}\pqty{I;W^{1,1}(\Omega)}$, and $L^{1}\pqty{I;W^{1,\NnadNminusJeden}(\Omega)}$.
	This from weak lower-semi-continuity of the norms gives boundedness of $\eta$ in the mentioned spaces.
	Also $\eta$ satisfies the Smoluchowski equation, so from the conservation of mass we have $\eta\in L^{\infty}(I;L^1(\Omega))$. The conservation of mass can be proven as lemma \ref{lem conservation of mass for eta}.
	Similarly from \eqref{eq lem eta_n is bounded in L^infty(I;L^2) cap L^2(I;W^1,2)} we have uniform boundedness of $\eta_n$, which gives weak convergence in $L^2(I;W^{1,2}(\Omega))$ and weak-* convergence in $L^{\infty}(I;L^2(\Omega))$. 
	By the same arguments this gives estimates \eqref{thm eta in L^infty(I;L^2)cap...}.
\end{proof}
\subsection{Limit for the momentum equation}
\label{sec limit momentum equation}
In order to go to the limit with the momentum equation one might use reasoning analogous to the one used in \cite[Sec. 3]{frehse.ruzicka-NonhomogeneousGeneralizedNewtonian-2008}.
Here we are just going to recall the key reasoning and add few crucial calculations, which are different in our case.
First of all consider testing the momentum equation \eqref{eq formulation of the problem - equations - v} with functions $w(t,x)$ in the form $w=\psi(t)\omega(x)$, where $\psi\in C_c^1([0,T))$
and $\omega\in \bigcup_{m=1}^{\infty}H_m$. In particular there exists $m\in\mathbb{N}$ such that $\omega \in H_m$ and the equation:
\begin{gather}
	\int_I\int_{\Omega} \qty(
	-\rho_nv_n\cdot\partial_sw 
	+\mu(\rho_n)T(Dv_n):Dw 
	-\rho_nv_n\otimes v_n:D w
	)\dd{x}\dd{s}
	=\\=
	-\int_I\int_{\Omega} (\eta_n+\beta\rho_n)\grad{\Phi}\cdot w\dd{x}\dd{s}
	+\int_{\Omega}\rho_n(0)v_n(0)\cdot w(0)\dd{x}
\end{gather}
is satisfied by all approximated solutions $(\rho_n,v_n,\eta_n)$ for $n\geq m$.
In order to go to the limit with $n\to \infty$ in all terms, except for the one related to the stress tensor, it is sufficient to use: strong convergence of $\qty{\rho_{n,0}}$ given by the assumption \eqref{rho0 converges strongly}, strong convergence of $\qty{v_{n,0}}$ in $L^2(\Omega)$, where $v_{n,0}=P_n(v_0)$, given by the properties of the projection, and convergence and boundedness of $\qty{\rho_n}$, $\qty{v_n}$, and $\qty{\eta_n}$, namely: 
\eqref{eq lem rho is bounded in L^{infty}}, 
\eqref{rho converges weakly* in L{infty}(I;L{infty})}, 
\eqref{rho converges strongly in C(I;L{r})} for $\qty{\rho_n}$,  
\eqref{v_n in_b L^r(I;L^r(Omega))}, 
\eqref{v converges weakly in L{p}(I;W{1,p})}, 
\eqref{v converges weakly in L{r}(I;L{r})}, 
\eqref{v converges strongly in L{r}(I;L{r})} for $\qty{v_n}$, and \eqref{eta converges strongly} or \eqref{eta converges strongly when eta_0 in L^2} for $\qty{\eta_n}$.

In order to converge in the convective term we proceed as follows, 
from \eqref{eq lem rho is bounded in L^{infty}} 
and \eqref{v_n in_b L^r(I;L^r(Omega))} we can assert that
\begin{equation}
	\rho_nv_n\otimes v_n\rightharpoonup 
	\chi
	\textrm{ in }L^{p'}(I;L^{p'}(\Omega))
\end{equation}
for certain $\chi \in L^{p'}(I;L^{p'}(\Omega))$
and additionally from \eqref{v converges strongly in L{r}(I;L{r})} and \eqref{rho converges strongly in C(I;L{r})} we have 
\begin{equation}
	\rho_nv_n\otimes v_n\to \rho v\otimes v
	\textrm{ in }L^{p'}(I;L^{p'-\varepsilon}(\Omega))
\end{equation}
for some small $\varepsilon>0$, and from uniqueness of limits we know, that 
\begin{equation}
	\rho_nv_n\otimes v_n\rightharpoonup \rho v\otimes v
	\textrm{ in }L^{p'}(I;L^{p'}(\Omega)).
\end{equation}
From the continuity of $\mu$, by uniform estimates on $\rho_n$ and $v_n$, that is \eqref{eq lem rho is bounded in L^{infty}} and \eqref{v_n in_b L^{p}(I;W^{1,p}(Omega))}, and thanks to \eqref{eq stress tensor estimates on product} we get:
\begin{equation}
	\mu(\rho_n)T(Dv_n) \in_{b}L^{p'}(I;L^{p'}(\Omega))
	\quad
	\hence
	\quad
	\mu(\rho_n)T(Dv_n)\rightharpoonup \tau
	\textrm{ in }L^{p'}(I;L^{p'}(\Omega))
	\label{mu(rho_n)T(Dv_n) converges weakly}
\end{equation}
for some $\tau \in L^{p'}(I;L^{p'}(\Omega))$.
Therefore we have:
\begin{gather}
	\int_I\int_{\Omega} \qty(
	-\rho v\cdot\partial_sw 
	+\tau: Dw 
	-\rho v\otimes v:D w)\dd{x}\dd{s}
	=
	-\int_I\int_{\Omega} (\eta+\beta\rho)\grad{\Phi}\cdot w\dd{x}\dd{s}
	+\int_{\Omega}\rho(0)v(0)\cdot w(0)\dd{x}
\end{gather}
and all that remains is to show:
\begin{equation}
	\tau = \mu(\rho)T(Dv) \textrm{ a.e. in }I\times \Omega.
\end{equation}
The idea of the proof is as follows (see also \cite[Sec. 3]{frehse.ruzicka-NonhomogeneousGeneralizedNewtonian-2008}):
\begin{enumerate}
	\item Define the space $X$ and its subspaces $X_n$ as:
	\begin{align}
		X&=
		\qty{w\in L^p(I;V_p)\cap L^{\infty}(I;H):\partial_tw\in L^q(I;L^q(\Omega))},
	\\
		X_n&=X\cap C(\bar{I},H_n).
	\end{align}
	Convergence in $X$ means convergence in $L^p(I;W_0^{1,p}(\Omega))$ and $L^{\infty}(I;L^2(\Omega))$ and convergence of time derivative in $L^q(I;L^q(\Omega))$.
	The number $q$ needs to be taken in such a way, that for any sequence $\qty{w_n}$ converging strongly in $X$ to certain $w$ we would have convergence $\int_{I}\int_{\Omega}\rho_nv_n\cdot\partial_tw_n \dd{x}\dd{t} \to \int_{I}\int_{\Omega}\rho v\cdot\partial_t w \dd{x}\dd{t}$.
	Therefore any $q>\qty(\frac{p(N+2)}{N})'$ is sufficient as $\qty{v_n}$ converges strongly in $L^r(I;L^r(\Omega))$ for $r<\frac{p(N+2)}{N}$.
	\item Reformulate the problem of finding approximated solution into a problem of minimising the functional $I_n$ in the space $X_n$, where:
	\begin{gather}
	\begin{gathered}
		I_n(\sigma,t;w)
		\coloneqq
		\int_{\sigma}^t\int_{\Omega}
		\pqty\Big{
			\mu(\rho_n)\phi(\abs{Dw})
			-
			\rho_nv_n\cdot \partial_sw
			-
			\rho_nv_n\otimes v_n:Dw
			+
			(\eta_n+\beta\rho_n)\grad\Phi \cdot w
		}\dd{x}\dd{s}
		+\\+
		\int_{\Omega}\rho_n(t)v_n(t)\cdot w(t)\dd{x}
		-
		\int_{\Omega}\rho_n(\sigma)v_n(\sigma)\cdot w(\sigma)\dd{x}.
	\end{gathered}
	\label{eq definition of I as functional}
	\end{gather}
	The momentum equation is a Lagrange equation of this functional.
	In particular:
	\begin{equation}
		\forall_{w\in X_n}\quad 
		I_n(\sigma,t;v_n)\leq I_n(\sigma,t;w).
	\end{equation}
	\item Use the Steklov averages: 
	\begin{align}
		\omega_h^+*u&=\fint_t^{t+h}u(s,x)\dd{s}
		&
		\omega_h^+&=\frac{1}{h}1_{(-h,0)}(s),
		&
		{\dv{}{t}}(\omega_h^+*u)(t)&=\frac{u(t+h)-u(t)}{h}\eqqcolon \Delta_h^+u(t),
	\\
		\omega_h^-*u&=\fint_{t-h}^{t}u(s,x)\dd{s}
		&
		\omega_h^-&=\frac{1}{h}1_{(0,h)}(s),
		&
		{\dv{}{t}}(\omega_h^-*u)(t)&=\frac{u(t)-u(t-h)}{h}\eqqcolon \Delta_h^-u(t),
	\end{align}
	to approximate $v$ with a differentiable in time function $w_h=\omega_h^+*\omega_h^-*v \in X$.
	\item Approximate function $w_h\in X$ with functions $w_{h,n}\in X_n$, that is take a series $w_{h,n}$ such that $w_{h,n}\to w_h$ in $X$.
	\item Consider the inequality:
	\begin{equation}
		\fint_{\sigma_0}^{\sigma_0+h_0}
		\fint_{t_0}^{t_0+h_0}
		I_n(\sigma,t,v_n)\dd{t}\dd{\sigma}
		\leq
		\fint_{\sigma_0}^{\sigma_0+h_0}
		\fint_{t_0}^{t_0+h_0}
		I_n(\sigma,t,w_{h,n})\dd{t}\dd{\sigma}
	\end{equation}
	with arbitrary $(\sigma_0,t_0,h_0)$, which satisfy $0<\sigma_0<\sigma_0+h_0<t_0<t_0+h_0<T$. Take the limit with $n\to \infty$ to get (the term \eqref{eq inequalities between functional middle} is the limit of the LHS of the above, the term \eqref{eq inequalities between functional right} is the limit of the RHS):
	\begin{gather}
	\label{eq inequalities between functional left}
	\begin{gathered}
		\fint_{\sigma_0}^{\sigma_0+h_0}\fint_{t_0}^{t_0+h_0}
		\int_{\sigma}^t \int_{\Omega}
		\qty(
			\mu(\rho)\phi(\abs{Dv})
			+
			(\rho+\eta )\grad{\Phi}\cdot v
		)\dd{x}\dd{s}\dd{t}\dd{\sigma}
	+\\+
		\frac{1}{2}
		\fint_{t_0}^{t_0+h_0}
		\int_{\Omega}\rho(t)\abs{v(t)}^2\dd{x}\dd{t}
		- 
		\frac{1}{2}
		\fint_{\sigma_0}^{\sigma_0+h_0}
		\int_{\Omega}\rho(\sigma)\abs{v(\sigma)}^2\dd{x}\dd{\sigma}
		\leq 
	\end{gathered}
	\\ 
	\label{eq inequalities between functional middle}
	\begin{gathered}\leq 
		\lim_{n\to \infty}
		\fint_{\sigma_0}^{\sigma_0+h_0}\fint_{t_0}^{t_0+h_0}
		\int_{\sigma}^t \int_{\Omega}
		\mu(\rho_n)\phi(\abs{Dv_n})\dd{x}\dd{s}\dd{t}\dd{\sigma}
		+
		\fint_{\sigma_0}^{\sigma_0+h_0}\fint_{t_0}^{t_0+h_0}
		\int_{\sigma}^t \int_{\Omega}
		(\rho +\eta )\grad{\Phi}\cdot v\dd{x}\dd{s}\dd{t}\dd{\sigma}
	+\\+
		\frac{1}{2}
		\fint_{t_0}^{t_0+h_0}
		\int_{\Omega}\rho(t)\abs{v(t)}^2\dd{x}\dd{t}
		- 
		\frac{1}{2}
		\fint_{\sigma_0}^{\sigma_0+h_0}
		\int_{\Omega}\rho(\sigma)\abs{v(\sigma)}^2\dd{x}\dd{\sigma}
		\leq 
	\end{gathered}
\\  
	\label{eq inequalities between functional right}
	\begin{gathered}
	\leq
		\fint_{\sigma_0}^{\sigma_0+h_0}\fint_{t_0}^{t_0+h_0}
		\int_{\sigma}^t \int_{\Omega}
		\qty(\mu(\rho)\phi(\abs{Dw_h})
		-
		\rho v \cdot\partial_s w_h
		-
		\rho v \otimes v: Dw_h
		+
		(\rho+\eta) \grad{\Phi}\cdot w_h
		)\dd{x}\dd{s}\dd{t}\dd{\sigma}
		+
	\\
		+
		\fint_{t_0}^{t_0+h_0}
		\int_{\Omega}\rho(t)v(t)\cdot w_h(t)\dd{x}\dd{t}
		- 
		\fint_{\sigma_0}^{\sigma_0+h_0}
		\int_{\Omega}\rho(\sigma)v(\sigma)\cdot w_h(\sigma)\dd{x}\dd{\sigma}.
	\end{gathered}
	\end{gather}
	This is discussed in lemma \ref{lem convergence with h and n}.
	\item Converge with $h\to 0$ (while keeping $\sigma_0,t_0,h_0$ constant) to get the right hand side \eqref{eq inequalities between functional right} of the inequalities converge to the left hand side \eqref{eq inequalities between functional left} and in particular to get:
	\begin{equation}
		\lim_{n\to \infty}
		\fint_{\sigma_0}^{\sigma_0+h_0}\fint_{t_0}^{t_0+h_0}
		\int_{\sigma}^t \int_{\Omega}
		\mu(\rho_n)\phi(\abs{Dv_n})\dd{x}\dd{s}
		=
		\fint_{\sigma_0}^{\sigma_0+h_0}\fint_{t_0}^{t_0+h_0}
		\int_{\sigma}^t \int_{\Omega}
		\mu(\rho)\phi(\abs{Dv}).
	\end{equation}
	This is a corollary \ref{cor convergence under the integral of phi(Du)} to lemma \ref{lem convergence with h and n}.
	\item Use the above result to show convergence $Dv_n(t,x)\to Dv(t,x)$ for a.e. $(t,x)\in I\times \Omega$. 
	This is a corollary \ref{cor convergence of Dv_n a.e.}.
	\item Show the weak convergence of the viscous term (this is a 
	corollary \ref{cor weak convergence of S}):
	\begin{equation}
		\mu(\rho_n)T(v_n)\rightharpoonup \mu(\rho)T(v)\textrm{ in }L^{p'}(I;L^{p'}(\Omega)).
	\end{equation}
\end{enumerate}
\begin{lemma}
	\label{lem convergence with h and n}
	Let us take the following notation:
	\begin{gather}
		I(\sigma,t;w)\coloneqq
			\int_{\sigma}^t\int_{\Omega}
			\pqty\Big{
				\mu(\rho)\phi(\abs{Dw})
				-
				\rho v\cdot \partial_sw
				-
				\rho v\otimes v:Dw
				+
				(\eta+\beta\rho)\grad\Phi \cdot w
			}\dd{x}\dd{s}
			+\\+
			\int_{\Omega}\rho(t)v(t)\cdot w(t)\dd{x}
			-
			\int_{\Omega}\rho(\sigma)v(\sigma)\cdot w(\sigma)\dd{x}.
	\\
		\begin{aligned}
			J(\sigma_0,t_0,h_0,w)&\coloneqq \fint_{\sigma_0}^{\sigma_0+h_0}\fint_{t_0}^{t_0+h_0}
			I(\sigma,t,w) \dd{t}\dd{\sigma},
			&
			J_n(\sigma_0,t_0,h_0,w)&\coloneqq \fint_{\sigma_0}^{\sigma_0+h_0}\fint_{t_0}^{t_0+h_0}
			I_n(\sigma,t,w) \dd{t}\dd{\sigma},\quad 
			(I_n(\sigma,t,w)\textrm{ as in }\eqref{eq definition of I as functional}),
		\end{aligned}
		\\
		\tilde{J}(\sigma_0,t_0,h_0,v)
		\coloneqq 
		\begin{multlined}[t]
			\fint_{\sigma_0}^{\sigma_0+h_0}\fint_{t_0}^{t_0+h_0}
			\int_{\sigma}^t \int_{\Omega}
			\qty(
			\mu(\rho)\phi(\abs{Dv})
			+
			(\rho+\eta )\grad{\Phi}\cdot v
			)\dd{x}\dd{s}\dd{t}\dd{\sigma}
			+\\+
			\frac{1}{2}
			\fint_{t_0}^{t_0+h_0}
			\int_{\Omega}\rho(t)\abs{v(t)}^2\dd{x}\dd{t}
			- 
			\frac{1}{2}
			\fint_{\sigma_0}^{\sigma_0+h_0}
			\int_{\Omega}\rho(\sigma)\abs{v(\sigma)}^2\dd{x}\dd{\sigma}.
		\end{multlined}
		\label{lem convergence with n and h, equality 1}
	\end{gather}
	Then for all $0<\sigma_0<\sigma_0+h_0<t_0<t_0+h_0<T$ the following holds:
	\begin{gather}
		\tilde{J}(\sigma_0,t_0,h_0,v) \leq \lim_{n\to \infty} J_n(\sigma_0,t_0,h_0,v_n),
		\label{lem convergence with n and h, inequality 1}
	\\
		\lim_{n\to \infty} J_n(\sigma_0,t_0,h_0,v_n)
		\leq
		\lim_{h\to 0}
		\lim_{n\to \infty} J_n(\sigma_0,t_0,h_0,w_{h,n}),
		\label{lem convergence with n and h, inequality 2}
	\\
	\begin{gathered}
		\lim_{n\to \infty} 
		J_n(\sigma_0,t_0,h_0,v_n)
		=\\=
		\lim_{n\to \infty}
		\fint_{\sigma_0}^{\sigma_0+h_0}\fint_{t_0}^{t_0+h_0}
		\int_{\sigma}^t \int_{\Omega}
		\mu(\rho_n)\phi(\abs{Dv_n})\dd{x}\dd{s}\dd{t}\dd{\sigma}
		+
		\fint_{\sigma_0}^{\sigma_0+h_0}\fint_{t_0}^{t_0+h_0}
		\int_{\sigma}^t \int_{\Omega}
		(\rho +\eta )\grad{\Phi}\cdot v\dd{x}\dd{s}\dd{t}\dd{\sigma}
		+\\+
		\frac{1}{2}
		\fint_{t_0}^{t_0+h_0}
		\int_{\Omega}\rho(t)\abs{v(t)}^2\dd{x}\dd{t}
		- 
		\frac{1}{2}
		\fint_{\sigma_0}^{\sigma_0+h_0}
		\int_{\Omega}\rho(\sigma)\abs{v(\sigma)}^2\dd{x}\dd{\sigma},
	\end{gathered}
	\label{lem convergence with n and h, limit 1}
	\\
		\lim_{n\to \infty} J_n(\sigma_0,t_0,h_0,w_{h,n}) =  J(\sigma_0,t_0,h_0,w_{h}),
		\label{lem convergence with n and h, limit 2}
	\\
		\lim_{h\to 0} J(\sigma_0,t_0,h_0,w_{h})
		=
		\tilde{J}(\sigma_0,t_0,h_0,v).
	\label{lem convergence with n and h, limit 3}
	\end{gather}
\end{lemma}
\begin{proof}
	Limits in all terms apart from those related to $\qty{\eta_n}$ can be achieved exactly the same way as it was done in \cite[Sec. 3]{frehse.ruzicka-NonhomogeneousGeneralizedNewtonian-2008}. Therefore we will roughly recall the idea from there and supplement it with details related to $\qty{\eta_n}$.
	First of all equation \eqref{lem convergence with n and h, inequality 2} is a consequence of the inequalities:
	\begin{align}
		I_n(\sigma,t,v_n)& \leq I_n(\sigma,t,w_{h,n}),
		\\
		J_n(\sigma_0,t_0,h_0,v_n) &\leq J_n(\sigma_0,t_0,h_0,w_{h,n}).
	\end{align}
	When it comes to the limits \eqref{lem convergence with n and h, limit 1}, \eqref{lem convergence with n and h, limit 2} and \eqref{lem convergence with n and h, limit 3} the key idea is to use the generalised Lebesgue dominated convergence with respect to the region $[\sigma_0,\sigma_0+h_0]\times [t_0,t_0+h_0]$:
	\begin{enumerate}[(1)]
		\item The generalised Lebesgue dominated convergence is sufficient to converge to the limit in \eqref{lem convergence with n and h, limit 2}.
		\item In case of the limit \eqref{lem convergence with n and h, limit 1} one additionally needs to use the continuity and momentum equations to get rid of the terms related to time derivative, by getting:
		\begin{gather}
			\int_{\sigma}^t\int_{\Omega}
			\rho_n\partial_sv_nv_n \dd{x}\dd{s}
			+
			\int_{\sigma}^t\int_{\Omega}
			\rho_nv_n\otimes v_n:Dv_n \dd{x}\dd{s}
			=
			\frac{1}{2}
			\qty(
			\int_{\Omega}
			\rho_n(t) v_n^2(t) \dd{x}
			-
			\int_{\Omega}
			\rho_n(\sigma) v_n^2(\sigma)\dd{x}
			)
		\end{gather}
		One also needs to use lower semicontinuity of $\phi$, to get:
		\begin{equation}
			\fint_{\sigma_0}^{\sigma_0+h_0}\fint_{t_0}^{t_0+h_0}
			\int_{\sigma}^t \int_{\Omega}
			\mu(\rho)\phi(\abs{Dv})\dd{x}\dd{s}\dd{t}\dd{\sigma}
			\leq
			\liminf_{n\to \infty}
			\fint_{\sigma_0}^{\sigma_0+h_0}\fint_{t_0}^{t_0+h_0}
			\int_{\sigma}^t \int_{\Omega}
			\mu(\rho_n)\phi(\abs{Dv_n})\dd{x}\dd{s}\dd{t}\dd{\sigma}.
		\end{equation}
		Up to a subsequence we can use $\lim$ instead of $\liminf$ and get \eqref{lem convergence with n and h, inequality 1}.
		\item For the limit in \eqref{lem convergence with n and h, limit 3} one needs to use properties of Steklov averages. We know $v\in L^{\infty}(I;L^2(\Omega))\cap L^p(I;V_p)$ so:
		\begin{align}
			w_h&\in_b L^{\infty}(I;L^2(\Omega)),\\
			w_h&\to v\textrm{ (strongly!) in }L^p(I;W_0^{1,p}),
		\end{align}
		thus also:
		\begin{equation}
			\forall_{r\in \qty[1,\frac{p(N+2)}{N}]}
			\quad
			w_h\to v\textrm{ in }L^r(I;L^r(\Omega)).
		\end{equation}
		In the limit \eqref{lem convergence with n and h, limit 3} the most difficult term is the one related to time derivative. We will pay more attention to this term after discussing limits related to $\qty{\eta_n}$.
	\end{enumerate}
	When it comes to $\eta_n$ one needs to show:
	\begin{align}
		\int_{\sigma}^t\int_{\Omega} \eta_n\grad\Phi\cdot v_n \dd{x}\dd{s}
		&\xrightarrow{n\to \infty}
		\int_{\sigma}^t\int_{\Omega} \eta\grad\Phi\cdot v \dd{x}\dd{s},
		&
		\int_{\sigma}^t\int_{\Omega} \eta_n\grad\Phi\cdot w_{h,n} \dd{x}\dd{s}
		&\xrightarrow{n\to \infty}
		\int_{\sigma}^t\int_{\Omega} \eta\grad\Phi\cdot w_{h} \dd{x}\dd{s},
		\\
		&&
		\int_{\sigma}^t\int_{\Omega} \eta\grad\Phi\cdot w_{h} \dd{x}\dd{s}
		&\xrightarrow{h\to 0}
		\int_{\sigma}^t\int_{\Omega} \eta\grad\Phi\cdot v \dd{x}\dd{s}.
	\end{align}
	To show this one needs to use strong convergence of $\eta_n$ in $L^{p'}(I;L^{r_\eta}(\Omega))$ from 
	\eqref{eta converges strongly} or \eqref{eta converges strongly when eta_0 in L^2}, weak convergence of $v_n$ in $L^p(I;L^{r_{v}}(\Omega))$ from \eqref{v converges weakly in L{r}(I;L{r})}, strong of $v_n$ in $L^p(I;L^{r_{v}-\varepsilon}(\Omega))$ from \eqref{v converges strongly in L{r}(I;L{r})}, and strong convergence of $w_h$ in $L^p(I;L^{r_{v}}(\Omega))$ given by the properties of Steklov averages.
	Here we use $r_v$ and $r_{\eta}$ to distinguish $r$ from \eqref{v converges weakly in L{r}(I;L{r})} and $r$ from \eqref{eta converges strongly} and \eqref{eta converges strongly when eta_0 in L^2}.
	One needs that $\frac{1}{r_{\eta}}+\frac{1}{r_v}\leq 1$.
	When it comes to showing convergence of the average integrals over $[\sigma_0,\sigma_0+h_0]\times[t_0,t_0+h_0]$ one can notice boundedness of inner integrals (those over $[s,t]\times \Omega$) and use the Lebesgue dominated convergence theorem.
	
	Now let us discuss the convergence in the time derivative term in \eqref{lem convergence with n and h, limit 3}:
	\begin{equation}
		M_h(\sigma_0,t_0,h_0)=-
		\fint_{\sigma_0}^{\sigma_0+h_0}
		\fint_{t_0}^{t_0+h_0}
		\int_{\sigma}^t\int_{\Omega}\rho v\partial_sw_h\dd{x}\dd{s}\dd{t}\dd{\sigma},
	\end{equation}
	as we wish to show it in a slightly different version than the one from \cite[Sec. 3]{frehse.ruzicka-NonhomogeneousGeneralizedNewtonian-2008}.
	The idea is to apply a few times discrete analogue to integration by parts:
	\begin{gather}
		\int_{\sigma}^t\int_{\Omega}\rho v\cdot \partial_sw_h\dd{x}\dd{s}
		=
		\int_{\sigma}^t\int_{\Omega}\rho(s) v(s)\cdot 
		\partial_s(\omega_h^+*\omega_h^-*v)(s)
		\dd{x}\dd{s}
		=
		\int_{\sigma}^t\int_{\Omega}\rho(s) v(s)\cdot 
		\Delta_h^+(\omega_h^-*v)(s)
		\dd{x}\dd{s}
		=\\=
		\int_{\Omega}\int_{\sigma+h}^{t}
		\qty(
		\rho(s-h) v(s-h) 
		-
		\rho(s) v(s) 
		)
		\cdot 
		\frac{1}{h}
		(\omega_h^-*v)(s)
		+\\	+
		\int_{\Omega}\int_{t}^{t+h}
		\rho(s-h)v(s-h)\cdot 
		(\omega_h^-*v)(s)
		\frac{1}{h}
		-
		\int_{\Omega}\int_{\sigma}^{\sigma+h}
		\rho(s) v(s)\cdot 
		(\omega_h^-*v)(s)
		\frac{1}{h}
		=\\=
		\int_{\Omega}\int_{\sigma+h}^{t}
		\rho(s-h)
		[-\Delta_h^-v(s)]\cdot 
		(\omega_h^-*v)(s)
		+
		\int_{\Omega}\int_{\sigma}^{t-h}
		\rho(s)
		\Delta_h^+\qty(v\cdot (\omega_h^-*v))(s)
		+\\+
		\int_{\Omega}\int_{t}^{t+h}
		\rho(s-h)
		v(s-h)\cdot 
		\Delta_h^-(\omega_h^-*v)(s).
	\end{gather}
	Now we consider limits of all of the above integrals separately.
	\begin{gather}
		\int_{\Omega}\int_{\sigma+h}^{t}
		\rho(s-h)
		[-\Delta_h^-v(s)]\cdot 
		(\omega_h^-*v)(s)
		=\\=
		-
		\int_{\Omega}\int_{\sigma+h}^{t}
		\rho(s-h)
		\partial_s
		(\omega_h^-*v)(s)\cdot 
		(\omega_h^-*v)(s)
		=
		-
		\int_{\Omega}\int_{\sigma+h}^{t}
		\rho(s-h)
		\frac{1}{2}
		\partial_s
		[(\omega_h^-*v)(s)]^2
		=
	\end{gather}
	integrating by parts w.r.t. $s$, using the continuity equation, and integrating by parts w.r.t. spacial variables one gets:
	\begin{gather}
		=
		\frac{1}{2}
		\int_{\Omega}\int_{\sigma}^{t-h}
		\rho(s)v(s)\cdot 
		\grad[(\omega_h^+*v)(s)]^2
		-
		\frac{1}{2}
		\int_{\Omega}
		\rho(t-h)
		[(\omega_h^-*v)(t)]^2
		+
		\frac{1}{2}
		\int_{\Omega}
		\rho(\sigma)
		[(\omega_h^+*v)(\sigma)]^2
		\to
		\\
		\xrightarrow{h\to 0}
		\frac{1}{2}
		\int_{\Omega}\int_{\sigma}^{t}
		\rho(s)v(s)\cdot 
		\grad\abs{v(s)}^2
		-
		\frac{1}{2}
		\int_{\Omega}
		\rho(t)
		\abs{v(t)}^2
		+
		\frac{1}{2}
		\int_{\Omega}
		\rho(\sigma)
		\abs{v(\sigma)}^2.
	\end{gather}
	By similar calculations:
	\begin{gather}
		\int_{\Omega}\int_{\sigma}^{t-h}
		\rho(s)
		\Delta_h^+\qty(v\cdot (\omega_h^-*v))(s)
		=
		\int_{\Omega}\int_{\sigma}^{t-h}
		\rho(s)
		\partial_s
		\qty(
		\omega_h^+*
		\qty(v\cdot (\omega_h^-*v))
		)(s)
		=\\=
		-
		\int_{\Omega}\int_{\sigma}^{t-h}
		\rho(s)v(s)\cdot 
		\grad
		\qty(
		\omega_h^+*
		\qty(v\cdot (\omega_h^-*v))
		)(s)
		+\\+
		\int_{\Omega}
		\rho(t-h)
		\qty(
		\omega_h^-*
		\qty(v\cdot (\omega_h^-*v))
		)(t)
		-
		\int_{\Omega}
		\rho(\sigma)
		\qty(
		\omega_h^+*
		\qty(v\cdot (\omega_h^-*v))
		)(\sigma)
		\to
		\\
		\xrightarrow{h\to 0}
		-
		\int_{\Omega}\int_{\sigma}^{t}
		\rho(s)v(s)\cdot 
		\grad\abs{v(s)}^2
		+
		\int_{\Omega}
		\rho(t)
		\abs{v(t)}^2
		-
		\int_{\Omega}
		\rho(\sigma)
		\abs{v(\sigma)}^2.
	\end{gather}
	On the other hand we need to show, that the last term converges to zero:
	\begin{gather}
		\abs{
			\fint_{t_0}^{t_0+h_0}
			\fint_{\sigma_0}^{\sigma_0+h_0}
			\int_{\Omega}\int_{t}^{t+h}
			\rho(s-h)
			v(s-h)\cdot 
			\Delta_h^-(\omega_h^-*v)(s)\dd{s}\dd{x}\dd{\sigma}\dd{t}
		}
		=\\=
		\abs{
			\frac{1}{h_0}
			\frac{1}{h^2}
			\int_{t_0}^{t_0+h_0}
			\int_{t}^{t+h}
			\int_{s-h}^s
			\int_{\Omega}
			\rho(s-h)
			v(s-h)\cdot 
			\pqty{v(\tau)-v(\tau-h)}
			\dd{x}
			\dd{\tau}
			\dd{s}\dd{t}
		}
		\leq \\ \leq
		\norm{\rho}_{L^{\infty}(I;L^{\infty}(\Omega))}
		\norm{v}_{L^{\infty}(I;L^{2}(\Omega))}
		\frac{1}{h_0}
		\frac{1}{h^2}
		\int_{t_0}^{t_0+h_0}
		\int_{t}^{t+h}
		\int_{s-h}^s
		\norm{v(\tau)-v(\tau-h)}_{L^2(\Omega)}
		\dd{\tau}
		\dd{s}\dd{t}
		\leq \\ \leq
		\norm{\rho}_{L^{\infty}(I;L^{\infty}(\Omega))}
		\norm{v}_{L^{\infty}(I;L^{2}(\Omega))}
		\frac{1}{h_0}
		\int_{t_0-h}^{t_0+h_0+h}
		\norm{v(\tau)-v(\tau-h)}_{L^2(\Omega)}
		\dd{\tau}
		\leq \\ 
		\begin{gathered}
			\leq
			\norm{\rho}_{L^{\infty}(I;L^{\infty}(\Omega))}
			\norm{v}_{L^{\infty}(I;L^{2}(\Omega))}
			\frac{1}{h_0}
			\cdot \\ \cdot
			\smashoperator[lr]{\int_{t_0-h}^{t_0+h_0+h}}
			\qty(
			\norm{v(\tau)-v_n(\tau-h)}_{L^2(\Omega)}
			+
			\norm{v_n(\tau-h)-v_n(\tau)}_{L^2(\Omega)}
			+
			\norm{v_n(\tau)-v(\tau-h)}_{L^2(\Omega)}
			)
			\dd{\tau}
			\leq
		\end{gathered}
		\\ \leq
		\norm{\rho}_{L^{\infty}(I;L^{\infty}(\Omega))}
		\norm{v}_{L^{\infty}(I;L^{2}(\Omega))}
		\frac{1}{h_0}
		\qty(
		2\norm{v-v_n}_{L^{1}(I;L^2(\Omega))}
		+
		\norm{v_n(\tau+h)-v_n(\tau)}_{L^{1}(0,T-h;L^2(\Omega))}
		).
	\end{gather}
	We know that $v_n\xrightarrow{L^r(I;L^r(\Omega))}v$ for $2<r<\frac{N+2}{N}p$, so $\norm{v_n-v}_{L^1(I;L^2(\Omega))}\xrightarrow{h\to 0} 0$. Also in Section \ref{sec existance of a fixed point - compactness} we get that $\norm{v_n(\tau+h)-v_n(\tau)}_{L^2(0,T-h;L^2(\Omega))}$ are of order $\order{h^{\frac{1}{2p'}}}$ so $\norm{v_n(\tau+h)-v_n(\tau)}_{L^1(0,T-h;L^2(\Omega))}\xrightarrow{h\to 0}0$.
	This all together gives:
	\begin{gather}
		\lim_{h\to 0}
		M_h(\sigma_0,t_0,h_0)
		=
		\frac{1}{2}
		\fint_{t_0}^{t_0+h_0} 
		\smashoperator[r]{\fint_{\sigma_0}^{\sigma_0+h_0}}
		\int_{\sigma}^{t}\int_{\Omega}
		\rho(s)v(s)
		\grad\abs{v(s)}^2
		\dd{x}\dd{s}\dd{t}\dd{\sigma}
		+\\-
		\frac{1}{2}
		\smashoperator[lr]{\fint_{t_0}^{t_0+h_0}}
		\int_{\Omega}
		\rho(t)
		\abs{v(t)}^2\dd{x}\dd{t}
		+
		\frac{1}{2}
		\smashoperator[lr]{\fint_{\sigma_0}^{\sigma_0+h_0}}
		\int_{\Omega}
		\rho(\sigma)
		\abs{v(\sigma)}^2\dd{x}\dd{\sigma}.
	\end{gather}
\end{proof}
\begin{corollary}
	\label{cor convergence under the integral of phi(Du)}
	Taking into account limits from lemma \ref{lem convergence with h and n} we have:
	\begin{equation}
		\tilde{J}(\sigma_0,t_0,h_0,v)\leq \lim_{n\to\infty} \tilde{J}(\sigma_0,t_0,h_0,v_{n})\leq \tilde{J}(\sigma_0,t_0,h_0,v)
	\end{equation}
	and thus:
	\begin{equation}
		\lim_{n\to \infty}
		\fint_{\sigma_0}^{\sigma_0+h_0}\fint_{t_0}^{t_0+h_0}
		\int_{\sigma}^t \int_{\Omega}
		\mu(\rho_n)\phi(\abs{Dv_n})\dd{x}\dd{s}\dd{t}\dd{\sigma}
		=
		\fint_{\sigma_0}^{\sigma_0+h_0}\fint_{t_0}^{t_0+h_0}
		\int_{\sigma}^t \int_{\Omega}
		\mu(\rho)\phi(\abs{Dv})\dd{x}\dd{s}\dd{t}\dd{\sigma}.
		\label{eq cor convergence under the integral of phi(Du)}
	\end{equation}
\end{corollary}
\begin{lemma}
	\label{lem convergence of Dv_n in Orlicz space}
	If $(\rho_n,v_n,\eta_n)$ are approximated solutions (that is they satisfy \eqref{eq approximation of continuity equation for rho}, \eqref{eq approximation of continuity equation for eta}, 
	\eqref{eq approximation of momentum equation}), then:
	\begin{equation}
		\chi_{(\sigma,t)}Dv_n
		\to
		\chi_{(\sigma,t)}Dv_n
		\textrm{ in }
		L^{\phi}\pqty{(\sigma_0,\sigma_0+h_0) \times (t_0,t_0+h_0) \times I \times \Omega},
	\end{equation}
	where $L^{\phi}$ is an Orlicz space corresponding to $N$-function $\phi$.
\end{lemma}
\begin{proof}
	This lemma states (almost) the same as \cite[Prop. 4]{frehse.ruzicka-NonhomogeneousGeneralizedNewtonian-2008} and can be proven in exactly the same way (the proof involves the proof of \cite[Cor. 1]{frehse.ruzicka-NonhomogeneousGeneralizedNewtonian-2008}).
	The proof requires convergence 
	\eqref{eq cor convergence under the integral of phi(Du)}. It also requires almost uniform convergence $\mu(\rho_n)$ to $\mu(\rho)$ (the Egerov theorem) and the fact, that $\mu(\rho_n),\mu(\rho)$ are bounded from below and from above (therefore they give measures equivalent to the Lebesgue measure).
\end{proof}
\begin{corollary}
	\label{cor convergence of Dv_n a.e.}
	There exists a subsequence of $Dv_n$, which we do not relabel, such that:
	\begin{equation}
		Dv_n\to Dv\textrm{ a.e. in }I\times \Omega.
	\end{equation}
\end{corollary}
\begin{proof}
	The proof is exactly as the proof of \cite[Cor. 2]{frehse.ruzicka-NonhomogeneousGeneralizedNewtonian-2008}.
\end{proof}
\begin{corollary}
	\label{cor weak convergence of S}
	The weak limit of $\mu(\rho_n)T(v_n)$ in $L^{p'}(I;L^{p'}(\Omega))$ is equal to $\mu(\rho)T(v)$.
\end{corollary}
\begin{proof}
	From \eqref{mu(rho_n)T(Dv_n) converges weakly} we know that $\mu(\rho_n)T(v_n)$ converges weakly to certain $\tau$. 
	To characterise this limit one can use continuity of $\mu$ and $T$, convergence a.e. in $I\times \Omega$ of $Dv_n$ from corollary \ref{cor convergence of Dv_n a.e.}, strong convergence in $C(I;L^r(\Omega))$ of $\rho_n$ from \eqref{rho converges strongly in C(I;L{r})} and boundedness of $\rho_n$ from \eqref{eq lem rho is bounded in L^{infty}}. One needs to use the Vitali convergence theorem (see more details in \cite[Cor. 2.10]{malek.necas.rokyta.ruzicka-WeakMeasurevaluedSolutions-1996} for homogeneous and in 	\cite{guillen-gonzalez-DensityDependentIncompressibleFluids-2004} for non-homogeneous fluids).
	This way one gets:
	\begin{equation}
		\mu(\rho_n)T(v_n)
		\xrightharpoonup{L^{p'}(I;L^{p'}(\Omega))}
		\tau =\mu(\rho)T(v).
	\end{equation}
\end{proof}
\subsection*{Summary}
Sections 
\ref{sec limit continuity equation}, 
\ref{sec limit smoluchowski equation}, and
\ref{sec limit momentum equation}
gives us that functions $\rho,v,\eta$ (which are limits to $\rho_n,v_n,\eta_n$) are a solution to the problem \eqref{eq formulation of the problem - equations} in the sense of definition \ref{def formulation of the problem}. Estimates on $\rho$, that is \eqref{thm rho in L{infty}(I;L{infty})}, \eqref{thm rho in C{infty}(I;L{r})}, are granted by 
\eqref{eq lem rho is bounded in L^{infty}} and the lemma 
\ref{lem rho converges strongly in C(I;L{r})} respectively.
Estimates on $v$ that is 
\eqref{thm v in L{infty}(I;L{2})cap L{p}(I;W{1,p})} are granted by 
\eqref{eq lem v_n in_b L^{infty}(I;L^2(Omega))} and \eqref{eq lem v_n in_b L^{p}(I;W^{1,p}(Omega))}.
When it comes to $\eta$, the estimates \eqref{thm eta in L^infty(I;L^1)cap...} and \eqref{thm eta in L^infty(I;L^2)cap...} where discussed in the corollary 
\ref{cor eta in L{infty}(I;L{1})cap...}.
This finishes the proof of theorem \ref{thm main theorem}.

\subsection*{Acknowledgements}
\thanks{\thanksA}

\printbibliography

\newpage
\addressA \\
e-mail address: \emailA 
\\ \\

\addressB \\
e-mail address: \emailB

\end{document}